\documentclass[12pt,reqno]{amsart}

\usepackage{geometry}
\usepackage{hhline}

\usepackage{mathtools}

\usepackage{mathdots}

\usepackage{color}

\usepackage{pdfsync}

\usepackage{enumitem}

\usepackage{wasysym}

\usepackage{amssymb}

\usepackage{mathrsfs}

\usepackage{bbm}

\DeclareMathAlphabet{\mathpzc}{OT1}{pzc}{m}{it}

\usepackage{tikz}
\usetikzlibrary{arrows,matrix,decorations.pathmorphing,decorations.pathreplacing,positioning,shapes.geometric,shapes.misc,decorations.markings,decorations.fractals,calc,patterns,arrows.meta,backgrounds}

\usepackage{tikz-cd}

\usepackage{graphicx}
\usepackage{float}
\usepackage[bottom]{footmisc}
\usepackage{moreenum}
\usepackage{makecell}
\usepackage{quiver}
\usepackage{scalerel,stackengine}
\stackMath
\newcommand\newcheck[1]{%
\savestack{\tmpbox}{\stretchto{%
  \scaleto{%
    \scalerel*[\widthof{\ensuremath{#1}}]{\kern-.6pt\bigwedge\kern-.6pt}%
    {\rule[-\textheight/2]{1ex}{\textheight}}%WIDTH-LIMITED BIG WEDGE
  }{\textheight}% 
}{0.5ex}}%
\stackon[1pt]{#1}{\scalebox{-1}{\tmpbox}}%
}
\stackMath
\newcommand\newhat[1]{%
\savestack{\tmpbox}{\stretchto{%
  \scaleto{%
    \scalerel*[\widthof{\ensuremath{#1}}]{\kern-.6pt\bigwedge\kern-.6pt}%
    {\rule[-\textheight/2]{1ex}{\textheight}}%WIDTH-LIMITED BIG WEDGE
  }{\textheight}% 
}{0.5ex}}%
\stackon[1pt]{#1}{\scalebox{1}{\tmpbox}}%
}

\def\cC{\mathscr{C}}

\def\cS{\mathscr{S}}
\def\cT{\mathscr{T}}
\def\cU{\mathscr{U}}

\def\cX{\mathscr{X}}

\def\BZ{\mathbb{Z}}

\mathchardef\mhyphen="2D

\def\add{\operatorname{add}}

\def\adots{\mathinner{\mkern1mu\raise1.0pt\vbox{\kern7.0pt\hbox{.}}\mkern2mu\raise5.0pt\hbox{.}\mkern2mu\raise9.0pt\hbox{.}\mkern1mu}}

\def\Coker{\operatorname{Coker}}

\def\dddots{\mathinner{\mkern1mu\raise10.0pt\vbox{\kern7.0pt\hbox{.}}\mkern2mu\raise5.3pt\hbox{.}\mkern2mu\raise1.0pt\hbox{.}\mkern1mu}}
\def\dddotssmall{\mathinner{\mkern1mu\raise7.0pt\vbox{\kern7.0pt\hbox{.}}\mkern-1mu\raise4pt\hbox{.}\mkern-1mu\raise1.0pt\hbox{.}\mkern1mu}}

\def\dim{\operatorname{dim}}

\def\dual{\operatorname{D}}
\def\End{\operatorname{End}}

\def\Hom{\operatorname{Hom}}
\def\id{\operatorname{id}}
\def\Image{\operatorname{Im}}

\def\ind{\operatorname{ind}}

\def\index{\operatorname{index}}

\def\K{\operatorname{K}}

\def\Ker{\operatorname{Ker}}

\def\mod{\operatorname{mod}}

\def\prj{\operatorname{prj}}

\def\PSL2{\operatorname{PSL}_2}

\def\SL2{\operatorname{SL}_2}

\def\split{\operatorname{split}}

\def\top{\operatorname{top}}

\numberwithin{equation}{section}

\newtheorem{Lemma}{Lemma}[section]
\newtheorem{Theorem}[Lemma]{Theorem}
\newtheorem{Proposition}[Lemma]{Proposition}

\theoremstyle{definition}
\theoremstyle{plain}
\newtheorem{ThmIntro}{Theorem}

\theoremstyle{definition}

\newtheorem*{bfhpg*}{}

\usepackage{amsthm}
\usepackage{thmtools}
\declaretheoremstyle[
  spaceabove=6pt, spacebelow=6pt,
  headfont=\bfseries,
  bodyfont=\normalfont,
  qed=\qedsymbol
                    ]{foxbar}
\declaretheorem[style=foxbar, name=Definition, numberlike=Lemma]{Definition}
\declaretheorem[style=foxbar, name=Remark, numberlike=Lemma]{Remark}
\declaretheorem[style=foxbar, name=Setup, numberlike=Lemma]{Setup}
\declaretheorem[style=foxbar, name=Example, numberlike=Lemma]{Example}
\declaretheoremstyle[
  spaceabove=6pt, spacebelow=6pt,
  headfont=\bfseries,
  bodyfont=\normalfont,
  qed=\qedsymbol % Or use $\diamond$, $\blacksquare$, $\circ$, etc.
]{fooobar}

\declaretheoremstyle[
notefont=\bfseries, notebraces={}{},
bodyfont=\normalfont,
headformat=\NUMBER~\NOTE,
headpunct={}
]{foobar}

  {\begin{list}{}{%
    \settowidth{\labelwidth}{\textbf{#1:}}%
    \setlength{\leftmargin}{\labelwidth}\addtolength{\leftmargin}{\labelsep}}}%
  {\end{list}}

\makeatletter
\@namedef{subjclassname@2020}{%
  \textup{2020} Mathematics Subject Classification}
\makeatother

\def\catC{\cC}%The ambient triangulated category
\def\catS{\cS}%The (d+2)-angulated category
\def\catT{\cT}%The OT cluster tilting subcategory
\def\catX{\cX}%A $d$-rigid subcategory
\def\objS{S}%Additive generator of \catS
\def\numS{m}%Number of indecomposable summands of \objS
\def\EndS{A}%Endomorphism algebra of \objS
\def\functFS{F}%The functor Hom(\objS,-)
\def\thetaS{\theta_{\catS}}%The error map w.r.t. \catS
\newcommand{\vertices}{\mathbf{I}}
\newcommand{\verticesextended}{\mathbf{J}}

% ...
\makeatletter
\newenvironment{figurepages}[1]{%
  \@tempcnta=\c@figure
  \@for\fp@p:=#1\do{%
    \advance\@tempcnta by 1
    \expandafter\edef\csname fp@dest@\the\@tempcnta\endcsname
      {\number\numexpr\fp@p\relax}%
  }%
  \renewenvironment{figure}[1][]{\@float{figure}[!tp]}{%
    \@endfloatbox
    \edef\fp@p{\csname fp@dest@\the\c@figure\endcsname}%
    \expandafter\fp@save\expandafter{\fp@p}%
  }%
}{}
\newcommand{\fp@save}[1]{%
  \ifnum#1>\c@page\relax\else
    \PackageError{figurepages}{Page #1 has already started}{}%
  \fi
  \@ifundefined{fp@list@#1}{%
    \expandafter\gdef\csname fp@list@#1\endcsname{}%
    \AddToHook{enddocument/afterlastpage}{%
      \expandafter\ifx\csname fp@list@#1\endcsname\@empty\else
        \PackageWarning{figurepages}{Page #1 was never reached}%
      \fi}%
  }{}%
  \expandafter\@cons\csname fp@list@#1\endcsname\@currbox
}
\newcommand{\fp@place}[1]{%
  \thispagestyle{plain}%
  \begingroup
    \@tempdima=-\@fpsep
    \def\@elt##1{\advance\@tempdima by \ht##1
      \advance\@tempdima by \@fpsep}%
    #1%
    \ifdim\@tempdima>\@colht
      \PackageError{figurepages}{Figures too tall for page \thepage}{}%
    \fi
    \let\@elt\relax
    \xdef\@deferlist{#1\@deferlist}%
  \endgroup
  \global\let#1\@empty
}
\AddToHook{cmd/@startcolumn/before}{%
  \ifcsname fp@list@\the\c@page\endcsname
    \expandafter\fp@place\csname fp@list@\the\c@page\endcsname
  \fi
}
\makeatother
% ...
\begin{document}

\setlength{\parindent}{0pt}
\setlength{\parskip}{7pt}

\title[Higher tropical friezes]{Higher tropical friezes}

\author{Thorsten Holm}

\address{Thorsten Holm, Leibniz Universit\"at Hannover,
Institut f\"ur Algebra, Zahlentheorie und Dis\-krete Mathematik, Fakult\"at f\"ur Mathematik und Physik, Welfengarten 1, 30167 Hannover, Germany}
\email{holm@math.uni-hannover.de}

\urladdr{https://www.iazd.uni-hannover.de/de/holm}

\author{Peter J\o rgensen}

\address{Peter J\o rgensen, Department of Mathematics, Aarhus University, Ny Munkegade 118, 8000 Aarhus C, Denmark}
\email{peter.jorgensen@math.au.dk}

\urladdr{https://sites.google.com/view/peterjorgensen}

%\thanks{Date: \today. A thank you would go here}



\begin{abstract} 
Tropical friezes are two dimensional combinatorial objects introduced by Guo, who tropicalised the classic definition due to Coxeter.  Guo established a strong link with homological algebra by showing that every tropical frieze arises from the index with respect to a cluster tilting subcategory, as introduced by Palu.

\medskip
\noindent
Higher tropical friezes are high dimensional combinatorial objects introduced by Oppermann and Thomas.  A link with higher homological algebra was established by one of the authors by showing that {\em some} higher tropical friezes arise from the index with respect to an Oppermann--Thomas cluster tilting subcategory.

\medskip
\noindent
By analogy with Guo's result, it is reasonable to ask if {\em all} higher tropical friezes arise like this.   We show that they do not, but that this shortcoming disappears if we switch to relative indices with respect to higher rigid subcategories as introduced by Shah and one of the authors.

\medskip
\noindent
This provides combinatorial evidence for the utility of the relative index.

\end{abstract}

\maketitle

%\tableofcontents

\begin{figurepages}{2,2,3,3,7,7,7,8,10,11,11}

\begin{figure}[p]
\centering
% The quiver of Figure 9 with the same tropical frieze as on the extended grid.
% Sorted cyclic gaps (2,2,5), (2,3,4), (3,3,3) give -3, 2, 7 respectively.
% All 30 indecomposables appear, with four repeated at the seam.
\scalebox{0.73}{%
\begin{tikzpicture}[
  every node/.style={anchor=center,align=center,font=\normalsize,
    inner xsep=1.5pt,text height=0.32cm,text depth=0.12cm,
    minimum height=0.45cm,inner ysep=0pt,outer sep=0.5pt,fill=white},
  extended grid edge/.style={-{Stealth[length=1.8mm,width=1.25mm]},
    line width=0.5pt,draw=black!40,shorten <=1pt,shorten >=1pt}]
  \node (friezeAR-3) at (0,4.628571) {$-3$};
  \node (friezeAR-4) at (0,-3.085714) {$-3$};
  \node (friezeAR-5) at (0,-1.542857) {$7$};
  \node (friezeAR-8) at (0,-6.171429) {$-3$};
  \node (friezeAR-12) at (1.73,2.057143) {$2$};
  \node (friezeAR-15) at (1.73,-4.114286) {$2$};
  \node (friezeAR-16) at (1.73,-2.571429) {$2$};
  \node (friezeAR-22) at (3.46,-0.514286) {$2$};
  \node (friezeAR-23) at (3.46,1.028571) {$2$};
  \node (friezeAR-25) at (3.46,-5.142857) {$2$};
  \node (friezeAR-31) at (5.19,4.628571) {$-3$};
  \node (friezeAR-32) at (5.19,-3.085714) {$-3$};
  \node (friezeAR-33) at (5.19,-1.542857) {$7$};
  \node (friezeAR-36) at (5.19,-6.171429) {$-3$};
  \node (friezeAR-40) at (6.92,2.057143) {$2$};
  \node (friezeAR-43) at (6.92,-4.114286) {$2$};
  \node (friezeAR-44) at (6.92,-2.571429) {$2$};
  \node (friezeAR-50) at (8.65,-0.514286) {$2$};
  \node (friezeAR-51) at (8.65,1.028571) {$2$};
  \node (friezeAR-53) at (8.65,-5.142857) {$2$};
  \node (friezeAR-59) at (10.38,4.628571) {$-3$};
  \node (friezeAR-60) at (10.38,-3.085714) {$-3$};
  \node (friezeAR-61) at (10.38,-1.542857) {$7$};
  \node (friezeAR-64) at (10.38,-6.171429) {$-3$};
  \node (friezeAR-68) at (12.11,2.057143) {$2$};
  \node (friezeAR-71) at (12.11,-4.114286) {$2$};
  \node (friezeAR-72) at (12.11,-2.571429) {$2$};
  \node (friezeAR-78) at (13.84,-0.514286) {$2$};
  \node (friezeAR-79) at (13.84,1.028571) {$2$};
  \node (friezeAR-81) at (13.84,-5.142857) {$2$};
  \node (friezeAR-87) at (15.57,4.628571) {$-3$};
  \node (friezeAR-88) at (15.57,-3.085714) {$-3$};
  \node (friezeAR-89) at (15.57,-1.542857) {$7$};
  \node (friezeAR-92) at (15.57,-6.171429) {$-3$};
  \begin{scope}[on background layer]
    \draw[extended grid edge] (friezeAR-3) -- (friezeAR-12);
    % Arrow 4--15: gaps behind surviving foreground edges.
    \path (friezeAR-4.center) -- (friezeAR-15.center)
      coordinate[pos=0.64913591] (friezeARcut-1-0-a);
    \path (friezeAR-4.center) -- (friezeAR-15.center)
      coordinate[pos=0.68419756] (friezeARcut-1-0-b);
    \draw[extended grid edge,-,shorten <=1pt,shorten >=0pt]
      (friezeAR-4) -- (friezeARcut-1-0-a);
    \draw[extended grid edge,shorten <=0pt,shorten >=0pt]
      (friezeARcut-1-0-b) -- (friezeAR-15);
    % Arrow 22--32: gaps behind surviving foreground edges.
    \path (friezeAR-22.center) -- (friezeAR-32.center)
      coordinate[pos=0.72370376] (friezeARcut-2-0-a);
    \path (friezeAR-22.center) -- (friezeAR-32.center)
      coordinate[pos=0.77629624] (friezeARcut-2-0-b);
    \draw[extended grid edge,-,shorten <=1pt,shorten >=0pt]
      (friezeAR-22) -- (friezeARcut-2-0-a);
    \draw[extended grid edge,shorten <=0pt,shorten >=1pt]
      (friezeARcut-2-0-b) -- (friezeAR-32);
    \draw[extended grid edge] (friezeAR-31) -- (friezeAR-40);
    % Arrow 32--43: gaps behind surviving foreground edges.
    \path (friezeAR-32.center) -- (friezeAR-43.center)
      coordinate[pos=0.64913591] (friezeARcut-4-0-a);
    \path (friezeAR-32.center) -- (friezeAR-43.center)
      coordinate[pos=0.68419756] (friezeARcut-4-0-b);
    \draw[extended grid edge,-,shorten <=1pt,shorten >=0pt]
      (friezeAR-32) -- (friezeARcut-4-0-a);
    \draw[extended grid edge,shorten <=0pt,shorten >=0pt]
      (friezeARcut-4-0-b) -- (friezeAR-43);
    % Arrow 50--60: gaps behind surviving foreground edges.
    \path (friezeAR-50.center) -- (friezeAR-60.center)
      coordinate[pos=0.72370376] (friezeARcut-5-0-a);
    \path (friezeAR-50.center) -- (friezeAR-60.center)
      coordinate[pos=0.77629624] (friezeARcut-5-0-b);
    \draw[extended grid edge,-,shorten <=1pt,shorten >=0pt]
      (friezeAR-50) -- (friezeARcut-5-0-a);
    \draw[extended grid edge,shorten <=0pt,shorten >=1pt]
      (friezeARcut-5-0-b) -- (friezeAR-60);
    \draw[extended grid edge] (friezeAR-59) -- (friezeAR-68);
    % Arrow 60--71: gaps behind surviving foreground edges.
    \path (friezeAR-60.center) -- (friezeAR-71.center)
      coordinate[pos=0.64913591] (friezeARcut-7-0-a);
    \path (friezeAR-60.center) -- (friezeAR-71.center)
      coordinate[pos=0.68419756] (friezeARcut-7-0-b);
    \draw[extended grid edge,-,shorten <=1pt,shorten >=0pt]
      (friezeAR-60) -- (friezeARcut-7-0-a);
    \draw[extended grid edge,shorten <=0pt,shorten >=0pt]
      (friezeARcut-7-0-b) -- (friezeAR-71);
    % Arrow 78--88: gaps behind surviving foreground edges.
    \path (friezeAR-78.center) -- (friezeAR-88.center)
      coordinate[pos=0.72370376] (friezeARcut-8-0-a);
    \path (friezeAR-78.center) -- (friezeAR-88.center)
      coordinate[pos=0.77629624] (friezeARcut-8-0-b);
    \draw[extended grid edge,-,shorten <=1pt,shorten >=0pt]
      (friezeAR-78) -- (friezeARcut-8-0-a);
    \draw[extended grid edge,shorten <=0pt,shorten >=1pt]
      (friezeARcut-8-0-b) -- (friezeAR-88);
    \draw[extended grid edge] (friezeAR-8) -- (friezeAR-16);
    \draw[extended grid edge] (friezeAR-23) -- (friezeAR-31);
    \draw[extended grid edge] (friezeAR-25) -- (friezeAR-36);
    \draw[extended grid edge] (friezeAR-36) -- (friezeAR-44);
    \draw[extended grid edge] (friezeAR-51) -- (friezeAR-59);
    \draw[extended grid edge] (friezeAR-53) -- (friezeAR-64);
    \draw[extended grid edge] (friezeAR-64) -- (friezeAR-72);
    \draw[extended grid edge] (friezeAR-79) -- (friezeAR-87);
    \draw[extended grid edge] (friezeAR-81) -- (friezeAR-92);
    \draw[extended grid edge] (friezeAR-5) -- (friezeAR-12);
    \draw[extended grid edge] (friezeAR-5) -- (friezeAR-16);
    % Arrow 5--15: gaps behind surviving foreground edges.
    \path (friezeAR-5.center) -- (friezeAR-15.center)
      coordinate[pos=0.72370380] (friezeARcut-20-0-a);
    \path (friezeAR-5.center) -- (friezeAR-15.center)
      coordinate[pos=0.77629628] (friezeARcut-20-0-b);
    \draw[extended grid edge,-,shorten <=1pt,shorten >=0pt]
      (friezeAR-5) -- (friezeARcut-20-0-a);
    \draw[extended grid edge,shorten <=0pt,shorten >=1pt]
      (friezeARcut-20-0-b) -- (friezeAR-15);
    \draw[extended grid edge] (friezeAR-12) -- (friezeAR-23);
    % Arrow 12--22: gaps behind surviving foreground edges.
    \path (friezeAR-12.center) -- (friezeAR-22.center)
      coordinate[pos=0.72370380] (friezeARcut-22-0-a);
    \path (friezeAR-12.center) -- (friezeAR-22.center)
      coordinate[pos=0.77629628] (friezeARcut-22-0-b);
    \draw[extended grid edge,-,shorten <=1pt,shorten >=0pt]
      (friezeAR-12) -- (friezeARcut-22-0-a);
    \draw[extended grid edge,shorten <=0pt,shorten >=1pt]
      (friezeARcut-22-0-b) -- (friezeAR-22);
    \draw[extended grid edge] (friezeAR-16) -- (friezeAR-23);
    \draw[extended grid edge] (friezeAR-16) -- (friezeAR-25);
    \draw[extended grid edge] (friezeAR-23) -- (friezeAR-33);
    % Arrow 15--22: gaps behind surviving foreground edges.
    \path (friezeAR-15.center) -- (friezeAR-22.center)
      coordinate[pos=0.22959551] (friezeARcut-26-0-a);
    \path (friezeAR-15.center) -- (friezeAR-22.center)
      coordinate[pos=0.27040449] (friezeARcut-26-0-b);
    \draw[extended grid edge,-,shorten <=1pt,shorten >=0pt]
      (friezeAR-15) -- (friezeARcut-26-0-a);
    \draw[extended grid edge,shorten <=0pt,shorten >=1pt]
      (friezeARcut-26-0-b) -- (friezeAR-22);
    \draw[extended grid edge] (friezeAR-15) -- (friezeAR-25);
    \draw[extended grid edge] (friezeAR-22) -- (friezeAR-33);
    \draw[extended grid edge] (friezeAR-25) -- (friezeAR-33);
    \draw[extended grid edge] (friezeAR-33) -- (friezeAR-40);
    \draw[extended grid edge] (friezeAR-33) -- (friezeAR-44);
    % Arrow 33--43: gaps behind surviving foreground edges.
    \path (friezeAR-33.center) -- (friezeAR-43.center)
      coordinate[pos=0.72370380] (friezeARcut-32-0-a);
    \path (friezeAR-33.center) -- (friezeAR-43.center)
      coordinate[pos=0.77629628] (friezeARcut-32-0-b);
    \draw[extended grid edge,-,shorten <=1pt,shorten >=0pt]
      (friezeAR-33) -- (friezeARcut-32-0-a);
    \draw[extended grid edge,shorten <=0pt,shorten >=1pt]
      (friezeARcut-32-0-b) -- (friezeAR-43);
    \draw[extended grid edge] (friezeAR-40) -- (friezeAR-51);
    % Arrow 40--50: gaps behind surviving foreground edges.
    \path (friezeAR-40.center) -- (friezeAR-50.center)
      coordinate[pos=0.72370380] (friezeARcut-34-0-a);
    \path (friezeAR-40.center) -- (friezeAR-50.center)
      coordinate[pos=0.77629628] (friezeARcut-34-0-b);
    \draw[extended grid edge,-,shorten <=1pt,shorten >=0pt]
      (friezeAR-40) -- (friezeARcut-34-0-a);
    \draw[extended grid edge,shorten <=0pt,shorten >=1pt]
      (friezeARcut-34-0-b) -- (friezeAR-50);
    \draw[extended grid edge] (friezeAR-44) -- (friezeAR-51);
    \draw[extended grid edge] (friezeAR-44) -- (friezeAR-53);
    \draw[extended grid edge] (friezeAR-51) -- (friezeAR-61);
    % Arrow 43--50: gaps behind surviving foreground edges.
    \path (friezeAR-43.center) -- (friezeAR-50.center)
      coordinate[pos=0.22959551] (friezeARcut-38-0-a);
    \path (friezeAR-43.center) -- (friezeAR-50.center)
      coordinate[pos=0.27040449] (friezeARcut-38-0-b);
    \draw[extended grid edge,-,shorten <=1pt,shorten >=0pt]
      (friezeAR-43) -- (friezeARcut-38-0-a);
    \draw[extended grid edge,shorten <=0pt,shorten >=1pt]
      (friezeARcut-38-0-b) -- (friezeAR-50);
    \draw[extended grid edge] (friezeAR-43) -- (friezeAR-53);
    \draw[extended grid edge] (friezeAR-50) -- (friezeAR-61);
    \draw[extended grid edge] (friezeAR-53) -- (friezeAR-61);
    \draw[extended grid edge] (friezeAR-61) -- (friezeAR-68);
    \draw[extended grid edge] (friezeAR-61) -- (friezeAR-72);
    % Arrow 61--71: gaps behind surviving foreground edges.
    \path (friezeAR-61.center) -- (friezeAR-71.center)
      coordinate[pos=0.72370380] (friezeARcut-44-0-a);
    \path (friezeAR-61.center) -- (friezeAR-71.center)
      coordinate[pos=0.77629628] (friezeARcut-44-0-b);
    \draw[extended grid edge,-,shorten <=1pt,shorten >=0pt]
      (friezeAR-61) -- (friezeARcut-44-0-a);
    \draw[extended grid edge,shorten <=0pt,shorten >=1pt]
      (friezeARcut-44-0-b) -- (friezeAR-71);
    \draw[extended grid edge] (friezeAR-68) -- (friezeAR-79);
    % Arrow 68--78: gaps behind surviving foreground edges.
    \path (friezeAR-68.center) -- (friezeAR-78.center)
      coordinate[pos=0.72370380] (friezeARcut-46-0-a);
    \path (friezeAR-68.center) -- (friezeAR-78.center)
      coordinate[pos=0.77629628] (friezeARcut-46-0-b);
    \draw[extended grid edge,-,shorten <=1pt,shorten >=0pt]
      (friezeAR-68) -- (friezeARcut-46-0-a);
    \draw[extended grid edge,shorten <=0pt,shorten >=1pt]
      (friezeARcut-46-0-b) -- (friezeAR-78);
    \draw[extended grid edge] (friezeAR-72) -- (friezeAR-79);
    \draw[extended grid edge] (friezeAR-72) -- (friezeAR-81);
    \draw[extended grid edge] (friezeAR-79) -- (friezeAR-89);
    % Arrow 71--78: gaps behind surviving foreground edges.
    \path (friezeAR-71.center) -- (friezeAR-78.center)
      coordinate[pos=0.22959551] (friezeARcut-50-0-a);
    \path (friezeAR-71.center) -- (friezeAR-78.center)
      coordinate[pos=0.27040449] (friezeARcut-50-0-b);
    \draw[extended grid edge,-,shorten <=1pt,shorten >=0pt]
      (friezeAR-71) -- (friezeARcut-50-0-a);
    \draw[extended grid edge,shorten <=0pt,shorten >=1pt]
      (friezeARcut-50-0-b) -- (friezeAR-78);
    \draw[extended grid edge] (friezeAR-71) -- (friezeAR-81);
    \draw[extended grid edge] (friezeAR-78) -- (friezeAR-89);
    \draw[extended grid edge] (friezeAR-81) -- (friezeAR-89);
  \end{scope}
\end{tikzpicture}%
}
\caption{A higher tropical frieze on the higher cluster category $\cC( A_4^2 )$.  See Remark \ref{rmk:higher_tropical_friezes} and Example \ref{exa:1}.  This is a three dimensional object.}
\label{fig:higher_tropical_frieze1}
\end{figure}
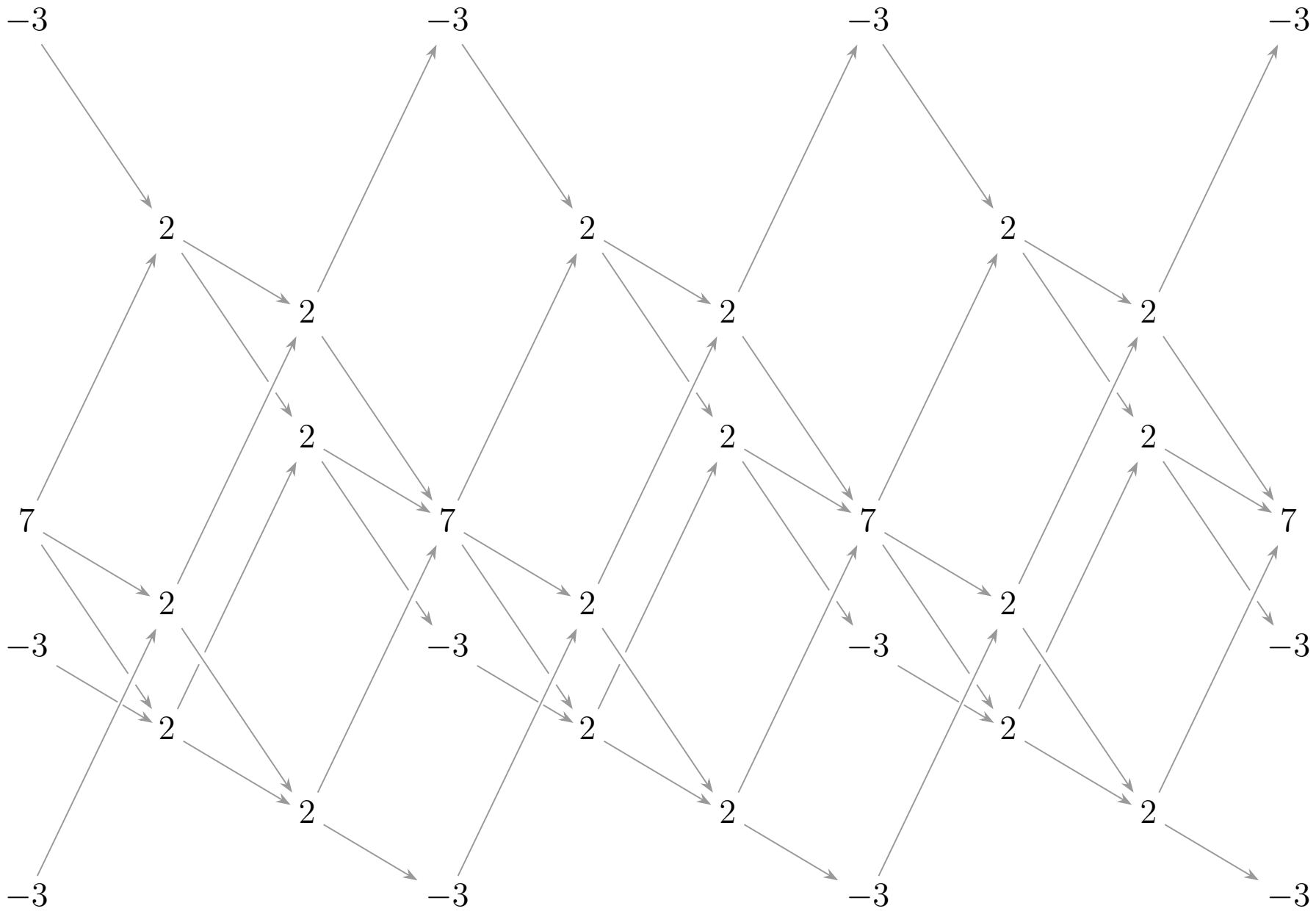

\begin{figure}[p]
\centering
% Blue circles mark ind X_f. The AR weights f(chi(s)) are 1 at
% 0257, 0258, 0268, 0357, 0468, 1357, 1359 and 2 at 2479, zero elsewhere.
% This non-intertwining set is maximal and has only eight members.
% The mesh from 0257 to 1368 has endpoint sum 1+2=3. All 45 exchange relations were checked.
\vspace{4mm}
\scalebox{0.73}{%
\begin{tikzpicture}[x=2.40cm,y=2.40cm,
  every node/.style={anchor=center,align=center,font=\normalsize,
    text height=0.31cm,text depth=0.11cm,minimum height=0.42cm,
    inner sep=0pt,inner xsep=1.5pt,outer sep=0.5pt,fill=white},
  rigid vertex/.style={circle,minimum size=0.80cm,inner sep=0.4pt,
    draw=blue!65!black,line width=0.7pt,text=black},
  ar grid edge/.style={-{Stealth[length=1.8mm,width=1.25mm]},
    draw=black!40,line width=0.5pt,shorten <=1pt,shorten >=1pt}]
  \node (friezeX11-0-2-4-6) at (1.9396913,2.6697561) {$-9$};
  \node (friezeX11-0-2-4-7) at (0.0000000,3.0000000) {$5$};
  \node (friezeX11-0-2-4-8) at (-1.9396913,2.6697561) {$-11$};
  \node[rigid vertex] (friezeX11-0-2-5-7) at (-1.1755705,1.6180340) {$1$};
  \node[rigid vertex] (friezeX11-0-2-5-8) at (-2.8531695,0.9270510) {$6$};
  \node[rigid vertex] (friezeX11-0-2-6-8) at (-3.1384865,-1.0197561) {$-10$};
  \node[rigid vertex] (friezeX11-0-3-5-7) at (-1.2363735,0.4017221) {$-5$};
  \node (friezeX11-0-3-5-8) at (-1.9021130,-0.6180340) {$4$};
  \node (friezeX11-0-3-6-8) at (-1.7633558,-2.4270510) {$8$};
  \node[rigid vertex] (friezeX11-0-4-6-8) at (-0.0000000,-3.3000000) {$-8$};
  \node[rigid vertex] (friezeX11-1-3-5-7) at (-0.7418241,-0.2410333) {$9$};
  \node (friezeX11-1-3-5-8) at (-0.7641208,-1.0517221) {$-3$};
  \node[rigid vertex] (friezeX11-1-3-5-9) at (-0.0000000,-0.7800000) {$11$};
  \node (friezeX11-1-3-6-8) at (-0.0000000,-2.0000000) {$2$};
  \node (friezeX11-1-3-6-9) at (0.7641208,-1.0517221) {$-4$};
  \node (friezeX11-1-3-7-9) at (0.7418241,-0.2410333) {$12$};
  \node (friezeX11-1-4-6-8) at (1.7633558,-2.4270510) {$7$};
  \node (friezeX11-1-4-6-9) at (1.9021130,-0.6180340) {$-1$};
  \node (friezeX11-1-4-7-9) at (1.2363735,0.4017221) {$-6$};
  \node (friezeX11-1-5-7-9) at (0.4584725,0.6310333) {$10$};
  \node (friezeX11-2-4-6-8) at (3.1384865,-1.0197561) {$-7$};
  \node (friezeX11-2-4-6-9) at (2.8531695,0.9270510) {$5$};
  \node[rigid vertex] (friezeX11-2-4-7-9) at (1.1755705,1.6180340) {$-2$};
  \node (friezeX11-2-5-7-9) at (0.0000000,1.3000000) {$-6$};
  \node (friezeX11-3-5-7-9) at (-0.4584725,0.6310333) {$8$};
  \begin{scope}[on background layer]
    \draw[ar grid edge] (friezeX11-0-2-4-6) -- (friezeX11-0-2-4-7);
    \draw[ar grid edge] (friezeX11-0-2-4-7) -- (friezeX11-0-2-5-7);
    \draw[ar grid edge] (friezeX11-0-2-4-7) -- (friezeX11-0-2-4-8);
    \draw[ar grid edge] (friezeX11-0-2-4-8) -- (friezeX11-0-2-5-8);
    \draw[ar grid edge] (friezeX11-0-3-6-8) -- (friezeX11-0-4-6-8);
    \draw[ar grid edge] (friezeX11-0-4-6-8) -- (friezeX11-1-4-6-8);
    \draw[ar grid edge] (friezeX11-1-3-5-8) -- (friezeX11-1-3-5-9);
    \draw[ar grid edge] (friezeX11-1-3-5-9) -- (friezeX11-1-3-6-9);
    \draw[ar grid edge] (friezeX11-1-3-6-8) -- (friezeX11-1-4-6-8);
    \draw[ar grid edge] (friezeX11-1-3-6-8) -- (friezeX11-1-3-6-9);
    \draw[ar grid edge] (friezeX11-1-3-6-9) -- (friezeX11-1-4-6-9);
    \draw[ar grid edge] (friezeX11-1-3-6-9) -- (friezeX11-1-3-7-9);
    \draw[ar grid edge] (friezeX11-1-3-7-9) -- (friezeX11-1-4-7-9);
    \draw[ar grid edge] (friezeX11-1-4-6-8) -- (friezeX11-2-4-6-8);
    \draw[ar grid edge] (friezeX11-1-4-6-8) -- (friezeX11-1-4-6-9);
    \draw[ar grid edge] (friezeX11-1-4-6-9) -- (friezeX11-2-4-6-9);
    \draw[ar grid edge] (friezeX11-1-4-6-9) -- (friezeX11-1-4-7-9);
    \draw[ar grid edge] (friezeX11-1-4-7-9) -- (friezeX11-2-4-7-9);
    \draw[ar grid edge] (friezeX11-1-4-7-9) -- (friezeX11-1-5-7-9);
    \draw[ar grid edge] (friezeX11-1-5-7-9) -- (friezeX11-2-5-7-9);
    \draw[ar grid edge] (friezeX11-2-4-6-8) -- (friezeX11-2-4-6-9);
    \draw[ar grid edge] (friezeX11-2-4-6-9) -- (friezeX11-2-4-7-9);
    \draw[ar grid edge] (friezeX11-2-4-6-9) -- (friezeX11-0-2-4-6);
    \draw[ar grid edge] (friezeX11-2-4-7-9) -- (friezeX11-2-5-7-9);
    \draw[ar grid edge] (friezeX11-2-4-7-9) -- (friezeX11-0-2-4-7);
    \draw[ar grid edge] (friezeX11-2-5-7-9) -- (friezeX11-3-5-7-9);
    \draw[ar grid edge] (friezeX11-2-5-7-9) -- (friezeX11-0-2-5-7);
    \draw[ar grid edge] (friezeX11-3-5-7-9) -- (friezeX11-0-3-5-7);
    \draw[ar grid edge] (friezeX11-0-2-5-7) -- (friezeX11-0-3-5-7);
    \draw[ar grid edge] (friezeX11-0-2-5-7) -- (friezeX11-0-2-5-8);
    \draw[ar grid edge] (friezeX11-0-2-5-8) -- (friezeX11-0-3-5-8);
    \draw[ar grid edge] (friezeX11-0-2-5-8) -- (friezeX11-0-2-6-8);
    \draw[ar grid edge] (friezeX11-0-2-6-8) -- (friezeX11-0-3-6-8);
    \draw[ar grid edge] (friezeX11-0-3-5-7) -- (friezeX11-1-3-5-7);
    \draw[ar grid edge] (friezeX11-0-3-5-7) -- (friezeX11-0-3-5-8);
    \draw[ar grid edge] (friezeX11-0-3-5-8) -- (friezeX11-1-3-5-8);
    \draw[ar grid edge] (friezeX11-0-3-5-8) -- (friezeX11-0-3-6-8);
    \draw[ar grid edge] (friezeX11-0-3-6-8) -- (friezeX11-1-3-6-8);
    \draw[ar grid edge] (friezeX11-1-3-5-7) -- (friezeX11-1-3-5-8);
    \draw[ar grid edge] (friezeX11-1-3-5-8) -- (friezeX11-1-3-6-8);
  \end{scope}
\end{tikzpicture}%
}
\caption{A higher tropical frieze $f$ on the higher cluster category $\cC(A_3^3)$.  See Remark \ref{rmk:higher_tropical_friezes} and Example \ref{exa:2}.  This is a four dimensional object which in this instance can be drawn in the plane because of its small size.  This $f$ has the form $f = \varphi \circ \index_{ \catX }$, where $\catX \subseteq \cC( A_3^3 )$ is the additive $3$-rigid subcategory whose indecomposable objects are at the positions marked with blue circles.}
\label{fig:higher_tropical_frieze2}
\end{figure}
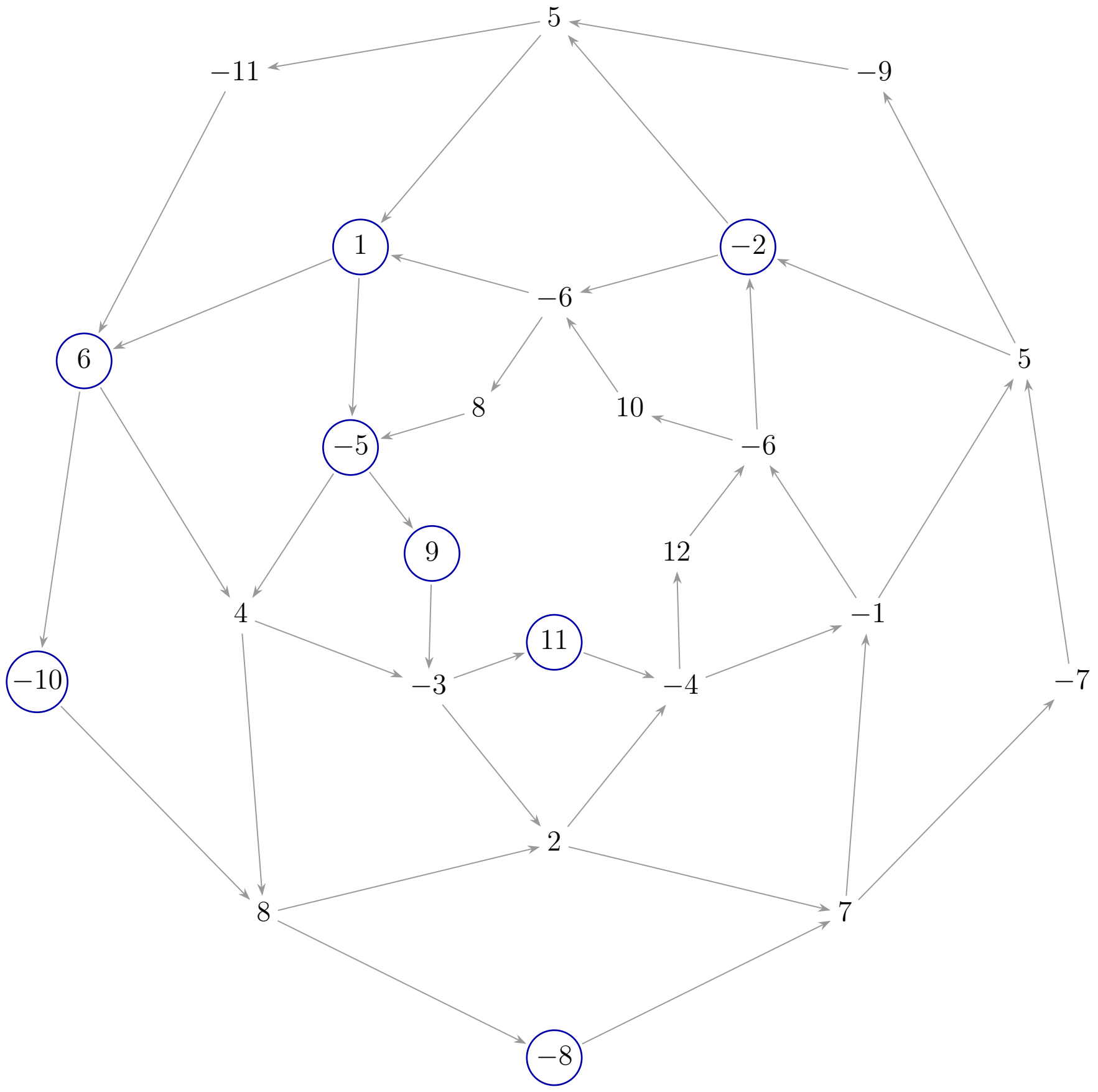

\begin{figure}[p]
\centering
% Coxeter--Conway frieze of type A_4 (width 4, period 7).
% Quiddity sequence: (3,1,2,4,1,2,2).
% Every diamond satisfies left*right - top*bottom = 1.
% Eight entries per row, with boundary rows of ones.
% Adjust x for horizontal spacing and y for vertical spacing.
\begin{tikzpicture}[x=0.687778cm,y=1.00cm,
  every node/.style={anchor=center,align=center,text width=1.10cm,
    inner sep=0pt,outer sep=0pt}]
  % Fundamental region: one occurrence of each of the 21 heptagon pairs.
  % Apex entry at (8,0) is {0,6}; the outline clears the boundary labels.
  \draw[line width=0.5pt,line join=round]
    (8,1) -- (1.6,-5.4) -- (14.4,-5.4) -- cycle;
  % Row 0 (boundary)
  \foreach \entry [count=\col from 0] in {1,1,1,1,1,1,1,1}
    \node at ({2*\col+0},0) {$\entry$};
  % Row 1
  \foreach \entry [count=\col from 0] in {3,1,2,4,1,2,2,3}
    \node at ({2*\col+1},-1) {$\entry$};
  % Row 2
  \foreach \entry [count=\col from 0] in {5,2,1,7,3,1,3,5}
    \node at ({2*\col+0},-2) {$\entry$};
  % Row 3
  \foreach \entry [count=\col from 0] in {3,1,3,5,2,1,7,3}
    \node at ({2*\col+1},-3) {$\entry$};
  % Row 4
  \foreach \entry [count=\col from 0] in {4,1,2,2,3,1,2,4}
    \node at ({2*\col+0},-4) {$\entry$};
  % Row 5 (boundary)
  \foreach \entry [count=\col from 0] in {1,1,1,1,1,1,1,1}
    \node at ({2*\col+1},-5) {$\entry$};
  % Dots only on displayed rows 2 and 5 (top boundary is row 1).
  \foreach \row in {1,4} {
    \node at (-1.5,-\row) {$\cdots$};
    \node at (16.5,-\row) {$\cdots$};
  }
  % Abstract diamond, separated from the eight-column frieze.
  % Redistribute 0.5 cm from the diamond gap to the frieze spacing.
  % Keep the diamond's size; total picture width is 16.82 cm.
  \begin{scope}[x=0.72cm,xshift=4.68333mm]
    \node at (18.5,-1) {$b$};
    \node at (17.25,-2) {$a$};
    \node at (19.75,-2) {$d$};
    \node at (18.5,-3) {$c$};
  \end{scope}
\end{tikzpicture}
\caption{A Coxeter frieze.  Each diamond satisfies the local relation $ad = bc+1$.  The triangle is a fundamental domain.}
\label{fig:coxeter_frieze}
\end{figure}
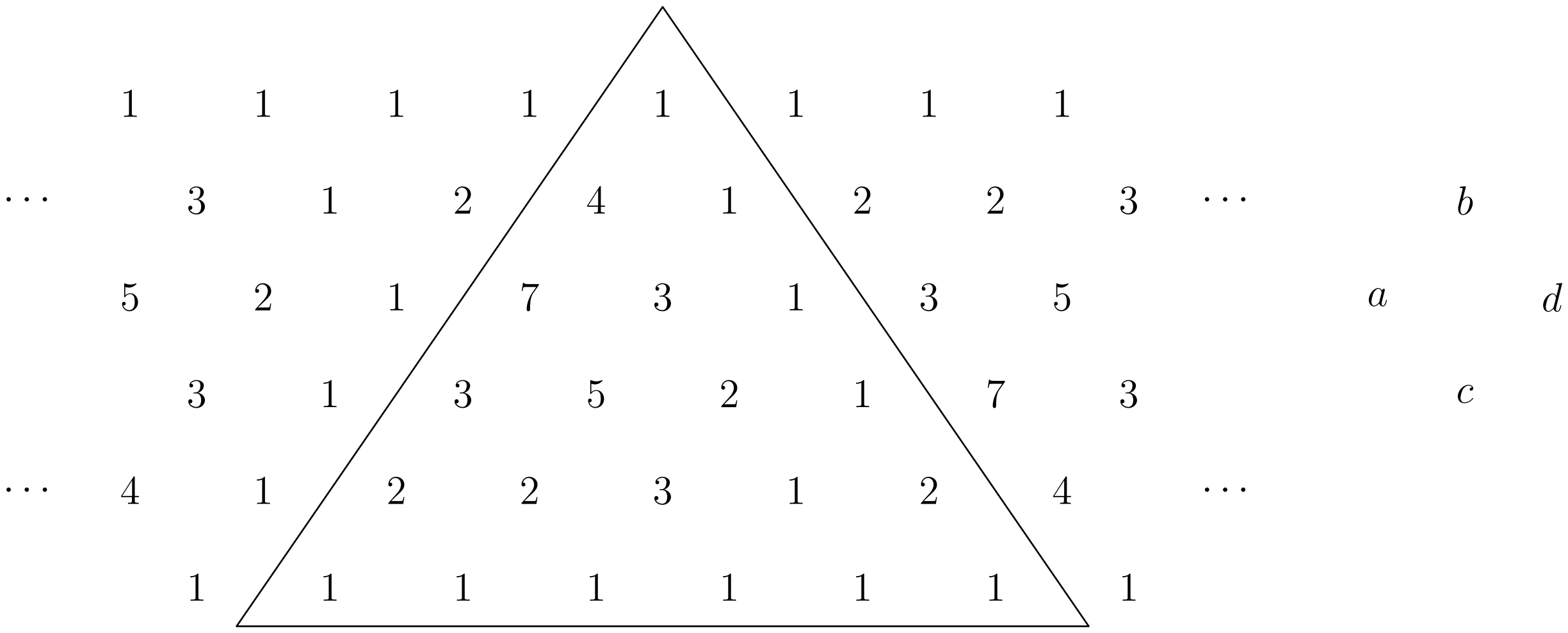

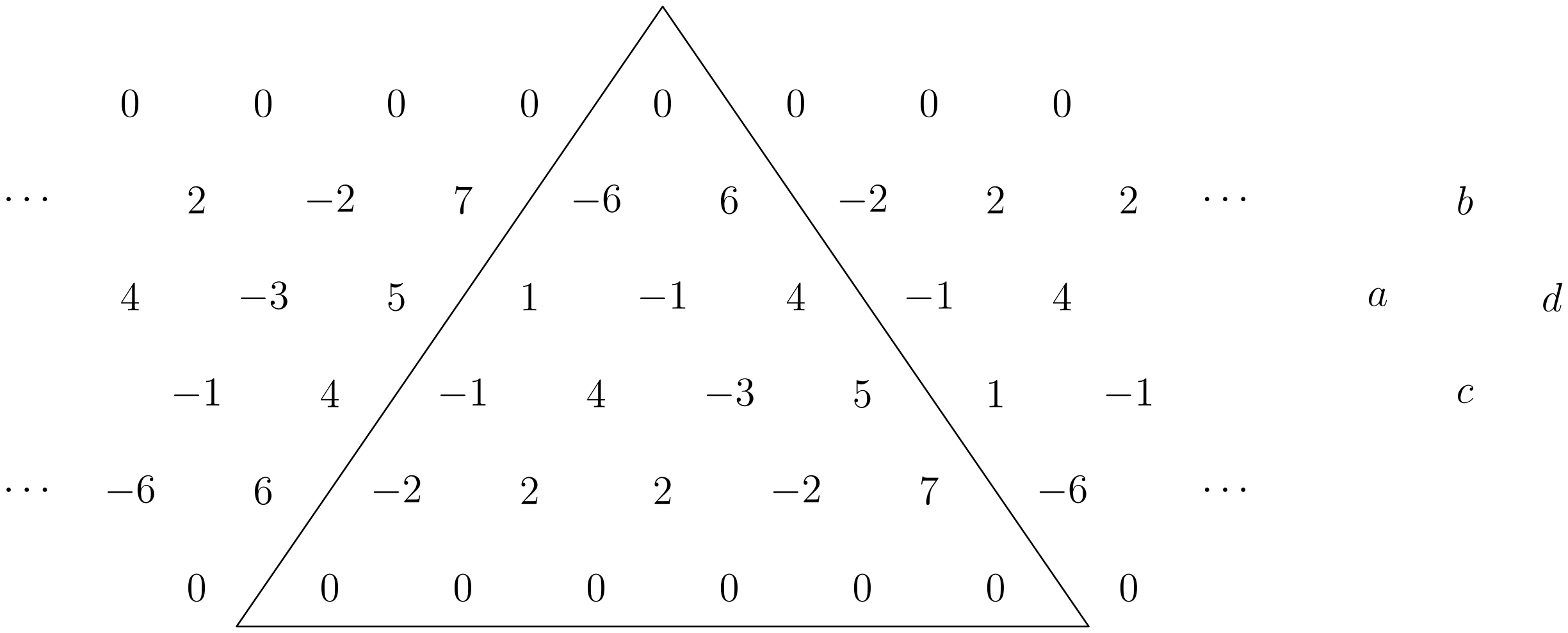
\begin{figure}[p]
\centering
% Tropical frieze of type A_4 (width 4, period 7).
% Constructed on a heptagon with fan values
% f(2,4)=2, f(2,5)=-3, f(2,6)=4, f(2,0)=-2 and boundary values zero.
% All 35 tropical Ptolemy relations and all 28 local diamonds in one
% horizontal period have been checked.
% Eight entries per row; spacing matches the Coxeter frieze above.
\begin{tikzpicture}[x=0.687778cm,y=1.00cm,
  every node/.style={anchor=center,align=center,text width=1.10cm,
    inner sep=0pt,outer sep=0pt}]
  % Fundamental region: one occurrence of each of the 21 heptagon pairs.
  % Apex entry at (8,0) is {0,6}; the outline clears the boundary labels.
  \draw[line width=0.5pt,line join=round]
    (8,1) -- (1.6,-5.4) -- (14.4,-5.4) -- cycle;
  % Row 0 (boundary)
  \foreach \entry [count=\col from 0] in {0,0,0,0,0,0,0,0}
    \node at ({2*\col+0},0) {$\entry$};
  % Row 1
  \foreach \entry [count=\col from 0] in {2,-2,7,-6,6,-2,2,2}
    \node at ({2*\col+1},-1) {$\entry$};
  % Row 2
  \foreach \entry [count=\col from 0] in {4,-3,5,1,-1,4,-1,4}
    \node at ({2*\col+0},-2) {$\entry$};
  % Row 3
  \foreach \entry [count=\col from 0] in {-1,4,-1,4,-3,5,1,-1}
    \node at ({2*\col+1},-3) {$\entry$};
  % Row 4
  \foreach \entry [count=\col from 0] in {-6,6,-2,2,2,-2,7,-6}
    \node at ({2*\col+0},-4) {$\entry$};
  % Row 5 (boundary)
  \foreach \entry [count=\col from 0] in {0,0,0,0,0,0,0,0}
    \node at ({2*\col+1},-5) {$\entry$};
  % Dots only on displayed rows 2 and 5.
  \foreach \row in {1,4} {
    \node at (-1.5,-\row) {$\cdots$};
    \node at (16.5,-\row) {$\cdots$};
  }
  % Abstract diamond, in the same position as in the first figure.
  % Redistribute 0.5 cm from the diamond gap to the frieze spacing.
  % Keep the diamond's size; total picture width is 16.82 cm.
  \begin{scope}[x=0.72cm,xshift=4.68333mm]
    \node at (18.5,-1) {$b$};
    \node at (17.25,-2) {$a$};
    \node at (19.75,-2) {$d$};
    \node at (18.5,-3) {$c$};
  \end{scope}
\end{tikzpicture}
\caption{A tropical frieze.  Each diamond satisfies the tropical local relation $a + d = \max \{ b + c,0 \}$.  The triangle is a fundamental domain.}
\label{fig:tropical_frieze}
\end{figure}

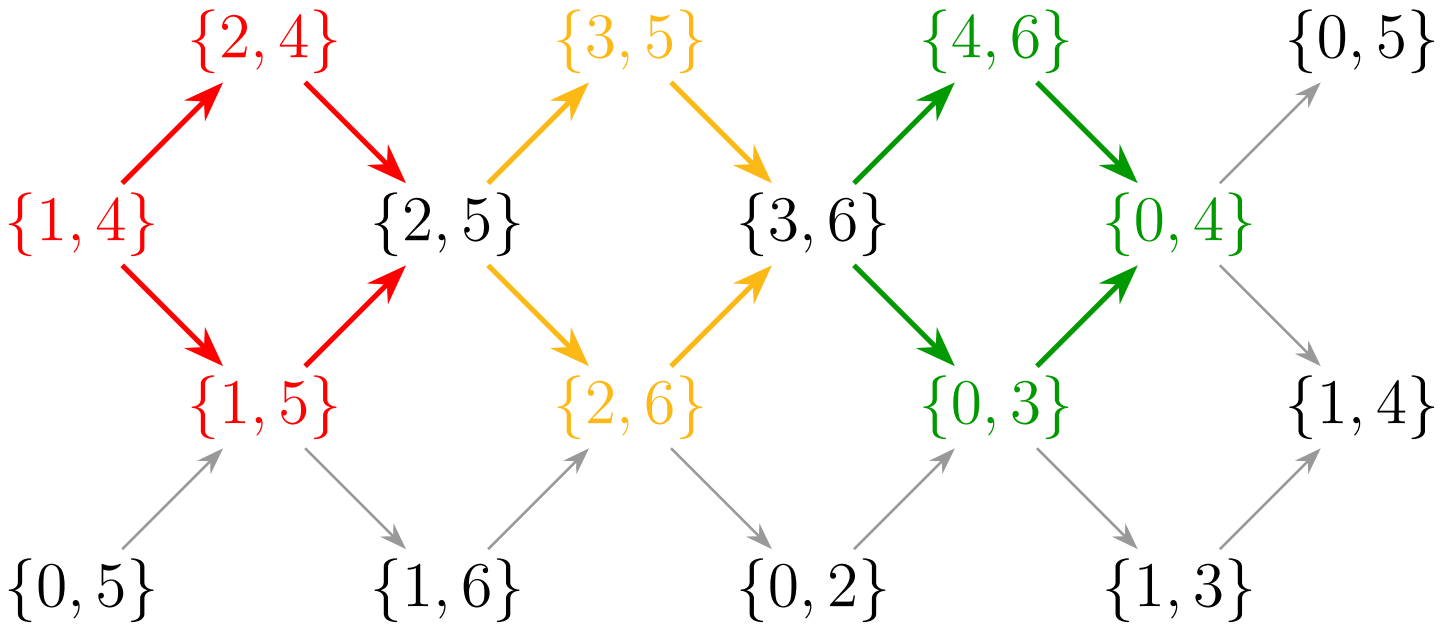
\begin{figure}[p]
\centering
% The four interior rows of Figure 7, with the same cyclic coordinates.
% Only the two vertices in the first column recur, in reverse order at the right.
% Equal horizontal and vertical units make every arrow exactly 45 degrees.
\begin{tikzpicture}[x=1.21cm,y=1.21cm,
  every node/.style={anchor=center,align=center,text width=1.10cm,
    inner sep=0pt,outer sep=0pt},
  ar arrow/.style={-{Stealth[length=1.8mm,width=1.25mm]},
    line width=0.5pt,draw=black!40,shorten <=2.42pt,shorten >=2.42pt},
  mesh arrow/.style={-{Stealth[length=2.662mm,width=1.936mm]},
    line width=0.968pt,draw=#1,
    shorten <=2.42pt,shorten >=2.42pt}]
  % Three consecutive meshes. Common endpoints are left black.
  \foreach \first/\second/\ink [count=\col from 0] in
    {2/4/red,3/5/yellow!40!orange,4/6/green!60!black,0/5/black}
    \node[text=\ink] (ca4-1-\col) at ({2*\col+1},-1) {$\{\first,\second\}$};
  \foreach \first/\second/\ink [count=\col from 0] in
    {1/4/red,2/5/black,3/6/black,0/4/green!60!black}
    \node[text=\ink] (ca4-2-\col) at ({2*\col},-2) {$\{\first,\second\}$};
  \foreach \first/\second/\ink [count=\col from 0] in
    {1/5/red,2/6/yellow!40!orange,0/3/green!60!black,1/4/black}
    \node[text=\ink] (ca4-3-\col) at ({2*\col+1},-3) {$\{\first,\second\}$};
  \foreach \first/\second [count=\col from 0] in
    {0/5,1/6,0/2,1/3}
    \node (ca4-4-\col) at ({2*\col},-4) {$\{\first,\second\}$};
  \foreach \col in {0,...,3}
    \draw[ar arrow] (ca4-4-\col) -- (ca4-3-\col);
  \foreach \col/\nextcol in {0/1,1/2,2/3}
    \draw[ar arrow] (ca4-3-\col) -- (ca4-4-\nextcol);
  \foreach \row in {1,3}
    \draw[ar arrow] (ca4-2-3) -- (ca4-\row-3);
  \foreach \col/\nextcol/\ink in {0/1/red,1/2/yellow!40!orange,2/3/green!60!black} {
    \foreach \row in {1,3} {
      \draw[mesh arrow=\ink] (ca4-2-\col) -- (ca4-\row-\col);
      \draw[mesh arrow=\ink] (ca4-\row-\col) -- (ca4-2-\nextcol);
    }
  }
\end{tikzpicture}
\caption{The Auslander--Reiten quiver of the cluster category $\cC( A_4 )$.  See Remark \ref{rmk:tropical_friezes}.  Vertices with identical labels are identified, and three meshes are highlighted.  This is a periodic two dimensional grid.  }
\label{fig:AR_quiver_C_A_4}
\end{figure}

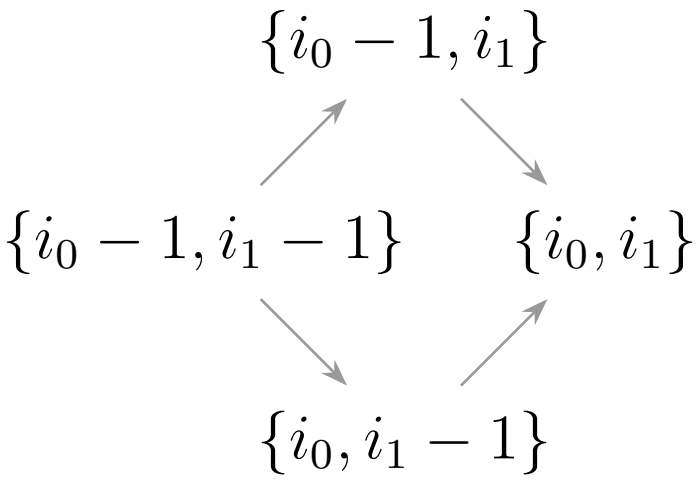
\begin{figure}[p]
\centering
% Both paths increase one coordinate at each step.
\begin{tikzpicture}[
  mesh arrow/.style={-{Stealth[length=1.8mm,width=1.25mm]},
    line width=0.5pt,draw=black!40,shorten <=2.42pt,shorten >=2.42pt},
  every node/.style={anchor=center,inner sep=3pt,outer sep=0pt}]
  \node (mesh-start) at (-1.475,0) {$\{i_0-1,i_1-1\}$};
  \node (mesh-upper) at (-0.15,1.325) {$\{i_0-1,i_1\}$};
  \node (mesh-lower) at (-0.15,-1.325) {$\{i_0,i_1-1\}$};
  \node (mesh-end) at (1.175,0) {$\{i_0,i_1\}$};
  \draw[mesh arrow] (mesh-start) -- (mesh-upper);
  \draw[mesh arrow] (mesh-start) -- (mesh-lower);
  \draw[mesh arrow] (mesh-upper) -- (mesh-end);
  \draw[mesh arrow] (mesh-lower) -- (mesh-end);
\end{tikzpicture}
\caption{A mesh of the Auslander--Reiten quiver of $\cC( A_n )$, see Figure \ref{fig:AR_quiver_C_A_4}.  The diamonds of a tropical frieze also look like this, see Figure \ref{fig:frieze_coordinates}.}
\label{fig:mesh}
\end{figure}

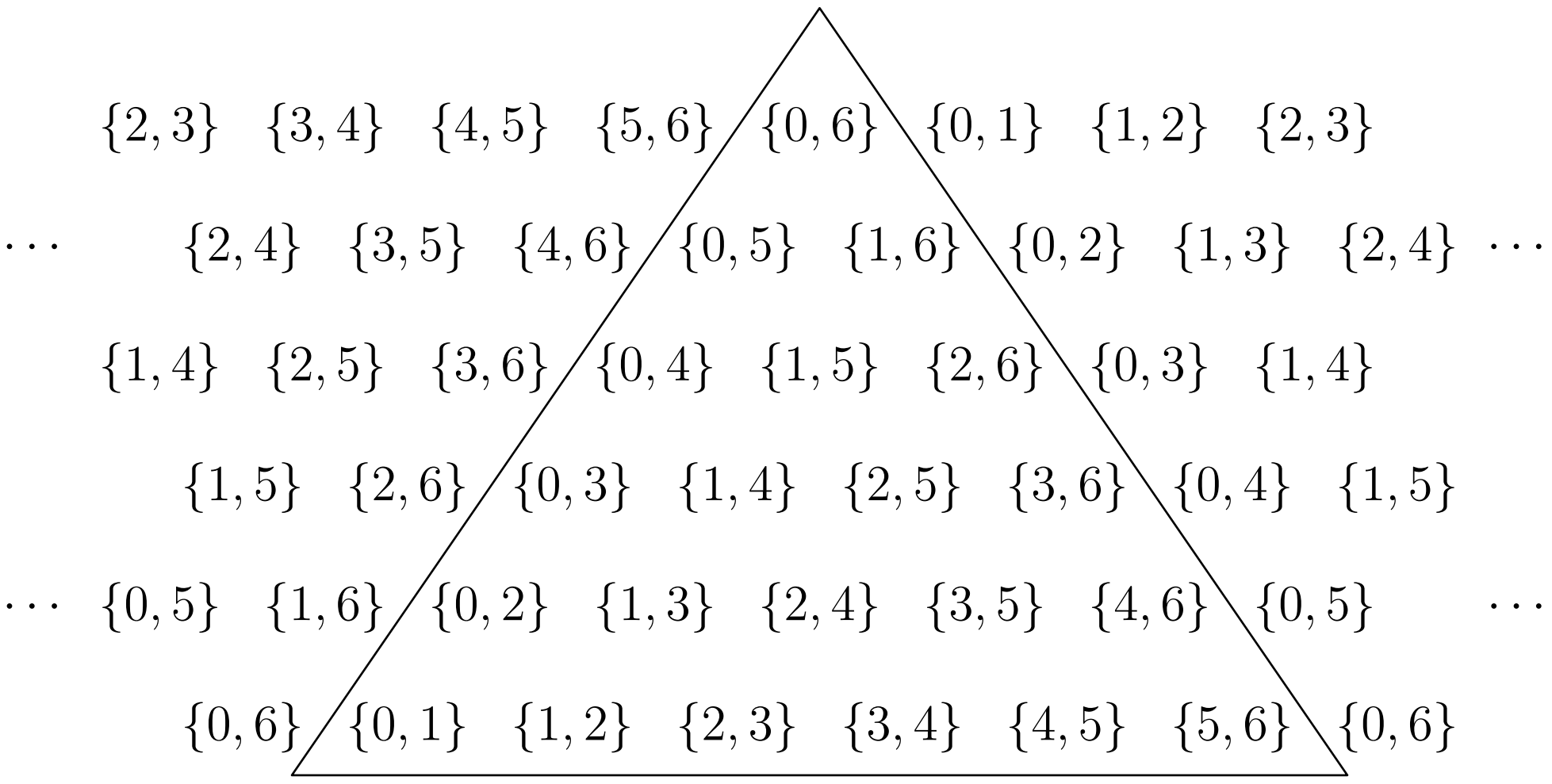
\begin{figure}[p]
\centering
% Heptagon coordinates for the two friezes above.
% Vertices are 0,...,6 in cyclic order; unordered pairs are printed
% with the smaller representative first.
% At row r and column c (both starting at zero), the pair is
% {c-floor(r/2)+2, c-floor(r/2)+r+3}, reduced modulo 7.
% The same six rows, eight columns and spacing
% are used as above, with the same font size throughout.
\begin{tikzpicture}[x=0.687778cm,y=1.00cm,
  every node/.style={anchor=center,align=center,text width=1.10cm,
    inner sep=0pt,outer sep=0pt}]
  % Fundamental region: one occurrence of each of the 21 heptagon pairs.
  % Apex entry at (8,0) is {0,6}; the outline clears the boundary labels.
  \draw[line width=0.5pt,line join=round]
    (8,1) -- (1.6,-5.4) -- (14.4,-5.4) -- cycle;
  % Row 0 (polygon edges)
  \foreach \first/\second [count=\col from 0] in
    {2/3,3/4,4/5,5/6,0/6,0/1,1/2,2/3}
    \node (grid3-0-\col) at ({2*\col+0},0) {$\{\first,\second\}$};
  % Row 1
  \foreach \first/\second [count=\col from 0] in
    {2/4,3/5,4/6,0/5,1/6,0/2,1/3,2/4}
    \node (grid3-1-\col) at ({2*\col+1},-1) {$\{\first,\second\}$};
  % Row 2
  \foreach \first/\second [count=\col from 0] in
    {1/4,2/5,3/6,0/4,1/5,2/6,0/3,1/4}
    \node (grid3-2-\col) at ({2*\col+0},-2) {$\{\first,\second\}$};
  % Row 3
  \foreach \first/\second [count=\col from 0] in
    {1/5,2/6,0/3,1/4,2/5,3/6,0/4,1/5}
    \node (grid3-3-\col) at ({2*\col+1},-3) {$\{\first,\second\}$};
  % Row 4
  \foreach \first/\second [count=\col from 0] in
    {0/5,1/6,0/2,1/3,2/4,3/5,4/6,0/5}
    \node (grid3-4-\col) at ({2*\col+0},-4) {$\{\first,\second\}$};
  % Row 5 (polygon edges)
  \foreach \first/\second [count=\col from 0] in
    {0/6,0/1,1/2,2/3,3/4,4/5,5/6,0/6}
    \node (grid3-5-\col) at ({2*\col+1},-5) {$\{\first,\second\}$};
  % Dots only on displayed rows 2 and 5.
  \foreach \row in {1,4} {
    \node at (-1.5,-\row) {$\cdots$};
    \node at (16.5,-\row) {$\cdots$};
  }
\end{tikzpicture}
\caption{A tropical frieze with labels given by $\verticesextended_7$.  In general, the entries in a tropical frieze can be labelled by the elements of $\verticesextended_N$ such that each label occurs precisely once in the triangular fundamental domain, see Remark \ref{rmk:tropical_friezes}.}
\label{fig:frieze_coordinates}
\end{figure}

\begin{figure}[p]
\centering
\begin{tikzpicture}[line join=round]
  \foreach \k in {0,...,39}
    \coordinate (v\k) at ({9*\k}:3.2cm);
  \draw[black!60,line width=0.5pt]
    (v0) foreach \k in {1,...,39} { -- (v\k) } -- cycle;

  % The four sides of the quadrilateral and its two crossing diagonals.
  \draw[line width=0.65pt] (v15) -- (v25) -- (v37) -- (v5) -- cycle;
  \draw[line width=0.65pt] (v15) -- (v37) (v25) -- (v5);
  \foreach \k/\name in {15/i_1,25/j_1,37/i_0,5/j_0} {
    \fill (v\k) circle (1.8pt);
    \node at ({9*\k}:3.65cm) {$\name$};
  }
\end{tikzpicture}
\caption{This configuration where $\{ i_0,i_1 \}$ and $\{ j_0,j_1 \}$ cross gives the tropical Ptolemy relation $f( i_0,i_1 ) + f( j_0,j_1 ) = \max \big\{ f( i_0,j_1 ) + f( i_1,j_0 ),f( i_0,j_0 ) + f( i_1,j_1 ) \big\}$.}
\label{fig:Ptolemy}
\end{figure}
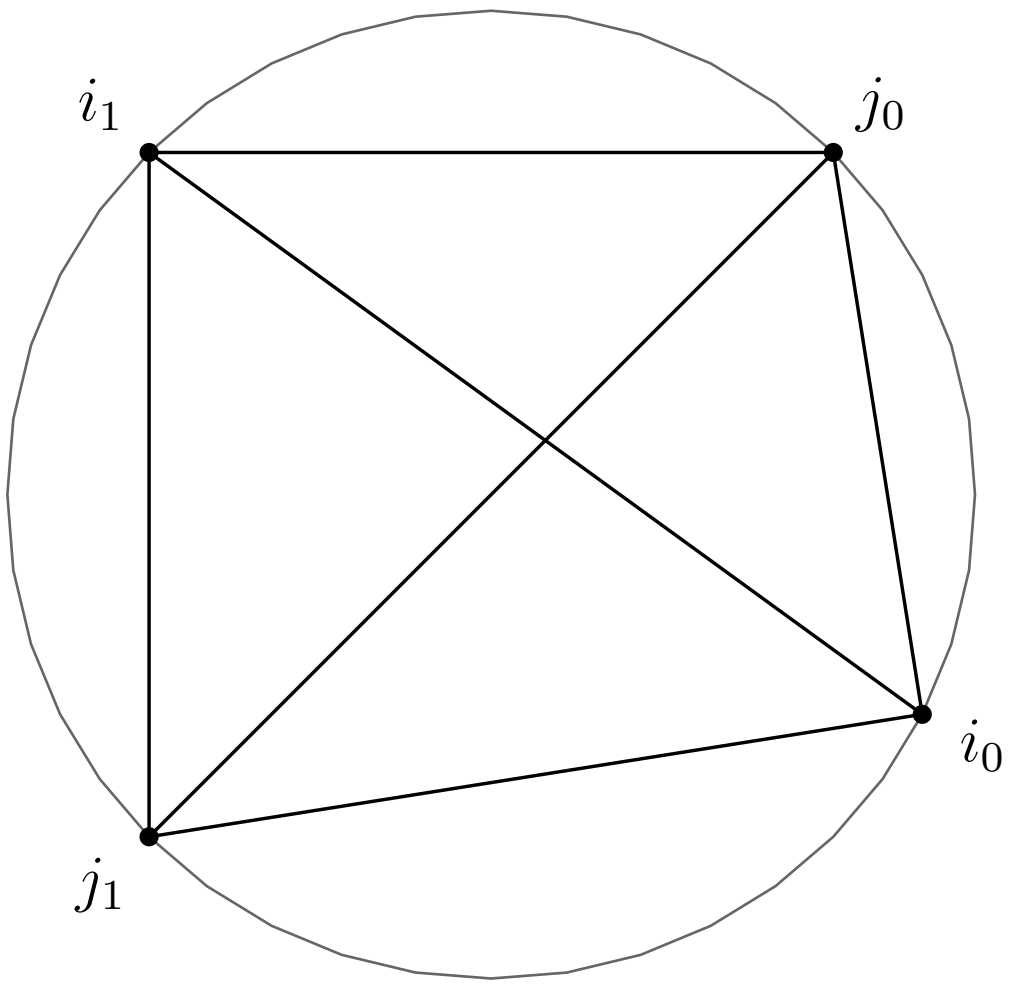

\begin{figure}[p]
\centering
% There are 30 distinct vertices, 34 displayed nodes, and 54 arrows.
% Deleted crossings are closed; remaining crossings are recalculated.
% The viewing direction toward the reader is (-1,4,-3) in lifted coordinates.
\scalebox{0.73}{%
\begin{tikzpicture}[
  every node/.style={anchor=center,align=center,font=\normalsize,
    text width=1.40cm,text height=0.32cm,text depth=0.12cm,
    minimum height=0.45cm,inner sep=0pt,outer sep=0.5pt,fill=white},
  extended grid edge/.style={-{Stealth[length=1.8mm,width=1.25mm]},
    line width=0.5pt,draw=black!40,shorten <=1pt,shorten >=1pt},
  highlighted cube edge/.style={-{Stealth[length=2.662mm,width=1.936mm]},
    line width=0.968pt,shorten <=1pt,shorten >=1pt,
    preaction={draw=white,line width=2.4pt,-}}]
  \node (induced10-3) at (0,4.628571) {$\{1,3,5\}$};
  \node (induced10-4) at (0,-3.085714) {$\{0,2,7\}$};
  \node (induced10-5) at (0,-1.542857) {$\{0,3,6\}$};
  \node (induced10-8) at (0,-6.171429) {$\{4,6,8\}$};
  \node[text=red] (induced10-12) at (1.73,2.057143) {$\{1,3,6\}$};
  \node[text=red] (induced10-15) at (1.73,-4.114286) {$\{0,3,7\}$};
  \node[text=red] (induced10-16) at (1.73,-2.571429) {$\{0,4,6\}$};
  \node[text=red] (induced10-22) at (3.46,-0.514286) {$\{1,3,7\}$};
  \node[text=red] (induced10-23) at (3.46,1.028571) {$\{1,4,6\}$};
  \node[text=red] (induced10-25) at (3.46,-5.142857) {$\{0,4,7\}$};
  \node (induced10-31) at (5.19,4.628571) {$\{2,4,6\}$};
  \node (induced10-32) at (5.19,-3.085714) {$\{1,3,8\}$};
  \node (induced10-33) at (5.19,-1.542857) {$\{1,4,7\}$};
  \node (induced10-36) at (5.19,-6.171429) {$\{0,5,7\}$};
  \node[text=yellow!40!orange] (induced10-40) at (6.92,2.057143) {$\{2,4,7\}$};
  \node[text=yellow!40!orange] (induced10-43) at (6.92,-4.114286) {$\{1,4,8\}$};
  \node[text=yellow!40!orange] (induced10-44) at (6.92,-2.571429) {$\{1,5,7\}$};
  \node[text=yellow!40!orange] (induced10-50) at (8.65,-0.514286) {$\{2,4,8\}$};
  \node[text=yellow!40!orange] (induced10-51) at (8.65,1.028571) {$\{2,5,7\}$};
  \node[text=yellow!40!orange] (induced10-53) at (8.65,-5.142857) {$\{1,5,8\}$};
  \node (induced10-59) at (10.38,4.628571) {$\{3,5,7\}$};
  \node (induced10-60) at (10.38,-3.085714) {$\{0,2,4\}$};
  \node (induced10-61) at (10.38,-1.542857) {$\{2,5,8\}$};
  \node (induced10-64) at (10.38,-6.171429) {$\{1,6,8\}$};
  \node[text=green!60!black] (induced10-68) at (12.11,2.057143) {$\{3,5,8\}$};
  \node[text=green!60!black] (induced10-71) at (12.11,-4.114286) {$\{0,2,5\}$};
  \node[text=green!60!black] (induced10-72) at (12.11,-2.571429) {$\{2,6,8\}$};
  \node[text=green!60!black] (induced10-78) at (13.84,-0.514286) {$\{0,3,5\}$};
  \node[text=green!60!black] (induced10-79) at (13.84,1.028571) {$\{3,6,8\}$};
  \node[text=green!60!black] (induced10-81) at (13.84,-5.142857) {$\{0,2,6\}$};
  \node (induced10-87) at (15.57,4.628571) {$\{4,6,8\}$};
  \node (induced10-88) at (15.57,-3.085714) {$\{1,3,5\}$};
  \node (induced10-89) at (15.57,-1.542857) {$\{0,3,6\}$};
  \node (induced10-92) at (15.57,-6.171429) {$\{0,2,7\}$};
  \begin{scope}[on background layer]
    \fill[fill=red!6!white] (induced10-5.center) -- (induced10-12.center)
      -- (induced10-23.center) -- (induced10-16.center) -- cycle;
    \fill[fill=red!12!white] (induced10-5.center) -- (induced10-16.center)
      -- (induced10-25.center) -- (induced10-15.center) -- cycle;
    \fill[fill=red!18!white] (induced10-16.center) -- (induced10-23.center)
      -- (induced10-33.center) -- (induced10-25.center) -- cycle;
    \fill[fill=yellow!40!orange!6!white] (induced10-33.center) -- (induced10-40.center)
      -- (induced10-51.center) -- (induced10-44.center) -- cycle;
    \fill[fill=yellow!40!orange!12!white] (induced10-33.center) -- (induced10-44.center)
      -- (induced10-53.center) -- (induced10-43.center) -- cycle;
    \fill[fill=yellow!40!orange!18!white] (induced10-44.center) -- (induced10-51.center)
      -- (induced10-61.center) -- (induced10-53.center) -- cycle;
    \fill[fill=green!60!black!6!white] (induced10-61.center) -- (induced10-68.center)
      -- (induced10-79.center) -- (induced10-72.center) -- cycle;
    \fill[fill=green!60!black!12!white] (induced10-61.center) -- (induced10-72.center)
      -- (induced10-81.center) -- (induced10-71.center) -- cycle;
    \fill[fill=green!60!black!18!white] (induced10-72.center) -- (induced10-79.center)
      -- (induced10-89.center) -- (induced10-81.center) -- cycle;
    \draw[extended grid edge] (induced10-3) -- (induced10-12);
    % Arrow 4--15: gaps behind surviving foreground edges.
    \path (induced10-4.center) -- (induced10-15.center)
      coordinate[pos=0.64913591] (induced10cut-1-0-a);
    \path (induced10-4.center) -- (induced10-15.center)
      coordinate[pos=0.68419756] (induced10cut-1-0-b);
    \draw[extended grid edge,-,shorten <=1pt,shorten >=0pt]
      (induced10-4) -- (induced10cut-1-0-a);
    \draw[extended grid edge,shorten <=0pt,shorten >=0pt]
      (induced10cut-1-0-b) -- (induced10-15);
    % Arrow 22--32: gaps behind surviving foreground edges.
    \path (induced10-22.center) -- (induced10-32.center)
      coordinate[pos=0.72370376] (induced10cut-2-0-a);
    \path (induced10-22.center) -- (induced10-32.center)
      coordinate[pos=0.77629624] (induced10cut-2-0-b);
    \draw[extended grid edge,-,shorten <=1pt,shorten >=0pt]
      (induced10-22) -- (induced10cut-2-0-a);
    \draw[extended grid edge,shorten <=0pt,shorten >=1pt]
      (induced10cut-2-0-b) -- (induced10-32);
    \draw[extended grid edge] (induced10-31) -- (induced10-40);
    % Arrow 32--43: gaps behind surviving foreground edges.
    \path (induced10-32.center) -- (induced10-43.center)
      coordinate[pos=0.64913591] (induced10cut-4-0-a);
    \path (induced10-32.center) -- (induced10-43.center)
      coordinate[pos=0.68419756] (induced10cut-4-0-b);
    \draw[extended grid edge,-,shorten <=1pt,shorten >=0pt]
      (induced10-32) -- (induced10cut-4-0-a);
    \draw[extended grid edge,shorten <=0pt,shorten >=0pt]
      (induced10cut-4-0-b) -- (induced10-43);
    % Arrow 50--60: gaps behind surviving foreground edges.
    \path (induced10-50.center) -- (induced10-60.center)
      coordinate[pos=0.72370376] (induced10cut-5-0-a);
    \path (induced10-50.center) -- (induced10-60.center)
      coordinate[pos=0.77629624] (induced10cut-5-0-b);
    \draw[extended grid edge,-,shorten <=1pt,shorten >=0pt]
      (induced10-50) -- (induced10cut-5-0-a);
    \draw[extended grid edge,shorten <=0pt,shorten >=1pt]
      (induced10cut-5-0-b) -- (induced10-60);
    \draw[extended grid edge] (induced10-59) -- (induced10-68);
    % Arrow 60--71: gaps behind surviving foreground edges.
    \path (induced10-60.center) -- (induced10-71.center)
      coordinate[pos=0.64913591] (induced10cut-7-0-a);
    \path (induced10-60.center) -- (induced10-71.center)
      coordinate[pos=0.68419756] (induced10cut-7-0-b);
    \draw[extended grid edge,-,shorten <=1pt,shorten >=0pt]
      (induced10-60) -- (induced10cut-7-0-a);
    \draw[extended grid edge,shorten <=0pt,shorten >=0pt]
      (induced10cut-7-0-b) -- (induced10-71);
    % Arrow 78--88: gaps behind surviving foreground edges.
    \path (induced10-78.center) -- (induced10-88.center)
      coordinate[pos=0.72370376] (induced10cut-8-0-a);
    \path (induced10-78.center) -- (induced10-88.center)
      coordinate[pos=0.77629624] (induced10cut-8-0-b);
    \draw[extended grid edge,-,shorten <=1pt,shorten >=0pt]
      (induced10-78) -- (induced10cut-8-0-a);
    \draw[extended grid edge,shorten <=0pt,shorten >=1pt]
      (induced10cut-8-0-b) -- (induced10-88);
    \draw[extended grid edge] (induced10-8) -- (induced10-16);
    \draw[extended grid edge] (induced10-23) -- (induced10-31);
    \draw[extended grid edge] (induced10-25) -- (induced10-36);
    \draw[extended grid edge] (induced10-36) -- (induced10-44);
    \draw[extended grid edge] (induced10-51) -- (induced10-59);
    \draw[extended grid edge] (induced10-53) -- (induced10-64);
    \draw[extended grid edge] (induced10-64) -- (induced10-72);
    \draw[extended grid edge] (induced10-79) -- (induced10-87);
    \draw[extended grid edge] (induced10-81) -- (induced10-92);
    \begin{scope}[highlighted cube edge/.append style={draw=red}]
    \draw[highlighted cube edge] (induced10-5) -- (induced10-12);
    \draw[highlighted cube edge] (induced10-5) -- (induced10-16);
    % Arrow 5--15: gaps behind surviving foreground edges.
    \path (induced10-5.center) -- (induced10-15.center)
      coordinate[pos=0.72370380] (induced10cut-20-0-a);
    \path (induced10-5.center) -- (induced10-15.center)
      coordinate[pos=0.77629628] (induced10cut-20-0-b);
    \draw[highlighted cube edge,-,shorten <=1pt,shorten >=0pt]
      (induced10-5) -- (induced10cut-20-0-a);
    \draw[highlighted cube edge,shorten <=0pt,shorten >=1pt]
      (induced10cut-20-0-b) -- (induced10-15);
    \draw[highlighted cube edge] (induced10-12) -- (induced10-23);
    % Arrow 12--22: gaps behind surviving foreground edges.
    \path (induced10-12.center) -- (induced10-22.center)
      coordinate[pos=0.72370380] (induced10cut-22-0-a);
    \path (induced10-12.center) -- (induced10-22.center)
      coordinate[pos=0.77629628] (induced10cut-22-0-b);
    \draw[highlighted cube edge,dash pattern=on 2pt off 2pt,-,shorten <=1pt,shorten >=0pt]
      (induced10-12) -- (induced10cut-22-0-a);
    \draw[highlighted cube edge,dash pattern=on 2pt off 2pt,shorten <=0pt,shorten >=1pt]
      (induced10cut-22-0-b) -- (induced10-22);
    \draw[highlighted cube edge] (induced10-16) -- (induced10-23);
    \draw[highlighted cube edge] (induced10-16) -- (induced10-25);
    \draw[highlighted cube edge] (induced10-23) -- (induced10-33);
    % Arrow 15--22: gaps behind surviving foreground edges.
    \path (induced10-15.center) -- (induced10-22.center)
      coordinate[pos=0.22959551] (induced10cut-26-0-a);
    \path (induced10-15.center) -- (induced10-22.center)
      coordinate[pos=0.27040449] (induced10cut-26-0-b);
    \draw[highlighted cube edge,dash pattern=on 2pt off 2pt,-,shorten <=1pt,shorten >=0pt]
      (induced10-15) -- (induced10cut-26-0-a);
    \draw[highlighted cube edge,dash pattern=on 2pt off 2pt,shorten <=0pt,shorten >=1pt]
      (induced10cut-26-0-b) -- (induced10-22);
    \draw[highlighted cube edge] (induced10-15) -- (induced10-25);
    \draw[highlighted cube edge,dash pattern=on 2pt off 2pt] (induced10-22) -- (induced10-33);
    \draw[highlighted cube edge] (induced10-25) -- (induced10-33);
    \end{scope}
    \begin{scope}[highlighted cube edge/.append style={draw=yellow!40!orange}]
    \draw[highlighted cube edge] (induced10-33) -- (induced10-40);
    \draw[highlighted cube edge] (induced10-33) -- (induced10-44);
    % Arrow 33--43: gaps behind surviving foreground edges.
    \path (induced10-33.center) -- (induced10-43.center)
      coordinate[pos=0.72370380] (induced10cut-32-0-a);
    \path (induced10-33.center) -- (induced10-43.center)
      coordinate[pos=0.77629628] (induced10cut-32-0-b);
    \draw[highlighted cube edge,-,shorten <=1pt,shorten >=0pt]
      (induced10-33) -- (induced10cut-32-0-a);
    \draw[highlighted cube edge,shorten <=0pt,shorten >=1pt]
      (induced10cut-32-0-b) -- (induced10-43);
    \draw[highlighted cube edge] (induced10-40) -- (induced10-51);
    % Arrow 40--50: gaps behind surviving foreground edges.
    \path (induced10-40.center) -- (induced10-50.center)
      coordinate[pos=0.72370380] (induced10cut-34-0-a);
    \path (induced10-40.center) -- (induced10-50.center)
      coordinate[pos=0.77629628] (induced10cut-34-0-b);
    \draw[highlighted cube edge,dash pattern=on 2pt off 2pt,-,shorten <=1pt,shorten >=0pt]
      (induced10-40) -- (induced10cut-34-0-a);
    \draw[highlighted cube edge,dash pattern=on 2pt off 2pt,shorten <=0pt,shorten >=1pt]
      (induced10cut-34-0-b) -- (induced10-50);
    \draw[highlighted cube edge] (induced10-44) -- (induced10-51);
    \draw[highlighted cube edge] (induced10-44) -- (induced10-53);
    \draw[highlighted cube edge] (induced10-51) -- (induced10-61);
    % Arrow 43--50: gaps behind surviving foreground edges.
    \path (induced10-43.center) -- (induced10-50.center)
      coordinate[pos=0.22959551] (induced10cut-38-0-a);
    \path (induced10-43.center) -- (induced10-50.center)
      coordinate[pos=0.27040449] (induced10cut-38-0-b);
    \draw[highlighted cube edge,dash pattern=on 2pt off 2pt,-,shorten <=1pt,shorten >=0pt]
      (induced10-43) -- (induced10cut-38-0-a);
    \draw[highlighted cube edge,dash pattern=on 2pt off 2pt,shorten <=0pt,shorten >=1pt]
      (induced10cut-38-0-b) -- (induced10-50);
    \draw[highlighted cube edge] (induced10-43) -- (induced10-53);
    \draw[highlighted cube edge,dash pattern=on 2pt off 2pt] (induced10-50) -- (induced10-61);
    \draw[highlighted cube edge] (induced10-53) -- (induced10-61);
    \end{scope}
    \begin{scope}[highlighted cube edge/.append style={draw=green!60!black}]
    \draw[highlighted cube edge] (induced10-61) -- (induced10-68);
    \draw[highlighted cube edge] (induced10-61) -- (induced10-72);
    % Arrow 61--71: gaps behind surviving foreground edges.
    \path (induced10-61.center) -- (induced10-71.center)
      coordinate[pos=0.72370380] (induced10cut-44-0-a);
    \path (induced10-61.center) -- (induced10-71.center)
      coordinate[pos=0.77629628] (induced10cut-44-0-b);
    \draw[highlighted cube edge,-,shorten <=1pt,shorten >=0pt]
      (induced10-61) -- (induced10cut-44-0-a);
    \draw[highlighted cube edge,shorten <=0pt,shorten >=1pt]
      (induced10cut-44-0-b) -- (induced10-71);
    \draw[highlighted cube edge] (induced10-68) -- (induced10-79);
    % Arrow 68--78: gaps behind surviving foreground edges.
    \path (induced10-68.center) -- (induced10-78.center)
      coordinate[pos=0.72370380] (induced10cut-46-0-a);
    \path (induced10-68.center) -- (induced10-78.center)
      coordinate[pos=0.77629628] (induced10cut-46-0-b);
    \draw[highlighted cube edge,dash pattern=on 2pt off 2pt,-,shorten <=1pt,shorten >=0pt]
      (induced10-68) -- (induced10cut-46-0-a);
    \draw[highlighted cube edge,dash pattern=on 2pt off 2pt,shorten <=0pt,shorten >=1pt]
      (induced10cut-46-0-b) -- (induced10-78);
    \draw[highlighted cube edge] (induced10-72) -- (induced10-79);
    \draw[highlighted cube edge] (induced10-72) -- (induced10-81);
    \draw[highlighted cube edge] (induced10-79) -- (induced10-89);
    % Arrow 71--78: gaps behind surviving foreground edges.
    \path (induced10-71.center) -- (induced10-78.center)
      coordinate[pos=0.22959551] (induced10cut-50-0-a);
    \path (induced10-71.center) -- (induced10-78.center)
      coordinate[pos=0.27040449] (induced10cut-50-0-b);
    \draw[highlighted cube edge,dash pattern=on 2pt off 2pt,-,shorten <=1pt,shorten >=0pt]
      (induced10-71) -- (induced10cut-50-0-a);
    \draw[highlighted cube edge,dash pattern=on 2pt off 2pt,shorten <=0pt,shorten >=1pt]
      (induced10cut-50-0-b) -- (induced10-78);
    \draw[highlighted cube edge] (induced10-71) -- (induced10-81);
    \draw[highlighted cube edge,dash pattern=on 2pt off 2pt] (induced10-78) -- (induced10-89);
    \draw[highlighted cube edge] (induced10-81) -- (induced10-89);
    \end{scope}
  \end{scope}
\end{tikzpicture}%
}
\caption{The Auslander--Reiten quiver of the higher cluster category $\cC( A_4^2 )$.  See Remark \ref{rmk:higher_tropical_friezes} and Example \ref{exa:1}.  Vertices with identical labels are identified, and three meshes are highlighted.  This is a periodic three dimensional grid.  The higher tropical frieze in Figure \ref{fig:higher_tropical_frieze1} is defined on this category.}
\label{fig:AR_quiver_C_A_4^2}
\end{figure}
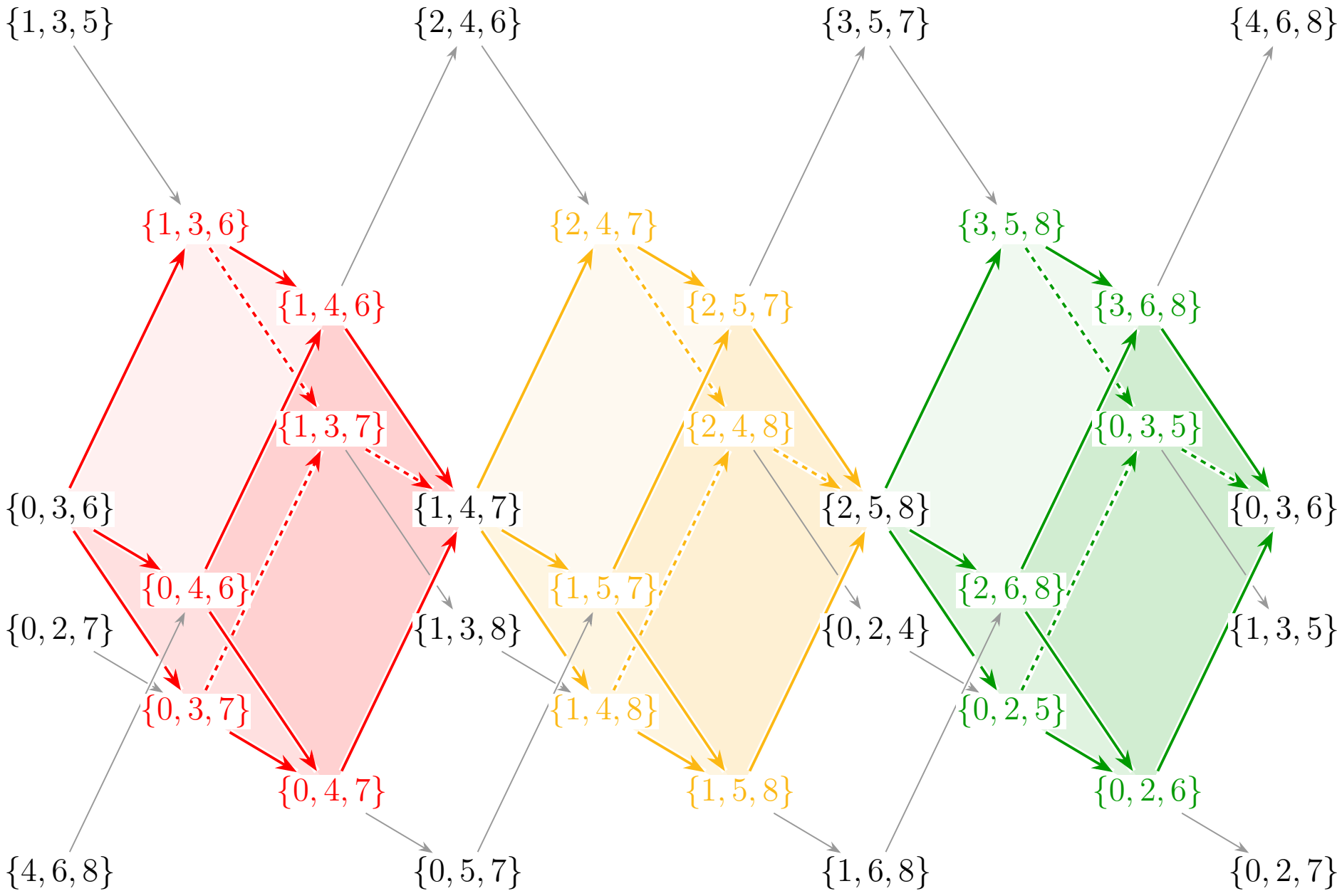

\begin{figure}[p]
\centering
% Subtract one from each entry to use the cyclic set {0,...,9}.
% All 25 vertices are shown once; the nine-object mesh of Figure 11 is red.
\vspace{4mm}
\scalebox{0.73}{%
\thinmuskip=1mu\relax
\begin{tikzpicture}[x=2.40cm,y=2.40cm,
  every node/.style={anchor=center,align=center,font=\normalsize,
    text height=0.31cm,text depth=0.11cm,minimum height=0.42cm,
    inner sep=0pt,inner xsep=0.5pt,outer sep=0pt,fill=white},
  ar grid edge/.style={-{Stealth[length=1.8mm,width=1.25mm]},
    draw=black!40,line width=0.5pt,shorten <=1pt,shorten >=1pt},
  ar mesh edge/.style={-{Stealth[length=2.662mm,width=1.936mm]},
    draw=red,line width=0.968pt,shorten <=1pt,shorten >=1pt,
    preaction={draw=white,line width=2.4pt,solid,-}}]
  \node (argrid10-0-2-4-6) at (1.9396913,2.6697561) {$\{0,2,4,6\}$};
  \node (argrid10-0-2-4-7) at (0.0000000,3.0000000) {$\{0,2,4,7\}$};
  \node (argrid10-0-2-4-8) at (-1.9396913,2.6697561) {$\{0,2,4,8\}$};
  \node[text=red] (argrid10-0-2-5-7) at (-1.1755705,1.6180340) {$\{0,2,5,7\}$};
  \node[text=red] (argrid10-0-2-5-8) at (-2.8531695,0.9270510) {$\{0,2,5,8\}$};
  \node[text=red] (argrid10-0-2-6-8) at (-3.1384865,-1.0197561) {$\{0,2,6,8\}$};
  \node[text=red] (argrid10-0-3-5-7) at (-1.2363735,0.4017221) {$\{0,3,5,7\}$};
  \node[text=red] (argrid10-0-3-5-8) at (-1.9021130,-0.6180340) {$\{0,3,5,8\}$};
  \node[text=red] (argrid10-0-3-6-8) at (-1.7633558,-2.4270510) {$\{0,3,6,8\}$};
  \node (argrid10-0-4-6-8) at (-0.0000000,-3.3000000) {$\{0,4,6,8\}$};
  \node[text=red] (argrid10-1-3-5-7) at (-0.7418241,-0.2410333) {$\{1,3,5,7\}$};
  \node[text=red] (argrid10-1-3-5-8) at (-0.7641208,-1.0517221) {$\{1,3,5,8\}$};
  \node (argrid10-1-3-5-9) at (-0.0000000,-0.7800000) {$\{1,3,5,9\}$};
  \node[text=red] (argrid10-1-3-6-8) at (-0.0000000,-2.0000000) {$\{1,3,6,8\}$};
  \node (argrid10-1-3-6-9) at (0.7641208,-1.0517221) {$\{1,3,6,9\}$};
  \node (argrid10-1-3-7-9) at (0.7418241,-0.2410333) {$\{1,3,7,9\}$};
  \node (argrid10-1-4-6-8) at (1.7633558,-2.4270510) {$\{1,4,6,8\}$};
  \node (argrid10-1-4-6-9) at (1.9021130,-0.6180340) {$\{1,4,6,9\}$};
  \node (argrid10-1-4-7-9) at (1.2363735,0.4017221) {$\{1,4,7,9\}$};
  \node (argrid10-1-5-7-9) at (0.4584725,0.6310333) {$\{1,5,7,9\}$};
  \node (argrid10-2-4-6-8) at (3.1384865,-1.0197561) {$\{2,4,6,8\}$};
  \node (argrid10-2-4-6-9) at (2.8531695,0.9270510) {$\{2,4,6,9\}$};
  \node (argrid10-2-4-7-9) at (1.1755705,1.6180340) {$\{2,4,7,9\}$};
  \node (argrid10-2-5-7-9) at (0.0000000,1.3000000) {$\{2,5,7,9\}$};
  \node (argrid10-3-5-7-9) at (-0.4584725,0.6310333) {$\{3,5,7,9\}$};
  \begin{scope}[on background layer]
    \draw[ar grid edge] (argrid10-0-2-4-6) -- (argrid10-0-2-4-7);
    \draw[ar grid edge] (argrid10-0-2-4-7) -- (argrid10-0-2-5-7);
    \draw[ar grid edge] (argrid10-0-2-4-7) -- (argrid10-0-2-4-8);
    \draw[ar grid edge] (argrid10-0-2-4-8) -- (argrid10-0-2-5-8);
    \draw[ar grid edge] (argrid10-0-3-6-8) -- (argrid10-0-4-6-8);
    \draw[ar grid edge] (argrid10-0-4-6-8) -- (argrid10-1-4-6-8);
    \draw[ar grid edge] (argrid10-1-3-5-8) -- (argrid10-1-3-5-9);
    \draw[ar grid edge] (argrid10-1-3-5-9) -- (argrid10-1-3-6-9);
    \draw[ar grid edge] (argrid10-1-3-6-8) -- (argrid10-1-4-6-8);
    \draw[ar grid edge] (argrid10-1-3-6-8) -- (argrid10-1-3-6-9);
    \draw[ar grid edge] (argrid10-1-3-6-9) -- (argrid10-1-4-6-9);
    \draw[ar grid edge] (argrid10-1-3-6-9) -- (argrid10-1-3-7-9);
    \draw[ar grid edge] (argrid10-1-3-7-9) -- (argrid10-1-4-7-9);
    \draw[ar grid edge] (argrid10-1-4-6-8) -- (argrid10-2-4-6-8);
    \draw[ar grid edge] (argrid10-1-4-6-8) -- (argrid10-1-4-6-9);
    \draw[ar grid edge] (argrid10-1-4-6-9) -- (argrid10-2-4-6-9);
    \draw[ar grid edge] (argrid10-1-4-6-9) -- (argrid10-1-4-7-9);
    \draw[ar grid edge] (argrid10-1-4-7-9) -- (argrid10-2-4-7-9);
    \draw[ar grid edge] (argrid10-1-4-7-9) -- (argrid10-1-5-7-9);
    \draw[ar grid edge] (argrid10-1-5-7-9) -- (argrid10-2-5-7-9);
    \draw[ar grid edge] (argrid10-2-4-6-8) -- (argrid10-2-4-6-9);
    \draw[ar grid edge] (argrid10-2-4-6-9) -- (argrid10-2-4-7-9);
    \draw[ar grid edge] (argrid10-2-4-6-9) -- (argrid10-0-2-4-6);
    \draw[ar grid edge] (argrid10-2-4-7-9) -- (argrid10-2-5-7-9);
    \draw[ar grid edge] (argrid10-2-4-7-9) -- (argrid10-0-2-4-7);
    \draw[ar grid edge] (argrid10-2-5-7-9) -- (argrid10-3-5-7-9);
    \draw[ar grid edge] (argrid10-2-5-7-9) -- (argrid10-0-2-5-7);
    \draw[ar grid edge] (argrid10-3-5-7-9) -- (argrid10-0-3-5-7);
    % Draw the highlighted mesh last so that it passes in front.
    \draw[ar mesh edge] (argrid10-0-2-5-7) -- (argrid10-0-3-5-7);
    \draw[ar mesh edge] (argrid10-0-2-5-7) -- (argrid10-0-2-5-8);
    \draw[ar mesh edge] (argrid10-0-2-5-8) -- (argrid10-0-3-5-8);
    \draw[ar mesh edge] (argrid10-0-2-5-8) -- (argrid10-0-2-6-8);
    \draw[ar mesh edge] (argrid10-0-2-6-8) -- (argrid10-0-3-6-8);
    \draw[ar mesh edge] (argrid10-0-3-5-7) -- (argrid10-1-3-5-7);
    \draw[ar mesh edge] (argrid10-0-3-5-7) -- (argrid10-0-3-5-8);
    \draw[ar mesh edge] (argrid10-0-3-5-8) -- (argrid10-1-3-5-8);
    \draw[ar mesh edge] (argrid10-0-3-5-8) -- (argrid10-0-3-6-8);
    \draw[ar mesh edge] (argrid10-0-3-6-8) -- (argrid10-1-3-6-8);
    \draw[ar mesh edge] (argrid10-1-3-5-7) -- (argrid10-1-3-5-8);
    \draw[ar mesh edge] (argrid10-1-3-5-8) -- (argrid10-1-3-6-8);
  \end{scope}
\end{tikzpicture}%
}
\caption{The Auslander--Reiten quiver of the higher cluster category $\cC( A_3^3 )$.  See Remark \ref{rmk:higher_tropical_friezes} and Example \ref{exa:2}.  One mesh is highlighted, see also Figure \ref{fig:4D_mesh}.  This is a periodic four dimensional grid, which can be drawn in the plane because of its small size.  The higher tropical frieze in Figure \ref{fig:higher_tropical_frieze2} is defined on this category.}
\label{fig:AR_quiver_C_A_3^3}
\end{figure}
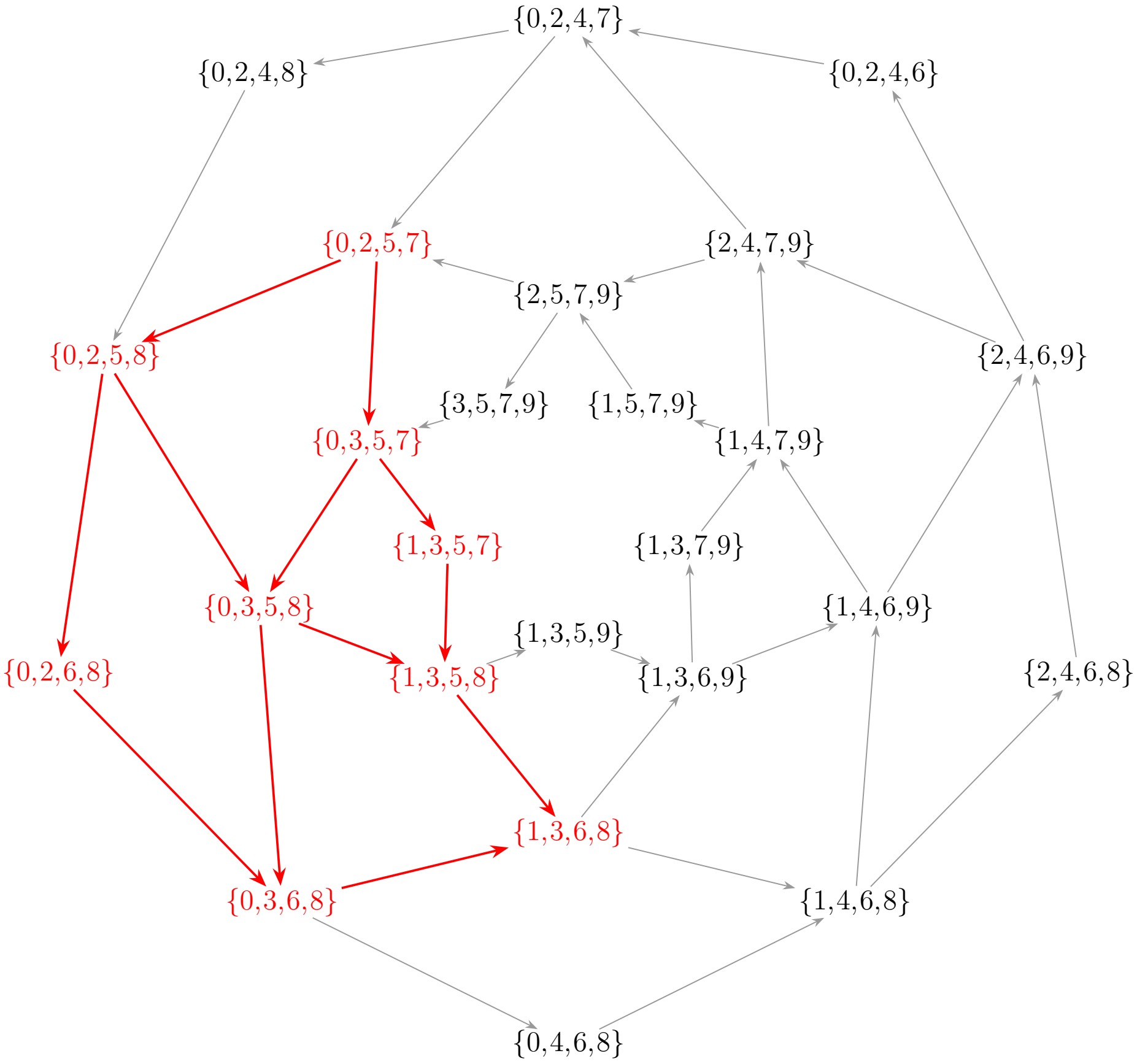

\begin{figure}[p]
\centering
% Formal four-cube for I={0,2,5,7}; corner epsilon represents I+epsilon.
% The two three-cubes are epsilon_3=0 and epsilon_3=1.
% A corner is nonzero precisely when epsilon_0<=epsilon_1
% and epsilon_2<=epsilon_3. Thus nine of the sixteen corners survive.
% All 32 formal edges are drawn; twelve join two nonzero corners.
\begin{tikzpicture}[x=1cm,y=1cm,
  mesh vertex/.style={anchor=center,align=center,font=\footnotesize,
    text height=0.26cm,text depth=0.10cm,minimum height=0.38cm,
    inner sep=0pt,inner xsep=1.5pt,outer sep=0.5pt,fill=white},
  surviving vertex/.style={mesh vertex,text=red},
  zero vertex/.style={mesh vertex,text=black!45},
  formal edge/.style={draw=black!40,line width=0.4pt,
    shorten <=1pt,shorten >=1pt},
  surviving edge/.style={-{Stealth[length=2.662mm,width=1.936mm]},
    draw=red,line width=0.968pt,shorten <=1pt,shorten >=1pt,
    preaction={draw=white,line width=2.4pt,solid,-}}]
  \node[surviving vertex] (fourcube9-0) at (0.00,0.00) {$\{0,2,5,7\}$};
  \node[zero vertex] (fourcube9-1) at (2.10,0.90) {$\{1,2,5,7\}$};
  \node[surviving vertex] (fourcube9-2) at (0.00,3.60) {$\{0,3,5,7\}$};
  \node[surviving vertex] (fourcube9-3) at (2.10,4.50) {$\{1,3,5,7\}$};
  \node[zero vertex] (fourcube9-4) at (1.40,-1.50) {$\{0,2,6,7\}$};
  \node[zero vertex] (fourcube9-5) at (3.50,-0.60) {$\{1,2,6,7\}$};
  \node[zero vertex] (fourcube9-6) at (1.40,2.10) {$\{0,3,6,7\}$};
  \node[zero vertex] (fourcube9-7) at (3.50,3.00) {$\{1,3,6,7\}$};
  \node[surviving vertex] (fourcube9-8) at (8.00,0.00) {$\{0,2,5,8\}$};
  \node[zero vertex] (fourcube9-9) at (10.10,0.90) {$\{1,2,5,8\}$};
  \node[surviving vertex] (fourcube9-10) at (8.00,3.60) {$\{0,3,5,8\}$};
  \node[surviving vertex] (fourcube9-11) at (10.10,4.50) {$\{1,3,5,8\}$};
  \node[surviving vertex] (fourcube9-12) at (9.40,-1.50) {$\{0,2,6,8\}$};
  \node[zero vertex] (fourcube9-13) at (11.50,-0.60) {$\{1,2,6,8\}$};
  \node[surviving vertex] (fourcube9-14) at (9.40,2.10) {$\{0,3,6,8\}$};
  \node[surviving vertex] (fourcube9-15) at (11.50,3.00) {$\{1,3,6,8\}$};
  \begin{scope}[on background layer]
    % Grey connections first; red connections in front at every crossing.
    \draw[formal edge] (fourcube9-1) -- (fourcube9-9);
    \draw[formal edge] (fourcube9-4) -- (fourcube9-12);
    \draw[formal edge] (fourcube9-5) -- (fourcube9-13);
    \draw[formal edge] (fourcube9-6) -- (fourcube9-14);
    \draw[formal edge] (fourcube9-7) -- (fourcube9-15);
    \draw[formal edge,preaction={draw=white,line width=2.4pt,solid,-}] (fourcube9-0) -- (fourcube9-1);
    \draw[formal edge,preaction={draw=white,line width=2.4pt,solid,-}] (fourcube9-0) -- (fourcube9-4);
    \draw[formal edge,preaction={draw=white,line width=2.4pt,solid,-}] (fourcube9-1) -- (fourcube9-3);
    \draw[formal edge,preaction={draw=white,line width=2.4pt,solid,-}] (fourcube9-1) -- (fourcube9-5);
    \draw[formal edge,preaction={draw=white,line width=2.4pt,solid,-}] (fourcube9-2) -- (fourcube9-6);
    \draw[formal edge,preaction={draw=white,line width=2.4pt,solid,-}] (fourcube9-3) -- (fourcube9-7);
    \draw[formal edge,preaction={draw=white,line width=2.4pt,solid,-}] (fourcube9-4) -- (fourcube9-5);
    \draw[formal edge,preaction={draw=white,line width=2.4pt,solid,-}] (fourcube9-4) -- (fourcube9-6);
    \draw[formal edge,preaction={draw=white,line width=2.4pt,solid,-}] (fourcube9-5) -- (fourcube9-7);
    \draw[formal edge,preaction={draw=white,line width=2.4pt,solid,-}] (fourcube9-6) -- (fourcube9-7);
    \draw[formal edge,preaction={draw=white,line width=2.4pt,solid,-}] (fourcube9-8) -- (fourcube9-9);
    \draw[formal edge,preaction={draw=white,line width=2.4pt,solid,-}] (fourcube9-9) -- (fourcube9-11);
    \draw[formal edge,preaction={draw=white,line width=2.4pt,solid,-}] (fourcube9-9) -- (fourcube9-13);
    \draw[formal edge,preaction={draw=white,line width=2.4pt,solid,-}] (fourcube9-12) -- (fourcube9-13);
    \draw[formal edge,preaction={draw=white,line width=2.4pt,solid,-}] (fourcube9-13) -- (fourcube9-15);
    \draw[surviving edge] (fourcube9-0) -- (fourcube9-8);
    \draw[surviving edge] (fourcube9-2) -- (fourcube9-10);
    \draw[surviving edge] (fourcube9-3) -- (fourcube9-11);
    \draw[surviving edge] (fourcube9-0) -- (fourcube9-2);
    \draw[surviving edge] (fourcube9-2) -- (fourcube9-3);
    \draw[surviving edge] (fourcube9-8) -- (fourcube9-10);
    \draw[surviving edge] (fourcube9-8) -- (fourcube9-12);
    \draw[surviving edge] (fourcube9-10) -- (fourcube9-11);
    \draw[surviving edge] (fourcube9-10) -- (fourcube9-14);
    \draw[surviving edge] (fourcube9-11) -- (fourcube9-15);
    \draw[surviving edge] (fourcube9-12) -- (fourcube9-14);
    \draw[surviving edge] (fourcube9-14) -- (fourcube9-15);
  \end{scope}
\end{tikzpicture}
\caption{The four dimensional cube underlying the highlighted mesh in Figure \ref{fig:AR_quiver_C_A_3^3}.  The grey vertices are missing from the Auslander--Reiten quiver of $\cC( A_3^3 )$, because $\{ i_0,i_1,i_2,i_3 \}$ is interpreted as zero when two of the $i_{ \ell }$ are neighbouring elements of $\BZ/10\BZ$.}
\label{fig:4D_mesh}
\end{figure}
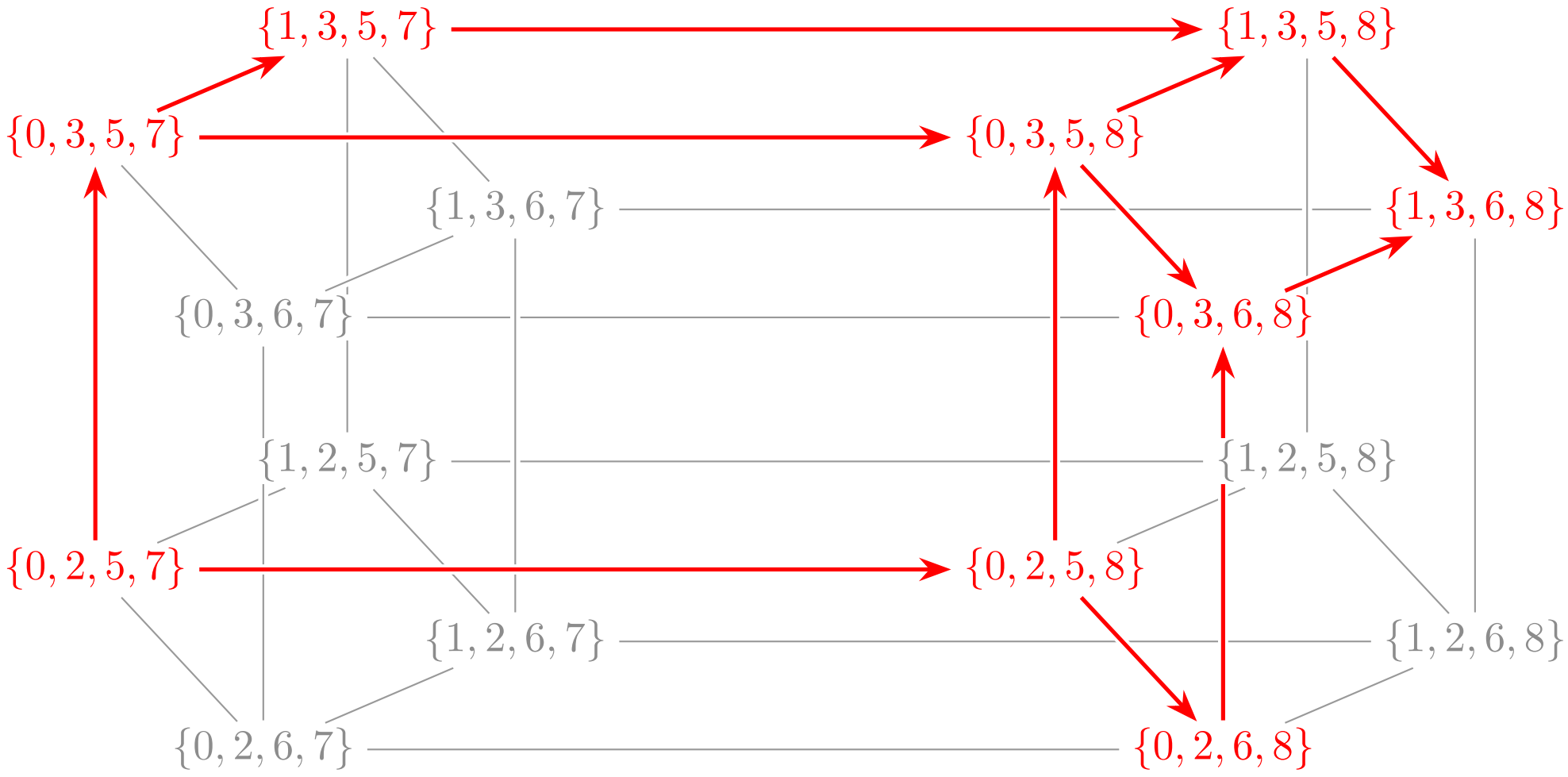

\end{figurepages}

\setcounter{section}{-1}
\section{Introduction}
\label{sec:introduction}

Higher tropical friezes are high dimensional combinatorial objects as shown in Figures \ref{fig:higher_tropical_frieze1} and \ref{fig:higher_tropical_frieze2}.  It was known that  some of them arise from the index with respect to an Oppermann--Thomas cluster tilting subcategory.  We show that not every higher tropical frieze can be obtained like this, but that they do all arise from relative indices with respect to higher rigid subcategories.  This provides combinatorial evidence for the utility of the relative index, which has otherwise mainly served homological purposes.

\subsection*{Classic background}
Coxeter friezes are two dimensional objects like the one shown in Figure \ref{fig:coxeter_frieze}.  They are infinite strips of staggered rows of non-zero real numbers, bordered by ones, such that each ``diamond'', as shown on the right, satisfies the local relation
\[
  ad = bc + 1.
\]  
Coxeter friezes were introduced in \cite[sec.\ 1]{Coxeter_Frieze-patterns}; see \cite{Morier-Genoud_Coxeters-frieze-patterns-at-the-crossroads-of-algebra-geometry-and-combinatorics} for a survey.  It was proved in \cite[sec.\ 6]{Coxeter_Frieze-patterns} that a Coxeter frieze can be covered by translated and glide reflected copies of a triangular fundamental domain as shown in Figure \ref{fig:coxeter_frieze}.

Tropical friezes are similar two dimensional objects like the one shown in Figure \ref{fig:tropical_frieze}.  Here the entries are integers, the borders are zeroes, and each diamond satisfies the tropical local relation
\begin{equation}
\label{equ:sec:introduction:10}
  a + d = \max \{ b+c,0 \}.
\end{equation}
This definition is due to \cite[exa.\ 2.1]{Guo_On-tropical-friezes-associated-with-Dynkin-diagrams}.  Observe that Equation \eqref{equ:sec:introduction:10} is obtained by tropicalising the previous local relation by replacing $( +,\times,1 )$ by $( \max,+,0 )$.    It was proved in \cite[explanation after prop.\ 3.4]{Guo_On-tropical-friezes-associated-with-Dynkin-diagrams} that a tropical frieze can also be covered by translated and glide reflected copies of a triangular fundamental domain as shown in Figure \ref{fig:tropical_frieze}.

Tropical friezes can be viewed as functions on cluster categories in the sense of \cite[sec.\ 0]{Buan-Marsh-Reineke-Reiten-Todorov_Tilting-theory-and-cluster-combinatorics}, as we will explain in Section \ref{sec:background1}.  We begin by recalling that, viewed like this, all tropical friezes arise from indices with respect to cluster tilting subcategories.  The notation and terminology will be explained at the end of the introduction and in Sections \ref{sec:background1}, \ref{sec:background2}, \ref{sec:background3}, but we point out that $\K_0^{ \split }( \catS )$ is the split Grothendieck group, which is the free abelian group on the isomorphism classes of indecomposable objects, and that $\index_{ \catT } : \K_0^{ \split }( \catS ) \xrightarrow{} G_{ \catT }$ is an index map with values in a relative Grothendieck group $G_{ \catT }$, see Definition \ref{def:index_X}.

\begin{ThmIntro}
[{originally proved in \cite[thm.\ 5.1]{Guo_On-tropical-friezes-associated-with-Dynkin-diagrams}}]
\label{thm:all_tropical_friezes_from_index_T_for_d_equal_to_1}
Let $\catS$ be a cluster category of Dynkin type.  Consider a tropical frieze $f : \K_0^{ \split }( \catS ) \xrightarrow{} \BZ$.  There exist a cluster tilting subcategory $\catT \subseteq \catS$ and a homomorphism $\psi : G_{ \catT } \xrightarrow{} \BZ$ such that
\[
%\label{equ:thm:all_tropical_friezes_from_index_T_for_d_equal_to_1:10}
  f = \psi \circ \index_{ \catT }.
\]
\end{ThmIntro}

This turns out to be a special case of our theory, and we will reprove it in Section \ref{sec:d_equal_to_1}.

\subsection*{Higher tropical friezes}
As already explained, higher tropical friezes are high dimensional combinatorial objects as shown in Figures \ref{fig:higher_tropical_frieze1} and \ref{fig:higher_tropical_frieze2}.  They are functions on higher cluster categories in the sense of \cite[def.\ 5.22]{Oppermann-Thomas_Higher-dimensional-cluster-combinatorics-and-representation-theory}, see Definition \ref{def:higher_tropical_friezes}.  Their definition is due to \cite[thm.\ 7.1]{Oppermann-Thomas_Higher-dimensional-cluster-combinatorics-and-representation-theory} in Dynkin type $A$ and to \cite[def.\ A]{Jorgensen_Tropical-friezes-and-the-index-in-higher-homological-algebra} in general.  Note that \cite[thm.\ 7.1]{Oppermann-Thomas_Higher-dimensional-cluster-combinatorics-and-representation-theory} includes boundary terms which are absent in our context.  Our first key observation, recorded in the following theorem, is that, while {\em some} higher tropical friezes arise from indices with respect to Oppermann--Thomas cluster tilting subcategories, not {\em all} of them arise like that.  In this result, $\chi( t )$ is an ``Euler'' sum based on an Auslander--Reiten $( d+2 )$-angle, see Definition \ref{def:chi_and_Xf}, and the conclusion that $f$ is a higher tropical frieze for $d$ odd is a restatement of \cite[thm.\ D]{Jorgensen_Tropical-friezes-and-the-index-in-higher-homological-algebra}.

\begin{ThmIntro}
\label{thm:Jorgensen_Theorem_D}
Let $\catS$ be a category falling under Setup \ref{set:blanket} below.  For instance, $\catS$ could be $\cC( A_n^d )$, the $( d+2 )$-angulated higher cluster category of Dynkin type $A_n$.  Consider an Oppermann--Thomas cluster tilting subcategory $\catT \subseteq \catS$ and a homomorphism $\varphi : G_{ \catT } \xrightarrow{} \BZ$.  Define
\begin{equation}
\label{equ:thm:Jorgensen_Theorem_D:10}
  f = \varphi \circ \index_{ \catT }
\end{equation}
and assume $f\big( \chi( t ) \big) \geqslant 0$ for $t \in \ind \catT$.  Then $f$ is a higher tropical frieze.  However, if $\catS$ is $\cC( A_2^d )$ for $d \geqslant 3$ odd, then not every higher tropical frieze arises from Equation \eqref{equ:thm:Jorgensen_Theorem_D:10} even though $\catS$ does have Oppermann--Thomas cluster tilting subcategories.  
\end{ThmIntro}

Our first main result is that all higher tropical friezes {\em do} arise from relative indices with respect to $d$-rigid subcategories, that is, subcategories $\catX \subseteq \catS$ satisfying $\catS( \catX,\Sigma^d \catX ) = 0$.

\begin{ThmIntro}
\label{thm:Jorgensen_Theorem_D_improved}
Let $\catS$ be a category falling under Setup \ref{set:blanket} below.  For instance, $\catS$ could be $\cC( A_n^d )$.  Consider an additive, $d$-rigid subcategory $\catX \subseteq \catS$ and a homomorphism $\varphi : G_{ \catX } \xrightarrow{} \BZ$.  Define
\begin{equation}
\label{equ:thm:Jorgensen_Theorem_D_improved:10}
  f = \varphi \circ \index_{ \catX }
\end{equation}
and assume $f\big( \chi( x ) \big) \geqslant 0$ for $x \in \ind \catX$.  Then $f$ is a higher tropical frieze.  Moreover, every higher tropical frieze arises from Equation \eqref{equ:thm:Jorgensen_Theorem_D_improved:10}.
\end{ThmIntro}

Relative indices were introduced in \cite[p.\ 3 and def.\ 2.18]{Jorgensen-Shah_Grothendieck-groups-of-d-exangulated-categories-and-a-modified-Caldero-Chapoton-map} building on \cite[def.\ 4.10, prop.\ 4.11, and rmk.\ 4.55]{Padrol-Palu-Pilaud-Plamondon_Associahedra-for-finite-type-cluster-algebras-and-minimal-relations-between-g-vectors}.  Note that for $d$ even, Theorem \ref{thm:Jorgensen_Theorem_D_improved} is not needed to obtain all higher tropical friezes, see Remark \ref{rmk:d_even}.  Our second main result is a higher tropical analogue of the classic result that friezes satisfy all Ptolemy relations.  Note that for $d = 1$ and $\catS = \cC( A_n )$ the result was first proved in \cite[discussion after prop.\ 3.4]{Guo_On-tropical-friezes-associated-with-Dynkin-diagrams}.

\begin{ThmIntro}
\label{thm:local_and_Ptolemy_relations}
Let $\catS$ be a category falling under Setup \ref{set:blanket} below.  For instance, $\catS$ could be $\cC( A_n^d )$.  Consider a homomorphism $f : \K_0^{ \split }( \catS ) \xrightarrow{} \BZ$.  Then the following conditions are equivalent.
\begin{enumerate}
\setlength\itemsep{4pt}

  \item  $f$ is a higher tropical frieze.

  \item  $f$ satisfies all higher tropical Ptolemy relations.

\end{enumerate}
\end{ThmIntro}

Finally, we also prove the following negative result.

\begin{ThmIntro}
\label{thm:non-extending_values}
Let $d \geqslant 2$ be given.  There is an Oppermann--Thomas cluster tilting subcategory $\catT \subseteq \cC( A_2^d )$ and an assignment of integer values to the indecomposable objects of $\catT$ which cannot be extended to a higher tropical frieze $f : \K_0^{ \split }\!\big( \cC( A_2^d ) \big) \xrightarrow{} \BZ$.
\end{ThmIntro}

In the classic case, there is a bijection between such assignments and all tropical friezes by \cite[prop.\ 3.4]{Guo_On-tropical-friezes-associated-with-Dynkin-diagrams}, but as shown by Theorem \ref{thm:non-extending_values} this does not generalise.

\subsection*{Synopsis}
The paper is organised as follows: Sections \ref{sec:background1}, \ref{sec:background2}, \ref{sec:background3} provide background on the classic theory of tropical friezes, on higher tropical friezes, and on the index.  Section \ref{sec:preliminary_definitions_and_results} provides preliminary definitions and results.  And Sections \ref{sec:non-extending_values}, \ref{sec:local_and_Ptolemy_relations}, \ref{sec:Jorgensen_Theorem_D_improved}, \ref{sec:Jorgensen_Theorem_D}, \ref{sec:d_equal_to_1} provide proofs of Theorems \ref{thm:non-extending_values}, \ref{thm:local_and_Ptolemy_relations}, \ref{thm:Jorgensen_Theorem_D_improved}, \ref{thm:Jorgensen_Theorem_D}, \ref{thm:all_tropical_friezes_from_index_T_for_d_equal_to_1} in that order.

\subsection*{Setup and main example}

\begin{Setup}
\label{set:blanket}
The following objects and notations are fixed from now on.
\begin{enumerate}
\setlength\itemsep{4pt}

  \item  $k$ is an algebraically closed field, $\dual( - ) = \Hom_k( -,k )$ is the duality functor, and $d \geqslant 1$ is an integer.

  \item  We use the following standard notation.

\medskip
\begin{itemize}
\setlength\itemsep{4pt}

  \item  The category of finitely generated right $A$-modules is denoted $\mod A$.
  
  \item  The full subcategory of projective objects is denoted $\prj A$.
    
  \item  The top of a module $M$ is denoted $\top M$.
  
  \item  The image of a homomorphism $\varphi$ is denoted $\Image \varphi$.
  
  \item  Endomorphism algebras are denoted by $\End$.  
  
  \item  In an additive category, ``$\ind$'' denotes a set of representatives of the isomorphism classes of indecomposable objects and ``$\add$'' denotes the closure of a set of objects under finite direct sum and direct summands.  When ``$\ind$'' is applied to an additive subcategory, it is understood to pick a subset of the representatives chosen for the ambient category.
  
  \item  The split Grothendieck group is denoted $\K_0^{ \split }$.  If $\catS$ is an additive Krull--Schmidt category, then $\K_0^{ \split }( \catS )$ is the free abelian group on the isomorphism classes of indecomposable objects.
  
  \item  The ordinary Grothendieck group is denoted $\K_0$.  If $A$ is a finite dimensional $k$-algebra, then $\K_0( \mod A )$ is the free abelian group on the isomorphism classes of simple right $A$-modules.  There is also a Grothendieck group of a $( d+2 )$-angulated category, see Example \ref{exa:homomorphism}.

  \item  The class of an object $s$ in a Grothendieck group is denoted $[ s ]$, and $f( s )$ is used as a shorthand for $f\big( [ s ] \big)$.

\end{itemize}

  \item  $\catS$ is a $( d+2 )$-angulated category in the sense of \cite[def.\ 2.1]{Geiss-Keller-Oppermann_n-angulated-categories} which is essentially small, $k$-linear, $\Hom$-finite, and Krull--Schmidt.
  
\medskip
\noindent
We make the following assumptions about $\catS$:
  
  \item  $\catS$ has finitely many indecomposable objects $\ind \catS = \{ \objS_1, \ldots, \objS_{ \numS } \}$ up to isomorphism.
  
  \item  $\catS$ is Schurian in the sense that $\End_{ \catS }( \objS_i ) \cong k$ for each $i$.

  \item  $\catS$ is $2d$-Calabi--Yau in the sense that  there are isomorphisms $\catS( s,s' ) \cong \dual\!\catS( s',\Sigma^{ 2d }s )$, natural with respect to $s,s' \in \catS$.  

  \item  $\catS$ arises from the ``standard construction'' of \cite[thm.\ 1]{Geiss-Keller-Oppermann_n-angulated-categories} in the following way: there is a triangulated category $\catC$ which is essentially small, $k$-linear, $\Hom$-finite, and Krull--Schmidt.  Its suspension functor is $\Sigma$, and $\catS$ is a $d$-cluster tilting subcategory of $\catC$ which satisfies $\Sigma^d\catS = \catS$.  The $d$-suspension functor of $\catS$ is the $d$'th power $\Sigma^d$.

\end{enumerate}
Part (vi), combined with \cite[thm. 4.5]{Zhou_Higher-dimensional-Auslander-Reiten-theory}, gives that each $s \in \ind \catS$ permits an Auslander--Reiten $(d+2)$-angle
\begin{equation}
\label{equ:AR-angle}
  \tau_d s
  \xrightarrow{} e_d
  \xrightarrow{} \cdots
  \xrightarrow{} e_1
  \xrightarrow{} s
  \xrightarrow{ \delta_s } \Sigma^d\tau_d s
\end{equation}
in the sense of \cite[def.\ 3.8]{Iyama-Yoshino_Mutation-in-triangulated-categories-and-rigid-Cohen-Macaulay-modules}; see also \cite[def.\ 5.1]{Fedele_d-Auslander-Reiten-angles-in-subcategories}.  Note that \eqref{equ:AR-angle} is actually
\begin{equation}
\label{equ:AR-angle2}
  \Sigma^d s
  \xrightarrow{} e_d
  \xrightarrow{} \cdots
  \xrightarrow{} e_1
  \xrightarrow{} s
  \xrightarrow{ \delta_s } \Sigma^{ 2d } s
\end{equation}
because $\catS$ is $2d$-Calabi--Yau, whence the Serre functor is $\Sigma^{ 2d }$ and the $d$-Auslander--Reiten translation is $\tau_d = \Sigma^{ -d }\Sigma^{ 2d } = \Sigma^d$.  
\end{Setup}

\begin{Example}
\label{exa:Lambda}
Our main example is $\catS = \cC( A_n^d )$, the higher cluster category of $A_n^d$, the higher Auslander algebra of Dynkin type $A_n$.  Note that for $d = 1$, we recover the (classic, triangulated) cluster category.  The algebra $A_n^d$ was introduced in \cite[thm.\ 1.18]{Iyama_Cluster-tilting-for-higher-Auslander-algebras}.  By \cite[thm./constr.\ 3.3 and thm.\ 3.6(1+3)]{Oppermann-Thomas_Higher-dimensional-cluster-combinatorics-and-representation-theory} it is an example of a finite dimensional $k$-algebra $\Lambda$ which satisfies:
\begin{itemize}
\setlength\itemsep{4pt}

  \item  $\Lambda$ is $d$-representation finite in the sense of \cite[def.\ 2.2]{Iyama-Oppermann_n-representation-finite-algebras-and-n-APR-tilting}, that is, $\mod\,\Lambda$ has a $d$-cluster tilting module and the global dimension of $\Lambda$ is at most $d$.

  \item  $\Lambda$ is triangular in the sense that the Gabriel quiver of $\Lambda$ contains no oriented cycles, see \cite[p.\ 367]{Simson-Skowronski_Elements-III}.

\end{itemize}
Given such a $\Lambda$, let $\catS = \cC( \Lambda )$ be the higher cluster category of $\Lambda$ introduced in \cite[def.\ 5.22]{Oppermann-Thomas_Higher-dimensional-cluster-combinatorics-and-representation-theory}.  Then Setup \ref{set:blanket} is satisfied:
\begin{itemize}
\setlength\itemsep{4pt}

  \item  Setup \ref{set:blanket}(iii) holds by \cite[thm.\ 5.2 and def.\ 5.15]{Oppermann-Thomas_Higher-dimensional-cluster-combinatorics-and-representation-theory}.

  \item  Setup \ref{set:blanket}(iv) holds by \cite[thm.\ 5.2(1)]{Oppermann-Thomas_Higher-dimensional-cluster-combinatorics-and-representation-theory}.

  \item  Setup \ref{set:blanket}(v) holds by \cite[prop.\ 3.21]{Oppermann-Thomas_Tropical-coefficient-dynamics}.

  \item  Setup \ref{set:blanket}(vi) holds by \cite[thm.\ 5.2(2)]{Oppermann-Thomas_Higher-dimensional-cluster-combinatorics-and-representation-theory}.

  \item  Setup \ref{set:blanket}(vii) holds with $\catC = \cC^{ 2d }_{ \Lambda }$ being the $2d$-Amiot cluster category of $\Lambda$, see \cite[constr.\ 5.13, rmk.\ 5.23, and thm.\ 5.25]{Oppermann-Thomas_Higher-dimensional-cluster-combinatorics-and-representation-theory}.  It has the properties stated in Setup \ref{set:blanket}(vii): it is $\Hom$-finite by \cite[thm.\ 5.14(1)]{Oppermann-Thomas_Higher-dimensional-cluster-combinatorics-and-representation-theory}, and it is  essentially small, $k$-linear, and Krull--Schmidt because it is the perfect derived category of a small $k$-linear DG category, see \cite[def.\ 1.8]{Amiot-Iyama-Reiten_Stable-categories-of-Cohen-Macaulay-modules-and-cluster-categories}.  \qedhere

\end{itemize}
\end{Example}

\section{Background: Tropical friezes --- the classic theory}
\label{sec:background1}

The following definition is due to \cite[exa.\ 2.1]{Guo_On-tropical-friezes-associated-with-Dynkin-diagrams} in Dynkin type $A$ and to \cite[def.\ 2.2]{Guo_On-tropical-friezes-associated-with-Dynkin-diagrams} in general Dynkin type.  We state it differently, but Theorem \ref{thm:local_and_Ptolemy_relations} implies the two definitions are equivalent.

\begin{Definition}
[Tropical friezes]
\label{def:tropical_friezes}
A tropical frieze $f$ on $\cC( Q )$, the cluster category of Dynkin type $Q$, is a homomorphism $f : \K_0^{ \split }\big( \cC( Q ) \big) \xrightarrow{} \BZ$ such that if 
\begin{equation}
\label{equ:def:tropical_friezes:10}
  \tau s
  \xrightarrow{}
  e
  \xrightarrow{}
  s
  \xrightarrow{ \delta }
  \Sigma \tau s
\end{equation}
is an Auslander--Reiten triangle in $\cC( Q )$, then the tropical local relation
\begin{equation}
\label{equ:def:tropical_friezes:20}
  f( \tau s )+f( s )
  = 
  \max\big\{
    f( e ), \, 0
  \big\}
\end{equation}
holds.  Recall that $f\big( [ s ] \big)$ is abbreviated to $f( s )$, where $[ s ]$ is the class of $s$ in $\K_0^{ \split }\!\big( \cC( Q ) \big)$.
\end{Definition}

\begin{Remark}
\label{rmk:tropical_friezes}
Definition \ref{def:tropical_friezes} for Dynkin type $A$ recovers the combinatorial definition of tropical friezes in \cite[exa.\ 2.1]{Guo_On-tropical-friezes-associated-with-Dynkin-diagrams}.

Specifically, for $Q = A_n$, Equation \eqref{equ:def:tropical_friezes:20} recovers Equation \eqref{equ:sec:introduction:10}.  To show this, we rewrite both equations.

To rewrite Equation \eqref{equ:def:tropical_friezes:20}, set $N = n+3$ and consider the cyclically ordered set $\BZ/N\BZ$.  Define
\[
%\label{equ:rmk:tropical_friezes:10}
  \vertices_N
  =
  \bigg\{
    \{ i_0,i_1 \} \subseteq \BZ/N\BZ
    \,\bigg|\,
    \begin{array}{l}
      \mbox{$i_0$ and $i_1$ are different and} \\[1mm]
      \mbox{not neighbours in $\BZ/N\BZ$}    	
    \end{array}
  \bigg\}.
\]
The elements of $\vertices_N$ can be interpreted as the indecomposable objects of $\cC( A_n )$ up to isomorphism, see \cite[thm.\ 5.2]{Caldero-Chapoton-Schiffler_Quivers-with-relatins-arising-from-clusters-A_n-case}.  The Auslander--Reiten quiver of $\cC( A_n )$ is a periodic two dimensional grid illustrated in Figure \ref{fig:AR_quiver_C_A_4}, see \cite[prop.\ 1.3]{Buan-Marsh-Reineke-Reiten-Todorov_Tilting-theory-and-cluster-combinatorics}.  Three meshes are highlighted; they correspond to Auslander--Reiten triangles.  In general, each mesh is a square as shown in Figure \ref{fig:mesh}, but a corner may be missing because $\{ i,j \}$ is interpreted as zero if $i$ and $j$ are neighbours in $\BZ/N\BZ$.  Figure \ref{fig:mesh} corresponds to the Auslander--Reiten triangle
\begin{equation}
\label{equ:rmk:tropical_friezes:15}
  \{ i_0-1,i_1-1 \}
  \xrightarrow{}
  \{ i_0-1,i_1 \} \oplus \{ i_0,i_1-1 \}
  \xrightarrow{}
  \{ i_0,i_1 \}
  \xrightarrow{ \delta }
  \Sigma\{ i_0-1,i_1-1 \}.
\end{equation}
The Auslander--Reiten translation $\tau$ acts up to isomorphism by $\tau\{ i_0,i_1  \} = \{ i_0-1,i_1-1 \}$.  Using \eqref{equ:rmk:tropical_friezes:15} as \eqref{equ:def:tropical_friezes:10}, Equation \eqref{equ:def:tropical_friezes:20} becomes
\begin{equation}
\label{equ:rmk:tropical_friezes:20}
  f( i_0-1,i_1-1 ) + f( i_0,i_1 )
  =
  \max
  \big\{
    f( i_0-1,i_1 ) + f( i_0,i_1-1 ),\,0
  \big\},
\end{equation}
where $f\big( \{ i_0,i_1 \} \big)$ is abbreviated to $f( i_0,i_1 )$.  Note that if $i_0$ and $i_1$ are neighbours in $\BZ/N\BZ$ then $f( i_0,i_1 ) = 0$.

To rewrite Equation \eqref{equ:sec:introduction:10}, observe that a tropical frieze of height $n$, that is, with $n$ rows strictly between the border rows of zeroes, has a labelling by the set
\[
  \verticesextended_N
  =
  \big\{
    \{ i_0,i_1 \} \subseteq \BZ/N\BZ
    \,\big|\,
    \mbox{$i_0$ and $i_1$ are different}
  \big\}
\]
as illustrated in Figure \ref{fig:frieze_coordinates}.  Note that $\{ i_0,i_1 \}$ labels an entry on the border if and only if $i_0$ and $i_1$ are neighbours in $\BZ/N\BZ$.  The diamonds are then labelled as in Figure \ref{fig:mesh}, so Equation \eqref{equ:sec:introduction:10} also becomes Equation \eqref{equ:rmk:tropical_friezes:20}.
\end{Remark}

\begin{Definition}
[Tropical Ptolemy relations]
\label{def:tropical_Ptolemy_relations}
An exchange pair in $\catS = \cC( Q )$ is a pair $s_0$ and $s_2$ in $\ind \catS$ for which $\catS( s_0,\Sigma s_2 ) \cong k$ and $\catS( s_2,\Sigma s_0 ) \cong k$, see \cite[thm.\ 7.5]{Buan-Marsh-Reineke-Reiten-Todorov_Tilting-theory-and-cluster-combinatorics}.

An exchange pair gives rise to exchange triangles
\begin{align}
\label{equ:def:tropical_Ptolemy_relations:10}
  & s_2 \xrightarrow{} x \xrightarrow{} s_0 \xrightarrow{ \gamma_0 } \Sigma s_2, \\
\label{equ:def:tropical_Ptolemy_relations:20}
  & s_0 \xrightarrow{} y \xrightarrow{} s_2 \xrightarrow{ \gamma_2 } \Sigma s_0
\end{align}  
with $\gamma_0 \neq 0$ and $\gamma_2 \neq 0$.

The tropical Ptolemy relations for a homomorphism $f : \K_0^{ \split }\big( \cC( Q ) \big) \xrightarrow{} \BZ$ are the equations of the form
\[
%\label{equ:def:tropical_Ptolemy_relations:30}
  f( s_2 ) + f( s_0 )
  = \max
  \big\{
    f( x ),
    f( y )
  \big\}
\]
where $s_0$ and $s_2$ form an exchange pair with exchange triangles \eqref{equ:def:tropical_Ptolemy_relations:10} and \eqref{equ:def:tropical_Ptolemy_relations:20}.
\end{Definition}

\begin{Remark}
Tropical Ptolemy relations for Dynkin type $A$ are modelled on Ptolemy's Theorem on four points on a circle:

The indecomposable objects $\{ i_0,i_1 \}$ and $\{ j_0,j_1 \}$ form an exchange pair precisely if they cross when viewed as diagonals in a polygon, see \cite[rmk.\ 5.3]{Caldero-Chapoton-Schiffler_Quivers-with-relatins-arising-from-clusters-A_n-case}.  In this case, the exchange triangles can be recovered from \cite[thm.\ 6.3(3)]{Oppermann-Thomas_Higher-dimensional-cluster-combinatorics-and-representation-theory} and give the tropical Ptolemy relation
\[
  f( i_0,i_1 ) + f( j_0,j_1 )
  =
  \max
  \big\{
    f( i_0,j_1 ) + f( i_1,j_0 ),f( i_0,j_0 ) + f( i_1,j_1 )
  \big\},
\]
relating the six chords which can be drawn between four points on a circle, see Figure \ref{fig:Ptolemy}.  The ``detropicalised'' version of this, where $( \max,+ )$ is replaced by $( +,\times )$, is Ptolemy's Theorem.
\end{Remark}

\begin{Remark}
\label{rmk:tropical_Ptolemy_relations}
If a homomorphism $f : \K_0^{ \split }\!\big( \cC( Q ) \big) \xrightarrow{} \BZ$ satisfies all tropical Ptolemy relations, then it is a tropical frieze.  

To see this, observe that the category $\cC( Q )$ is $2$-Calabi--Yau, so the Serre functor is $\Sigma^2$ and the Auslander--Reiten translation is $\tau = \Sigma^{ -1 }\Sigma^2 = \Sigma$.  The Auslander--Reiten triangle \eqref{equ:def:tropical_friezes:10} is hence
\[
  \Sigma s \xrightarrow{} e \xrightarrow{} s \xrightarrow{ \delta } \Sigma^2 s.
\]
There is also a triangle
\[
  s \xrightarrow{} 0 \xrightarrow{} \Sigma s \xrightarrow{ \id_{ \Sigma s } } \Sigma s,
\]
and these are exchange triangles for the exchange pair consisting of $\Sigma s$ and $s$.  The corresponding tropical Ptolemy relation is
\[
  f( \Sigma s ) + f( s ) = \max \big\{ f( e ),0 \big\},
\]
recovering the tropical local relation \eqref{equ:def:tropical_friezes:20} because $\tau = \Sigma$.
\end{Remark}

\section{Background: Higher tropical friezes}
\label{sec:background2}

The following definition is due to \cite[thm.\ 7.1]{Oppermann-Thomas_Higher-dimensional-cluster-combinatorics-and-representation-theory} in Dynkin type $A$ and to \cite[def.\ A]{Jorgensen_Tropical-friezes-and-the-index-in-higher-homological-algebra} in general.  We state it differently, but Theorem \ref{thm:local_and_Ptolemy_relations} implies the two definitions are equivalent.  Note that \cite[thm.\ 7.1]{Oppermann-Thomas_Higher-dimensional-cluster-combinatorics-and-representation-theory} includes boundary terms which are absent in our context.

\begin{Definition}
[Higher tropical friezes]
\label{def:higher_tropical_friezes}
A higher tropical frieze $f$ on $\catS$ is a homomorphism $f : \K_0^{ \split }( \catS ) \xrightarrow{} \BZ$ such that if 
\begin{equation}
\label{equ:def:higher_tropical_friezes:10}
  \tau_d s
  \xrightarrow{}
  e_d
  \xrightarrow{}
  \cdots
  \xrightarrow{}
  e_1
  \xrightarrow{}
  s
  \xrightarrow{ \delta }
  \Sigma^d \tau_d s
\end{equation}
is an Auslander--Reiten $( d+2 )$-angle in $\catS$, then the higher tropical local relation 
\begin{equation}
\label{equ:def:higher_tropical_friezes:20}
  ( -1 )^{ d+1 }f( \tau_d s )+f( s )
  = 
  \max
  \Bigg\{
    \sum_{ p=1 }^{ d }( -1 )^{ p+1 } f( e_p ), \, 0
  \Bigg\}
\end{equation}
holds.
\end{Definition}

\begin{Remark}
\label{rmk:higher_tropical_friezes}
Higher tropical friezes on $\cC( A_n^d )$, the higher cluster category of Dynkin type $A_n$ of \cite[sec.\ 6]{Oppermann-Thomas_Higher-dimensional-cluster-combinatorics-and-representation-theory}, can be described combinatorially.

Let $n \geqslant 1$ and $d \geqslant 1$ be integers, set $N = n+2d+1$, and consider the cyclically ordered set $\BZ/N\BZ$.  Define
\[
%\label{equ:rmk:higher_tropical_friezes:30}
  \vertices_N^d
  =
  \bigg\{
    \{ i_0, \ldots, i_d \} \subseteq \BZ/N\BZ
    \,\bigg|\,
    \begin{array}{l}
      \mbox{the $i_{ \ell }$ are pairwise different and} \\[1mm]
      \mbox{no two are neighbours in $\BZ/N\BZ$}    	
    \end{array}
  \bigg\}.
\]
The elements of $\vertices_N^d$ can be interpreted as the indecomposable objects of $\cC( A_n^d )$ up to isomorphism, see \cite[sec.\ 6.1]{Oppermann-Thomas_Higher-dimensional-cluster-combinatorics-and-representation-theory}.  The Auslander--Reiten quiver of $\cC( A_n^d )$ is a periodic $( d+1 )$-dimensional grid illustrated in Figures \ref{fig:AR_quiver_C_A_4^2}, \ref{fig:AR_quiver_C_A_3^3}, \ref{fig:4D_mesh}.  Some meshes are highlighted; they correspond to Auslander--Reiten $( d+2 )$-angles.  In general, each mesh is a $( d+1 )$-dimensional cube, but some corners may be missing.  The Auslander--Reiten $( d+2 )$-angle ending at $\{ i_0, \ldots, i_d \}$ has the form
\begin{equation}
\label{equ:rmk:higher_tropical_friezes:40}
  \{ i_0-1, \ldots, i_d-1 \}
  \xrightarrow{}
  e_d
  \xrightarrow{}
  \cdots
  \xrightarrow{}
  e_1
  \xrightarrow{}
  \{ i_0, \ldots, i_d \}
  \xrightarrow{ \delta }
  \Sigma^d\{ i_0-1, \ldots, i_d-1 \}.
\end{equation}
The objects $e_1, \ldots, e_d$ are given by
\[
%\label{equ:rmk:higher_tropical_friezes:50}
  e_p
  =
  \bigoplus_{ \substack{ h_0, \ldots, h_d \in \{ 0,1 \} \\
                       h_0 + \cdots + h_d = p
                     }
          }
  \{ i_0-h_0, \ldots, i_d-h_d \}
\]
where $\{ i_0-h_0, \ldots, i_d-h_d \}$ is interpreted as zero if two of its entries are neighbours in $\BZ/N\BZ$.  The $d$-Auslander--Reiten translation $\tau_d$ acts up to isomorphism by $\tau_d\{ i_0, \ldots, i_d \} = \{ i_0-1, \ldots, i_d-1 \}$.  Auslander--Reiten $( d+2 )$-angles were introduced in \cite[def.\ 3.8]{Iyama-Yoshino_Mutation-in-triangulated-categories-and-rigid-Cohen-Macaulay-modules}, see also \cite[def.\ 5.1]{Fedele_d-Auslander-Reiten-angles-in-subcategories}, and   their specific form follows from \cite[def.\ 6.9 and props.\ 6.10 and 6.11]{Oppermann-Thomas_Higher-dimensional-cluster-combinatorics-and-representation-theory}.  Using \eqref{equ:rmk:higher_tropical_friezes:40} as \eqref{equ:def:higher_tropical_friezes:10}, Equation \eqref{equ:def:higher_tropical_friezes:20} becomes
\begin{equation}
\label{equ:rmk:higher_tropical_friezes:60}
\begin{array}{@{}l@{}}
\displaystyle
  ( -1 )^{ d+1 }f( i_0-1,\ldots,i_d-1 )+f( i_0,\ldots,i_d ) \\[1ex]
\displaystyle
  \;\;\;\;\;\;\; = 
  \max
  \Bigg\{
    \sum_{ p=1 }^{ d }( -1 )^{ p+1 }
    \sum_{ \substack{ h_0, \ldots, h_d \in \{ 0,1 \} \\
                      h_0 + \cdots + h_d = p
                    }
         }
    f( i_0-h_0, \ldots, i_d-h_d ), \, 0
  \Bigg\},
\end{array}
\end{equation}
where $f\big( \{ i_0, \ldots, i_d \} \big)$ is abbreviated to $f( i_0, \ldots, i_d )$.  Note that if two of the $i_{ \ell }$ are neighbours in $\BZ/N\BZ$ then $f( i_0, \ldots, i_d ) = 0$.
\end{Remark}

\begin{Example}
[A three dimensional higher tropical frieze]
\label{exa:1}
If $n = 4$ and $d = 2$ then $N = 9$.  The Auslander--Reiten quiver of $\cC( A_4^2 )$ is shown in Figure \ref{fig:AR_quiver_C_A_4^2} with three meshes highlighted.  The leftmost mesh corresponds to the following instance of Equation \eqref{equ:rmk:higher_tropical_friezes:60}:
\begin{equation}
\label{equ:exa:1:70}
  - f(0,3,6) + f(1,4,7)
  = \max
    \left\{
      \begin{aligned}
        & \big( f(1,4,6) + f(1,3,7) + f(0,4,7) \big) \\
        & { - } \, \big( f(1,3,6) + f(0,4,6) + f(0,3,7) \big)
      \end{aligned}
      \,,0
    \right\}.
\end{equation}
The values of a concrete higher tropical frieze on $\cC( A_4^2 )$ are shown in Figure \ref{fig:higher_tropical_frieze1}.  In this case, Equation \eqref{equ:exa:1:70} becomes
\[
  -7 + 7
  = \max\Big\{
    \big( 2+2+2 \big)
    -
    \big( 2+2+2 \big),\,0
  \Big\}.  \qedhere
\]
\end{Example}

\begin{Example}
[A four dimensional higher tropical frieze]
\label{exa:2}
If $n = 3$ and $d = 3$ then $N = 10$.  The Auslander--Reiten quiver of $\cC( A_3^3 )$ is shown in Figure 
\ref{fig:AR_quiver_C_A_3^3} with a mesh highlighted.  The same mesh is shown in Figure \ref{fig:4D_mesh}; it corresponds to the following instance of Equation \eqref{equ:rmk:higher_tropical_friezes:60}:
\begin{equation}
\label{equ:exa:2:80}
  f( 0,2,5,7 ) + f( 1,3,6,8 )
  =
  \max
  \left\{
    \begin{aligned}
      & \bigl( f( 1,3,5,8 ) + f( 0,3,6,8 ) \bigr) \\[0.5ex]
      & {} - \bigl( f( 1,3,5,7 ) + f( 0,3,5,8 ) + f( 0,2,6,8 ) \bigr) \\[0.5ex]
      & {} + \bigl( f( 0,3,5,7 ) + f( 0,2,5,8 ) \bigr)
    \end{aligned}
    \,,0
  \right\}.
\end{equation}
The values of a concrete higher tropical frieze on $\cC( A_3^3 )$ are shown in Figure \ref{fig:higher_tropical_frieze2}.  In this case, Equation \eqref{equ:exa:2:80} becomes
\[
  1 + 2 =
  \max
  \big\{ ( -3 + 8 ) - ( 9 + 4 - 10 ) + ( -5 + 6 ) \,,0 \big\}.  \qedhere
\]
\end{Example}

\begin{Definition}
[Higher tropical Ptolemy relations]
\label{def:higher_tropical_Ptolemy_relations}
An exchange pair in $\catS$ is a pair $s_0$ and $s_{ d+1 }$ in $\ind \catS$ for which $\catS( s_0,\Sigma^d s_{ d+1 } ) \cong k$ and $\catS( s_{ d+1 },\Sigma^d s_0 ) \cong k$, see \cite[sec.\ (0.3)]{Jorgensen_Tropical-friezes-and-the-index-in-higher-homological-algebra}.

An exchange pair gives rise to exchange $( d+2 )$-angles
\begin{align}
\label{equ:def:homological_Ptolemy_relations:10}
  & s_{ d+1 } \xrightarrow{} x_d \xrightarrow{} \cdots \xrightarrow{} x_1 \xrightarrow{} s_0 \xrightarrow{ \gamma_0 } \Sigma^d s_{ d+1 }, \\
\label{equ:def:homological_Ptolemy_relations:20}
  & s_0 \xrightarrow{} y_1 \xrightarrow{} \cdots \xrightarrow{} y_d \xrightarrow{} s_{ d+1 } \xrightarrow{ \gamma_{ d+1 } } \Sigma^d s_0
\end{align}  
with $\gamma_0 \neq 0$ and $\gamma_{ d+1 } \neq 0$.

The higher tropical Ptolemy relations for a homomorphism $f : \K_0^{ \split }( \catS ) \xrightarrow{} \BZ$ are the equations of the form
\begin{equation}
\label{equ:def:homological_Ptolemy_relations:30}
  (-1)^{ d+1 }f( s_{ d+1 } ) + f( s_0 )
  = \max
  \Bigg\{
    \sum_{ p=1 }^d (-1)^{ p+1 }f( x_p ),
    \sum_{ p=1 }^d (-1)^{ p+1 }f( y_p )
  \Bigg\}
\end{equation}
where $s_0$ and $s_{ d+1 }$ form an exchange pair with exchange $( d+2 )$-angles \eqref{equ:def:homological_Ptolemy_relations:10} and \eqref{equ:def:homological_Ptolemy_relations:20}.
\end{Definition}

\begin{Remark}
\label{rmk:higher_tropical_Ptolemy_relations}
If $f$ satisfies all higher tropical Ptolemy relations, then it is a higher tropical frieze.  

To see this, observe that the category $\catS$ is $2d$-Calabi--Yau, so the Serre functor is $\Sigma^{ 2d }$ and the $d$-Auslander--Reiten translation is $\tau_d = ( \Sigma^d )^{ -1 }\Sigma^{ 2d } = \Sigma^d$.  As remarked in Setup \ref{set:blanket}, the Auslander--Reiten $( d+2 )$-angle \eqref{equ:def:higher_tropical_friezes:10} is hence
\[
  \Sigma^d s 
  \xrightarrow{} e_d
  \xrightarrow{} \cdots
  \xrightarrow{} e_1 
  \xrightarrow{} s
  \xrightarrow{ \delta } \Sigma^{ 2d } s.
\]
There is also a $( d+2 )$-angle
\[
  s
  \xrightarrow{} 0
  \xrightarrow{} \cdots
  \xrightarrow{} 0
  \xrightarrow{} \Sigma^d s 
  \xrightarrow{ \id_{ \Sigma^d s } } \Sigma^d s,
\]
and these are exchange $( d+2 )$-angles for the exchange pair consisting of $\Sigma^d s$ and $s$.  The corresponding higher tropical Ptolemy relation is
\[
  (-1)^{ d+1 }f( \Sigma^d s ) + f( s )
  = \max
  \Bigg\{
    \sum_{ p=1 }^d (-1)^{ p+1 }f( e_p ) \,,
    0
  \Bigg\},
\]
recovering the higher tropical local relation \eqref{equ:def:higher_tropical_friezes:20} because $\tau_d = \Sigma^d$.
\end{Remark}

\begin{Example}
\label{exa:homomorphism}
If $f$ factors through
\[
%\label{equ:exa:homomorphism:2}
  Q : \K_0^{ \split }( \catS ) \xrightarrow{} \K_0( \catS ),
\]
the canonical surjection onto the Grothendieck group, then $f$ satisfies all higher tropical Ptolemy relations.  In particular, it is a higher tropical frieze by Remark \ref{rmk:higher_tropical_Ptolemy_relations}.

To see this, recall that $\K_0^{ \split }( \catS )$ has the subgroup
\begin{equation}
\label{equ:I}
  I
  = \Bigg\langle
    \sum_{ p=0 }^{ d+1 } (-1)^p[s_p]
    \,\Bigg|\,
    \begin{array}{l}
      \mbox{$s_{ d+1 } \xrightarrow{} \cdots \xrightarrow{} s_0 \xrightarrow{ \gamma_0 } \Sigma^d s_{ d+1 }$} \\[1mm]
      \mbox{is a $( d+2 )$-angle in $\catS$}
     \end{array}
  \Bigg\rangle.
\end{equation}
The Grothendieck group of $\catS$ was defined in \cite[def.\ 2.1]{Bergh-Thaule_The-Grothendieck-group-of-an-n-angulated-category}; it is
\[
%\label{equ:K}
  \K_0( \catS ) = \K_0^{ \split }( \catS ) / I.
\]
Note that \cite[def.\ 2.1]{Bergh-Thaule_The-Grothendieck-group-of-an-n-angulated-category} is equivalent to this formula, but looks different because it does not use $\K_0^{ \split }( \catS )$.  Since $Q$ is the canonical surjection onto the quotient,
\begin{equation}
\label{equ:Ker_Q}
  \Ker Q = I
\end{equation}
is clear.  

Assume that $f$ factors through $Q$.  Then $f$ is zero on $I$, so in particular,
\begin{equation}
\label{equ:exa:homomorphism:5}
  \sum_{ p=0 }^{ d+1 } ( -1 )^p f( s_p ) = 0
\end{equation}
for each $( d+2 )$-angle $s_{ d+1 } \xrightarrow{} \cdots \xrightarrow{} s_0 \xrightarrow{} \Sigma^d s_{ d+1 }$.  Hence the exchange $( d+2 )$-angle \eqref{equ:def:homological_Ptolemy_relations:10} gives 
\begin{equation}
\label{equ:exa:homomorphism:10}
  f( s_0 ) + \sum_{ p=1 }^d ( -1 )^p f( x_p ) + (-1)^{ d+1 }f( s_{ d+1 } ) = 0,
\end{equation}
and the exchange $( d+2 )$-angle \eqref{equ:def:homological_Ptolemy_relations:20} gives 
\[
  f( s_{ d+1 } ) + \sum_{ p=1 }^d ( -1 )^{ d+1-p } f( y_p ) + (-1)^{ d+1 }f( s_0 ) = 0.
\]
Note that the signs in the last equation are correct; they arise from the opposite order of the numbering in \eqref{equ:def:homological_Ptolemy_relations:20}.  Multiplying by $( -1 )^{ d+1 }$ gives
\[
  ( -1 )^{ d+1 }f( s_{ d+1 } ) + \sum_{ p=1 }^d ( -1 )^p f( y_p ) + f( s_0 ) = 0.
\]
The last equation and Equation \eqref{equ:exa:homomorphism:10} show
\[
  ( -1 )^{ d+1 }f( s_{ d+1 } ) + f( s_0 )
  =
  \sum_{ p=1 }^d ( -1 )^{ p+1 } f( x_p )
  =
  \sum_{ p=1 }^d ( -1 )^{ p+1 } f( y_p ),
\]
and the higher tropical Ptolemy relation \eqref{equ:def:homological_Ptolemy_relations:30} follows.
\end{Example}

\section{Background: The index and the relative index}
\label{sec:background3}

The following notion was introduced in \cite[def.\ 5.3]{Oppermann-Thomas_Higher-dimensional-cluster-combinatorics-and-representation-theory} as a generalisation of cluster tilting subcategories of triangulated categories.

\begin{Definition}
[Oppermann--Thomas cluster tilting subcategories]
An Oppermann--Thomas cluster tilting subcategory is an additive subcategory $\catT$ of a $( d+2 )$-angulated category which satisfies:
\begin{itemize}
\setlength\itemsep{4pt}

  \item  $\catT$ is $d$-rigid, that is, $\Hom( \catT,\Sigma^d \catT ) = 0$.

  \item  Each $s$ in the $( d+2 )$-angulated category permits a $( d+2 )$-angle $t_d \xrightarrow{} \cdots \xrightarrow{} t_0 \xrightarrow{} s \xrightarrow{} \Sigma^d t_d$ with the $t_p$ in $\catT$.  \qedhere

\end{itemize}
\end{Definition}

The following notion was introduced in \cite[def.\ B]{Jorgensen_Tropical-friezes-and-the-index-in-higher-homological-algebra} based on \cite[sec.\ 1]{Dehy-Keller_On-the-combinatorics-of-rigid-objects-in-2-Calabi-Yau-categories} and \cite[sec.\ 2.1]{Palu_Cluster-characters-for-2-Calabi-Yau-triangulated-categories}, and the idea goes back to \cite[thm.\ 3.1]{Auslander-Reiten_Modules-determined-by-their-composition-factors}.  
\begin{Definition}
[$\index_{ \catT }$]
Let $\catT \subseteq \catS$ be an Oppermann--Thomas cluster tilting subcategory, let $s$ be an object of $\catS$, and let $t_d \xrightarrow{} \cdots \xrightarrow{} t_0 \xrightarrow{} s \xrightarrow{} \Sigma^d t_d$ be a $( d+2 )$-angle with the $t_p$ in $\catT$.  The index of $s$ with respect to $\catT$ is the element
\begin{equation}
\label{equ:index_T}
  \index_{ \catT }( s )
  =
  \sum_{ p=0 }^d ( -1 )^p [ t_p ]
\end{equation}
of the split Grothendieck group $\K_0^{ \split }( \catT )$.  It is well defined by \cite[rmk.\ 5.4]{Jorgensen_Tropical-friezes-and-the-index-in-higher-homological-algebra}.
\end{Definition}

We now recall the definition of the relative index with respect to a general subcategory.  Relative indices were introduced in \cite[p.\ 3 and def.\ 2.18]{Jorgensen-Shah_Grothendieck-groups-of-d-exangulated-categories-and-a-modified-Caldero-Chapoton-map} building on \cite[def.\ 4.10, prop.\ 4.11, and rmk.\ 4.55]{Padrol-Palu-Pilaud-Plamondon_Associahedra-for-finite-type-cluster-algebras-and-minimal-relations-between-g-vectors}.

\begin{Definition}
[$\index_{ \catX }$]
\label{def:index_X}
Let $\catX \subseteq \catS$ be an additive subcategory.  Then $\K_0^{ \split }( \catS )$ has the subgroup
\begin{equation}
\label{equ:I_X}
  I_{ \catX }
  = \Bigg\langle
    \sum_{ p=0 }^{ d+1 } (-1)^p[s_p]
    \,\Bigg|\,
    \begin{array}{l}
      \mbox{$s_{ d+1 } \xrightarrow{} \cdots \xrightarrow{} s_0 \xrightarrow{ \gamma_0 } \Sigma^d s_{ d+1 }$ is a $( d+2 )$-angle} \\[1mm]
      \mbox{in $\catS$ with $\catS( \catX,\gamma_0 ) = 0$}
     \end{array}
  \Bigg\rangle.
\end{equation}
In \cite[p.\ 3 and def.\ 2.18]{Jorgensen-Shah_Grothendieck-groups-of-d-exangulated-categories-and-a-modified-Caldero-Chapoton-map}, the relative Grothendieck group was defined as
\[
%\label{equ:G_X}
  G_{ \catX } = \K_0^{ \split }( \catS ) / I_{ \catX },
\]
and the relative index was defined as the canonical surjection
\[
%\label{equ:index_X}
  \index_{ \catX } : \K_0^{ \split }( \catS ) \xrightarrow{} G_{ \catX }
\]
onto the quotient.  Note that
\begin{equation}
\label{equ:Ker_index_X}
  \Ker \index_{ \catX } = I_{ \catX }
\end{equation}
is clear.
\end{Definition}

\begin{Remark}
If $\catX = \catT$ is an Oppermann--Thomas cluster tilting subcategory of $\catS$, then $\index_{ \catX }$ can be identified with $\index_{ \catT }$ as defined in Equation \eqref{equ:index_T}.  In particular, in this case $G_{ \catX }$ is isomorphic to $\K_0^{ \split }( \catT )$.  This was proved in \cite[thm.\ 3.10]{Jorgensen-Shah_Grothendieck-groups-of-d-exangulated-categories-and-a-modified-Caldero-Chapoton-map} and will be used without further comment.
\end{Remark}

\section{Preliminary definitions and results}
\label{sec:preliminary_definitions_and_results}

We start the section with two key definitions and continue with a number of results about them which will be our tools for the proofs of Theorems \ref{thm:all_tropical_friezes_from_index_T_for_d_equal_to_1}, \ref{thm:Jorgensen_Theorem_D}, \ref{thm:Jorgensen_Theorem_D_improved}, \ref{thm:local_and_Ptolemy_relations}, \ref{thm:non-extending_values}.

\begin{Definition}
[The homomorphism $\chi$ and the subcategory $\catX_f$]
\label{def:chi_and_Xf}
\begin{enumerate}
\setlength\itemsep{4pt}

  \item  Let the homomorphism $\chi : \K_0^{ \split }( \catS ) \xrightarrow{} \K_0^{ \split }( \catS )$ be defined by extending the assignment $[s] \mapsto \chi( s )$ where $s$ is an indecomposable object and
\[
  \chi(s)
  = [s]
  + \sum_{ p=1 }^d (-1)^p[e_p]
  + (-1)^{ d+1 }[\Sigma^d s]
\]
is the ``Euler'' sum of the Auslander--Reiten $( d+2 )$-angle \eqref{equ:AR-angle2}.

  \item  For each homomorphism $f : \K_0^{ \split }( \catS ) \xrightarrow{} \BZ$, let an additive subcategory be given by
\[
  \catX_f = \add \big\{ s \in \ind \catS \,\big|\, f\big( \chi( s ) \big) > 0 \big\}.  \qedhere
\]

\end{enumerate}
\end{Definition}

\begin{Definition}
[The homological functor $\functFS$]
\label{def:functFS}
We let $\objS = \objS_1 \oplus \cdots \oplus \objS_{ \numS }$ be the sum of the indecomposable objects of $\catS$ up to isomorphism and define the algebra $\EndS = \End_{ \catS }( \objS )$ and the homological functor
\[
  \functFS : \catC \xrightarrow{} \mod \EndS
  \;\;,\;\;
  \functFS( - ) = \catC( \objS,- ).
\]
Note that $\EndS$ is a finite dimensional $k$-algebra since $\catS$ is $k$-linear and $\Hom$-finite, and that if $s$ is in $\catS$ then $\functFS( s ) = \catS( \objS,s )$.
\end{Definition}

\begin{Lemma}
\label{lem:functFS}
The homological functor $\functFS$ has the following properties.
\begin{enumerate}
\setlength\itemsep{4pt}

  \item  $\functFS$ restricts to an equivalence of categories $\catS \xrightarrow{} \prj \EndS$.
  
  \item  There is a bijection
\[
  \ind \catS
  \xrightarrow{}
  \left\{
    \begin{array}{l}
      \mbox{isomorphism classes of indecomposable} \\
      \mbox{projective right $\EndS$-modules}
    \end{array}  
  \right\}
\]
given by $s \mapsto \functFS( s ) = \catS( \objS,s )$.

  \item  There is a bijection
\[
  \ind \catS
  \xrightarrow{}
  \left\{
    \begin{array}{l}
      \mbox{isomorphism classes of} \\
      \mbox{simple right $\EndS$-modules}
    \end{array}  
  \right\}
\]
given by $s \mapsto \top \functFS( s ) = \top \catS( \objS,s )$.

  \item  For each $s \in \ind \catS$ we have $\top \functFS( s ) \cong \Image \functFS( \delta_s )$ where $\delta_s$ is the connecting morphism from the Auslander--Reiten $( d+2 )$-angle in Equation \eqref{equ:AR-angle}.

  \item  For each $s \in \ind \catS$ we have $\End_{ \EndS }\!\big( \top \functFS( s ) \big) \cong k$.

\end{enumerate}
\end{Lemma}

\begin{proof}
(i):  See \cite[prop.\ 2.2(e)]{Auslander_Representation-theory-of-Artin-algebras-I}.

(ii):  This is immediate by part (i).

(iii):  See \cite[prop.\ 2.7]{Auslander_Representation-theory-of-Artin-algebras-I} and \cite[cor.\ 1.3(b), prop.\ 2.1 and cor.\ 2.6]{Auslander_Representation-theory-of-Artin-algebras-II}.

(iv):  See \cite[cor.\ 2.6]{Auslander_Representation-theory-of-Artin-algebras-II} and \cite[prop.\ 2.5(a)]{Geiss-Keller-Oppermann_n-angulated-categories}.

(v):  If $s \in \ind \catS$ then $\End_{ \catS }( s ) \cong k$ by Setup \ref{set:blanket}(v).  Since $\functFS$ restricts to an equivalence of categories $\catS \xrightarrow{} \prj \EndS$ by part (i), this implies $\End_{ \EndS }\!\big( \functFS( s ) \big) \cong k$, and this again implies part (v) by \cite[cor.\ 17.12]{Anderson-Fuller_Rings-and-categories-of-modules}.
\end{proof}

The next proposition is a consequence of the methods of \cite{Fedele_Grothendieck-groups-of-triangulated-categories-via-cluster-tilting-subcategories}.  It belongs to a group of results which began with \cite[prop.\ 2.2]{Palu_Cluster-characters-for-2-Calabi-Yau-triangulated-categories} and includes \cite[thm.\ 1.2]{Fedele-Jorgensen-Shah_The-index-in-d-exact-categories}, \cite[thms.\ 6.5 and 6.6]{Fedele-Jorgensen-Shah_The-index-with-respect-to-a-contravariantly-finite-subcategory}, \cite[prop.\ 4.18]{Grabowski-Pressland_Cluster-structures-via-representation-theory}, \cite[thms.\ 4.4 and 5.9]{Jorgensen_Tropical-friezes-and-the-index-in-higher-homological-algebra}, \cite[thm.\ 3.14]{Jorgensen-Shah_The-index-with-respect-to-a-rigid-subcategory-of-a-triangulated-category}, \cite[thm.\ 5.14]{Ogawa-Shah_A-resolution-theorem-for-extriangulated-categories-with-applications-to-the-index}, \cite[lem.\ 3.5]{Plamondon_Cluster-characters-for-cluster-categories-with-infinite-dimensional-morphism-spaces}, \cite[thm.\ C]{Reid_Modules-determined-by-their-composition-factors-in-higher-homological-algebra}, and \cite[prop.\ 3.7]{Wang-Wei-Zhang_Cluster-characters-for-2-Calabi-Yau-Frobenius-extriangulated-categories}.

\begin{Proposition}
\label{pro:3}
\begin{enumerate}
\setlength\itemsep{4pt}

  \item  There is a group homomorphism $\thetaS : \K_0( \mod \EndS ) \xrightarrow{} \K_0^{ \split }( \catS )$ which is unique with the property that if 
\begin{equation}
\label{equ:pro:3:10}
  s_{ d+1 } \xrightarrow{} \cdots \xrightarrow{} s_1 \xrightarrow{ \gamma_1 } s_0 \xrightarrow{ \gamma_0 } \Sigma^d s_{ d+1 }
\end{equation}
is a $( d+2 )$-angle in $\catS$, then
\begin{equation}
\label{equ:pro:3:20}
  \sum_{ p=0 }^{ d+1 } (-1)^p[ s_p ] = \thetaS\big( \Image \functFS ( \gamma_0 ) \big)
\end{equation}
in $\K_0^{ \split }( \catS )$.

  \item  If $s \in \ind \catS$ then
\[
%\label{equ:pro:3:110}
  \chi( s ) = \thetaS\big( \top \functFS( s ) \big)
\]
in $\K_0^{ \split }( \catS )$.

\end{enumerate}

\end{Proposition}

\begin{proof}
Part (i), existence of $\thetaS$:  If $d = 1$ then $\catS = \catC$ is triangulated and $\thetaS$ exists by \cite[thm.\ 6.5]{Fedele-Jorgensen-Shah_The-index-with-respect-to-a-contravariantly-finite-subcategory}.

Assume $d \geqslant 2$.  We claim that the homomorphism $\theta_{\cU}$ introduced in \cite[def.\ 2.16]{Fedele_Grothendieck-groups-of-triangulated-categories-via-cluster-tilting-subcategories} can be used as $\thetaS$ if we replace $\cU$ in \cite{Fedele_Grothendieck-groups-of-triangulated-categories-via-cluster-tilting-subcategories} by $\catS$.  By \cite[thm.\ 1]{Geiss-Keller-Oppermann_n-angulated-categories} the $( d+2 )$-angle \eqref{equ:pro:3:10} in $\catS$ gives a tower of triangles in $\catC$,
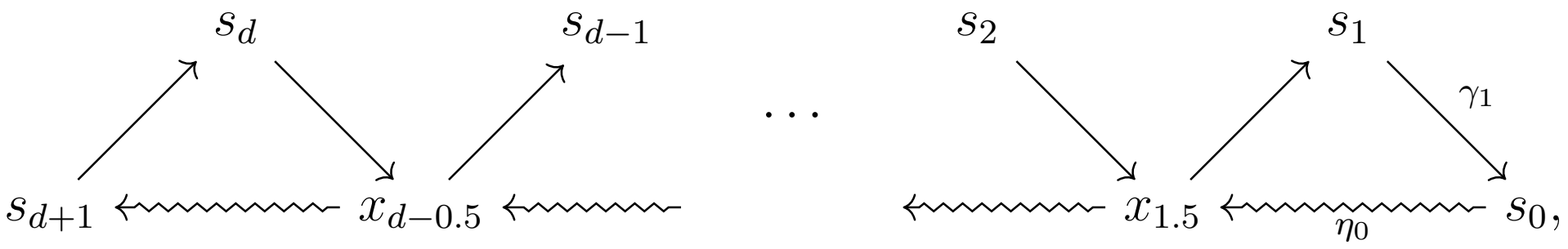
\[
  \begin{tikzcd}
  [
  % 1. Set a fixed center-to-center distance for rows and columns
  row sep={0.75cm, between origins},
  column sep={0.75cm, between origins},
  % 2. Keep normal node sizes so arrows naturally stop at the text edge
  nodes={anchor=center, inner sep=4pt}
  ]
	&& {s_d} &&&& {s_{ d-1 }} &&&& {s_2} &&&& {s_1} && \\
	&&&&&&&& \cdots \\
	{s_{ d+1 }} &&&& {x_{ d-0.5 }} &&& {} && {} &&& {x_{ 1.5 }} &&&& {s_0,}
	\arrow[from=1-3, to=3-5]
	\arrow[from=1-11, to=3-13]
	\arrow["{\gamma_1}", from=1-15, to=3-17]
	\arrow[from=3-1, to=1-3]
	\arrow[from=3-5, to=1-7]
	\arrow[squiggly, from=3-5, to=3-1]
	\arrow[squiggly, from=3-8, to=3-5]
	\arrow[from=3-13, to=1-15]
	\arrow[squiggly, from=3-13, to=3-10]
	\arrow["{\eta_0}", squiggly, from=3-17, to=3-13]
  \end{tikzcd}
\]
such that the composition along the lower edge of the diagram is $\gamma_0$.  Wavy arrows indicate that $\Sigma$ should be applied to the target; for instance, $\eta_0$ is actually a morphism $s_0 \xrightarrow{} \Sigma x_{ 1.5 }$.  We now prove Equation \eqref{equ:pro:3:20} by the following computation:
\[
  \sum_{ p=0 }^{ d+1 } (-1)^p[ s_p ]
  \stackrel{ \rm (a) }{ = } 
  \thetaS\big( \Image \functFS ( \eta_0 ) \big)
  \stackrel{ \rm (b) }{ = }
  \thetaS\big( \Coker \functFS ( \gamma_1 ) \big)
  \stackrel{ \rm (c) }{ = } 
  \thetaS\big( \Image \functFS ( \gamma_0 ) \big).
\]
Equality (a) holds by the last line of the proof of \cite[prop.\ 5.4]{Fedele_Grothendieck-groups-of-triangulated-categories-via-cluster-tilting-subcategories}.  Equality (b) holds because applying the homological functor $\functFS$ to the triangle $s_1 \xrightarrow{ \gamma_1 } s_0 \xrightarrow{ \eta_0 } \Sigma x_{ 1.5 } \xrightarrow{} \Sigma s_1$ induces a long exact sequence which contains
\[
  \functFS( s_1 )
  \xrightarrow{ \functFS( \gamma_1 ) }
  \functFS( s_0 )
  \xrightarrow{ \functFS( \eta_0 ) }
  \functFS( \Sigma x_{ 1.5 } ).
\]
Equality (c) holds because applying the functor $\functFS$ to the $( d+2 )$-angle \eqref{equ:pro:3:10} gives a long exact sequence which contains
\[
%\label{equ:pro:3:30}
  \functFS( s_1 )
  \xrightarrow{ \functFS( \gamma_1 ) }
  \functFS( s_0 )
  \xrightarrow{ \functFS( \gamma_0 ) }
  \functFS( \Sigma^d s_{ d+1 } ).
\]
The sequence is exact by \cite[prop.\ 2.5(a)]{Geiss-Keller-Oppermann_n-angulated-categories}.

Part (i), uniqueness of $\thetaS$, and part (ii):  Using the Auslander--Reiten $( d+2 )$-angle
\[
  \Sigma^d s
  \xrightarrow{} e_d
  \xrightarrow{} \cdots
  \xrightarrow{} e_1
  \xrightarrow{} s
  \xrightarrow{ \delta_s } \Sigma^{ 2d }s
\]
from \eqref{equ:AR-angle2} as the $( d+2 )$-angle \eqref{equ:pro:3:10}, Equation \eqref{equ:pro:3:20} reads
\[
  [s]
  + \sum_{ p=1 }^d (-1)^p[e_p]
  + (-1)^{ d+1 }[\Sigma^d s]
  = \thetaS\big( \Image \functFS( \delta_s ) \big),
\]
and combining with Definition \ref{def:chi_and_Xf}(i) and Lemma \ref{lem:functFS}(iv) gives
\[
%\label{equ:lem:11:20}
  \chi( s ) = \thetaS\big( \top \functFS( s ) \big)
\]
in $\K_0^{ \split }( \catS )$.  This proves part (ii).  It also proves uniqueness of $\thetaS$ because the classes of the modules $\top \functFS( s )$ generate $\K_0( \mod \EndS )$ since each simple right $\EndS$-module has the form $\top \functFS( s )$ up to isomorphism by Lemma \ref{lem:functFS}(iii).
\end{proof}

The following lemma expresses general relations in the split Grothendieck group as linear combinations of relations arising from Auslander--Reiten $( d+2 )$-angles.  The idea is due to \cite[thm., p.\ 358]{Butler_Grothendieck-groups-and-almost-split-sequences} and was pursued in \cite[prop.\ 2.1]{Auslander_Relations-for-Grothendieck-groups-of-Artin-algebras}, which is a close antecedent of our lemma.  Earlier work in the (higher) angulated case can be found in \cite[thms.\ A and D]{Fedele_Grothendieck-groups-of-triangulated-categories-via-cluster-tilting-subcategories}, \cite[thm.\ 2.1]{Xiao-Zhu_Relations-for-the-Grothendieck-groups-of-triangulated-categories}, \cite[thm.\ 3.8]{Zhou_Grothendieck-groups-and-Auslander-Reiten-d-plus-2-angles}.

\begin{Lemma}
\label{lem:11}
If 
\[
  s_{ d+1 } \xrightarrow{} \cdots \xrightarrow{} s_1 \xrightarrow{} s_0 \xrightarrow{ \gamma_0 } \Sigma^d s_{ d+1 }
\]
is a $( d+2 )$-angle in $\catS$, then
\[
%\label{equ:lem:11:10}
  \sum_{ p=0 }^{ d+1 } (-1)^p[ s_p ] 
  = \sum_{ s \in \ind \catS } \chi( s )\dim_k \Image \catS( s,\gamma_0 )
\]
in $\K_0^{ \split }( \catS )$.
\end{Lemma}

\begin{proof}
We claim that it is enough to prove
\begin{equation}
\label{equ:lem:11:10}
  \big[ \Image \functFS( \gamma_0 ) \big]
  =
  \sum_{ s \in \ind \catS }
  \big[ \top \functFS( s ) \big]
  \dim_k \Image \catS( s,\gamma_0 )
\end{equation}
in $\K_0( \mod \EndS )$.  Indeed, applying $\thetaS$ of Proposition \ref{pro:3} to this equation and combining with Proposition \ref{pro:3}(ii) gives
\[
  \thetaS\big( \Image \functFS( \gamma_0 ) \big)
  =
  \sum_{ s \in \ind \catS }
  \thetaS\big( \top \functFS( s ) \big)
  \dim_k \Image \catS( s,\gamma_0 )
  =
  \sum_{ s \in \ind \catS }
  \chi( s )
  \dim_k \Image \catS( s,\gamma_0 )
\]
in $\K_0^{ \split }( \catS )$, and combining with Proposition \ref{pro:3}(i) then proves the lemma.

In order to prove Equation \eqref{equ:lem:11:10}, observe that it is equivalent to the claim that, for each $s \in \ind\catS$, the composition series of the right $\EndS$-module $\Image \functFS( \gamma_0 )$ contains the simple right $\EndS$-module $\top \functFS( s )$ with multiplicity $\dim_k \Image \catS( s,\gamma_0 )$.  However, $\functFS$ is a functor to $\mod \EndS$, so $\Image \functFS( \gamma_0 )$ is finite dimensional over $k$ whence its composition series contains $\top \functFS( s )$ with multiplicity 
\[
  \frac{ \dim_k \Hom_{ \EndS }\!\big( \functFS( s ),\Image \functFS( \gamma_0 ) \big) }{ \dim_k \End_{ \EndS }\!\big( \top \functFS( s ) \big) }
  = (*)
\]
by \cite[prop.\ 7.4.1]{Webb_A-course-in-finite-group-representation-theory}.  The numerator is $\dim_k \Image \Hom_{ \EndS }\!\big( \functFS( s ), \functFS( \gamma_0 ) \big)$ because $\Hom_{ \EndS }\!\big( \functFS( s ),- \big)$ is an exact functor since $\functFS( s )$ is a projective right $\EndS$-module by Lemma \ref{lem:functFS}(ii).  The denominator is $1$ by Lemma \ref{lem:functFS}(v).  So we get
\[
  (*) =
  \dim_k \Image \Hom_{ \EndS }\!\big( \functFS( s ), \functFS( \gamma_0 ) \big) = (**).
\]
Finally, since $\functFS : \catS \xrightarrow{} \prj \EndS$ is an equivalence of categories by Lemma \ref{lem:functFS}(i), we have
\[
  (**) = \dim_k \Image \catS( s,\gamma_0 )
\]
as claimed.
\end{proof}

\begin{Lemma}
\label{lem:12}
If $\catX \subseteq \catS$ is an additive subcategory, then the subgroup $I_{ \catX }$ of Equation \eqref{equ:I_X} is
\begin{equation}
\label{equ:lem:12:10}
  I_{ \catX }
  = \big\langle
    \chi( y )
    \,\big|\,
    y \in \ind \catS \setminus \ind \catX
  \big\rangle.
\end{equation}
\end{Lemma}

\begin{proof}
We will prove the inclusions between the two sides of Equation \eqref{equ:lem:12:10} separately.

$\supseteq$:  Consider the generator $\chi( y )$ of the right hand side of Equation \eqref{equ:lem:12:10} corresponding to $y \in \ind \catS \setminus \ind \catX$.  By Equation \eqref{equ:AR-angle2} there is an Auslander--Reiten $( d+2 )$-angle
\[
  \Sigma^d y
  \xrightarrow{} e_d
  \xrightarrow{} \cdots
  \xrightarrow{} e_1
  \xrightarrow{} y
  \xrightarrow{ \delta_y } \Sigma^{ 2d }y,
\]
and it is immediate from its definition that $\catS( \catX,\delta_y ) = 0$.  Hence
\[
  [y]
  + \sum_{ p=1 }^d (-1)^p[e_p]
  + (-1)^{ d+1 }[\Sigma^d y]
\]
is in $I_{ \catX }$.  But this expression equals the generator $\chi( y )$, see Definition \ref{def:chi_and_Xf}(i).

$\subseteq$:  Consider the generator $\sum_{ p=0 }^{ d+1 }(-1)^p[s_p]$ of $I_{ \catX }$ corresponding to the $( d+2 )$-angle $s_{ d+1 } \xrightarrow{} \cdots \xrightarrow{} s_0 \xrightarrow{ \gamma_0 } \Sigma^d s_{ d+1 }$ in $\catS$ with $\catS( \catX,\gamma_0 ) = 0$.  Lemma \ref{lem:11} says
\[
  \sum_{ p=0 }^{ d+1 } (-1)^p[ s_p ] 
  = \sum_{ s \in \ind \catS } \chi( s )\dim_k \Image \catS( s,\gamma_0 ).
\]
In the second sum, the summands corresponding to $s \in \ind \catX$ are zero, so the second sum is in the right hand side of Equation \eqref{equ:lem:12:10}.  Hence so is the generator $\sum_{ p=0 }^{ d+1 }(-1)^p[s_p]$.
\end{proof}

\begin{Lemma}
\label{lem:X}
Let $\catX \subseteq \catS$ be an additive subcategory, $\varphi : G_{ \catX } \xrightarrow{} \BZ$ a homomorphism.  Define
\[
  f = \varphi \circ \index_{ \catX }
\]
and assume $f\big( \chi( x ) \big) \geqslant 0$ for $x \in \ind \catX$.

Then:
\begin{enumerate}
\setlength\itemsep{4pt}

  \item  $\catX_f = \add \big\{ x \in \ind \catX \,\big|\, f\big( \chi( x ) \big) > 0 \big\}$.

  \item  $s \in \ind \catS \Rightarrow f\big( \chi( s ) \big) \geqslant 0$.

\end{enumerate}
\end{Lemma}

\begin{proof}
First observe that
\begin{equation}
\label{equ:lem:X:10}
  s \in \ind \catS \setminus \ind \catX
  \;\Rightarrow\;
  f\big( \chi( s ) \big) = 0.
\end{equation}
Indeed, if $s \in \ind \catS \setminus \ind \catX$ then $\chi( s ) \in I_{ \catX }$ by Lemma \ref{lem:12} whence  $\chi( s ) \in \Ker \index_{ \catX }$ by Equation \eqref{equ:Ker_index_X}, so we have $f\big( \chi( s ) \big) = \varphi \circ \index_{ \catX }\big( \chi( s ) \big) = 0$.  

(i): By Definition \ref{def:chi_and_Xf}(ii) we have $\catX_f = \add \big\{ s \in \ind \catS \,\big|\, f\big( \chi( s ) \big) > 0 \big\}$.  By Equation \eqref{equ:lem:X:10}, indecomposable objects outside $\catX$ are also outside $\catX_f$, so part (i) holds. 

(ii):  Let $s \in \ind \catS$ be given.  The desired conclusion $f\big( \chi( s ) \big) \geqslant 0$ holds by assumption for $s \in \ind \catX$ and by Equation \eqref{equ:lem:X:10} for $s \in \ind \catS \setminus \ind \catX$.  
\end{proof}

\begin{Lemma}
\label{lem:d_even}
Assume that $d$ is even.  Let $f : \K_0^{ \split }( \catS ) \xrightarrow{} \BZ$ be a homomorphism.  Then the following conditions are equivalent:
\begin{enumerate}
\setlength\itemsep{4pt}

  \item  $f\big( \chi( s ) \big) \geqslant 0$ for each $s \in \ind \catS$.

  \item  $f\big( \chi( s ) \big) = 0$ for each $s \in \ind \catS$.

\end{enumerate}
\end{Lemma}

\begin{proof}
(ii)$\Rightarrow$(i) is trivial.

(i)$\Rightarrow$(ii): Assume condition (i) is satisfied.  The object $\objS$ of Definition \ref{def:functFS} clearly satisfies
\begin{equation}
\label{equ:lem:d_even:10}
  \Sigma^d \objS \cong \objS.
\end{equation}
There is a $( d+2 )$-angle
\[
  \objS
  \xrightarrow{} 0
  \xrightarrow{} \cdots
  \xrightarrow{} 0
  \xrightarrow{} \Sigma^d \objS
  \xrightarrow{ \id_{ \Sigma^d \objS } } \Sigma^d \objS
\]
where the connecting morphism is the identity.  Applying Lemma \ref{lem:11} gives
\[
  [ \Sigma^d \objS ] + (-1)^{ d+1 }[ \objS ]
  =
  \sum_{ s \in \ind \catS } \chi( s )\dim_k \Image \catS( s,\id_{ \Sigma^d \objS } ).
\]
The left hand side is zero by Equation \eqref{equ:lem:d_even:10} because $d$ is even.  On the right hand side, we have $\Image \catS( s,\id_{ \Sigma^d \objS } ) \cong \catS( s,\Sigma^d \objS ) \cong \catS( s,\objS )$ where we used Equation \eqref{equ:lem:d_even:10} again.  Hence the equation reads
\[
  0 = \sum_{ s \in \ind \catS } \chi( s )\dim_k \catS( s,\objS ),
\]
and applying $f$ gives
\[
  0 = \sum_{ s \in \ind \catS } f\big( \chi( s ) \big)\dim_k \catS( s,\objS ).
\]
This implies condition (ii) because $\dim_k \catS( s,\objS ) > 0$ for each $s \in \ind \catS$ since, by construction, $\objS$ has a summand isomorphic to $s$ for each $s \in \ind \catS$.
\end{proof}

We end the section with three items that do not depend on the theory developed above.  Lemma \ref{lem:positivity} is an elementary consequence of Definition \ref{def:higher_tropical_friezes}.  Lemma \ref{lem:6} has essentially the same proof as \cite[lem.\ 6.1]{Jorgensen_Tropical-friezes-and-the-index-in-higher-homological-algebra} which it generalises.  Lemma \ref{lem:c_equals_e} is an elementary item of combinatorics.

\begin{Lemma}
\label{lem:positivity}
Let $f : \K_0^{ \split }( \catS ) \xrightarrow{} \BZ$ be a higher tropical frieze and let $s \in \ind \catS$ be given.  Then:
\begin{enumerate}
\setlength\itemsep{4pt}

  \item  $f\big( \chi( s ) \big) \geqslant 0$.
  
  \item  $f\big( \chi( s ) \big) > 0 \;\Rightarrow\; ( -1 )^{ d+1 }f( \Sigma^d s ) + f( s ) = 0$.

\end{enumerate}
\end{Lemma}

\begin{proof}
Observe that since we have $\tau_d = \Sigma^d$, Definition \ref{def:higher_tropical_friezes} gives
\begin{equation}
\label{equ:lem:positivity:10}
  ( -1 )^{ d+1 }f( \Sigma^d s ) + f( s )
  = 
  \max
  \Bigg\{
    \sum_{ p=1 }^{ d }( -1 )^{ p+1 } f( e_p ), \, 0
  \Bigg\},
\end{equation}
where the $e_p$ come from the Auslander--Reiten $( d+2 )$-angle \eqref{equ:def:higher_tropical_friezes:10}.

(i):  Equation \eqref{equ:lem:positivity:10} implies
\[
  ( -1 )^{ d+1 }f( \Sigma^d s ) + f( s ) \geqslant \sum_{ p=1 }^d (-1)^{ p+1 }f( e_p ),
\]
and reorganising terms, this says
\[
  f( s )
  + \sum_{ p=1 }^d (-1)^pf( e_p )  
  + ( -1 )^{ d+1 }f( \Sigma^d s ) 
  \geqslant
  0.
\]
Combining with Definition \ref{def:chi_and_Xf}(i) shows $f\big( \chi( s ) \big) \geqslant 0$.

(ii):  We will prove the contrapositive of the statement in part (ii), so assume $( -1 )^{ d+1 }f( \Sigma^d s ) + f( s ) \neq 0$.  Then Equation \eqref{equ:lem:positivity:10} implies
\[
  ( -1 )^{ d+1 }f( \Sigma^d s ) + f( s ) = \sum_{ p=1 }^d ( -1 )^{ p+1 }f( e_p ),
\]
and reorganising terms, this says
\[
  f( s ) + \sum_{ p=1 }^d ( -1 )^p f( e_p ) + ( -1 )^{ d+1 }f( \Sigma^d s ) = 0.
\]
Combining with Definition \ref{def:chi_and_Xf}(i) shows $f\big( \chi( s ) \big) = 0$.
\end{proof}

\begin{Lemma}
\label{lem:6}
Let $\catX \subseteq \catS$ be an additive, $d$-rigid subcategory.  Let $s_0$ and $s_{ d+1 }$ in $\ind \catS$ be an exchange pair and let
\[
  s_0 \xrightarrow{ \gamma_0 } \Sigma^d s_{ d+1 }
  \;\;,\;\;
  s_{ d+1 } \xrightarrow{ \gamma_{ d+1 } } \Sigma^d s_0
\]
be morphisms.  Then 
\[
  \catS( \catX,\gamma_0 ) = 0
  \;\;\mbox{or}\;\;
  \catS( \catX,\gamma_{ d+1 } ) = 0.
\]
\end{Lemma}

\begin{proof}
Suppose $\catS( \catX,\gamma_0 ) \neq 0$.  We must show $\catS( \catX,\gamma_{ d+1 } ) = 0$.  

Equivalently, if there exists $x \in \catX$ and $x \xrightarrow{ \xi } s_0$ such that $\gamma_0 \circ \xi \neq 0$, then for $x' \in \catX$ and $x' \xrightarrow{ \xi' } s_{ d+1 }$ we must show $\gamma_{ d+1 } \circ \xi' = 0$.

So suppose we have $x \in \catX$ and $x \xrightarrow{ \xi } s_0$ such that $\gamma_0 \circ \xi \neq 0$.  Then the induced map $\catS( \Sigma^d s_0,\Sigma^{ 2d }s_{ d+1 } ) \xrightarrow{ ( \Sigma^d \xi )^* } \catS( \Sigma^d x,\Sigma^{ 2d }s_{ d+1 } )$ is non-zero because it sends $\Sigma^d \gamma_0$ to $( \Sigma^d \gamma_0 ) \circ ( \Sigma^d \xi ) \neq 0$.  Hence the upper arrow of the following commutative square, which exists because $\catS$ is $2d$-Calabi--Yau, is non-zero.  
\[
  \begin{tikzcd}
	\dual\!\catS( \Sigma^d x,\Sigma^{ 2d }s_{ d+1 } ) && \dual\!\catS( \Sigma^d s_0,\Sigma^{ 2d }s_{ d+1 } ) \\
	\catS( s_{ d+1 },\Sigma^d x ) && \catS( s_{ d+1 },\Sigma^d s_0 )
	\arrow["\dual\!\big( ( \Sigma^d \xi )^* \big)", from=1-1, to=1-3]
	\arrow["\rotatebox{270}{$\cong$}"', from=1-1, to=2-1]
	\arrow["\rotatebox{270}{$\cong$}", from=1-3, to=2-3]
	\arrow["( \Sigma^d \xi )_*"', from=2-1, to=2-3]
  \end{tikzcd}
\]
It follows that the lower arrow is non-zero, hence surjective because the codomain is $k$ since $s_0$ and $s_{ d+1 }$ are an exchange pair.  So there exists $s_{ d+1 } \xrightarrow{ \sigma } \Sigma^d x$ such that $( \Sigma^d \xi )_*( \sigma ) = \gamma_{ d+1 }$, that is,
\[
  ( \Sigma^d \xi ) \circ \sigma = \gamma_{ d+1 }.
\]
Now let $x' \in \catX$ and $x' \xrightarrow{ \xi' } s_{ d+1 }$ be given.  Then $\gamma_{ d+1 } \circ \xi' = ( \Sigma^d \xi ) \circ \sigma \circ \xi'$ by the displayed equation.  This expression is zero as desired because already the composition $x' \xrightarrow{ \xi' } s_{ d+1 } \xrightarrow{ \sigma } \Sigma^d x$ is zero since $\catX$ is $d$-rigid.
\end{proof}

\begin{Lemma}
\label{lem:c_equals_e}
Let $V$ be a cyclically ordered set with finite, odd cardinality $| V |$.  Let $v^-$ denote the predecessor of $v$ in $V$.  Let $c$ and $e$ be maps $V \xrightarrow{} \BZ$.  

If $c( v ) + c( v^- ) = e( v ) + e( v^- )$ for each $v \in V$ then $c = e$.  
\end{Lemma}

\begin{proof}
The assumption $c( v ) + c( v^- ) = e( v ) + e( v^- )$ implies
\[
  c( v ) - e( v ) = -\big( c( v^- ) - e( v^- ) \big)
\]
for each $v \in V$.  Iterating this $| V |$ times returns to $v$, and since $| V |$ is odd, we get
\[
  c( v ) - e( v ) = -\big( c( v ) - e( v ) \big),
\]
forcing $c( v ) = e( v )$ for each $v \in V$.
\end{proof}

\section{Proof of Theorem \ref{thm:non-extending_values}}
\label{sec:non-extending_values}

\begin{Remark}
\label{rmk:A_2}
Consider the $( d+2 )$-angulated category $\cC( A_2^d )$, see Remark \ref{rmk:higher_tropical_friezes}.  The isomorphism classes of indecomposable objects can be ordered cyclically, with representatives
\[
  \ind \cC( A_2^d )
  = \{ \objS_0, \ldots, \objS_{ 2d+2 } \}
\]  
where the subscripts are elements of $\BZ/( 2d+3 )\BZ$, such that the following are satisfied:
\begin{enumerate}
\setlength\itemsep{4pt}

  \item  Up to isomorphism, the Auslander--Reiten $( d+2 )$-angles are
\[
  \objS_{ i-d-1 }
  \xrightarrow{} \objS_{ i-d }
  \xrightarrow{} \cdots
  \xrightarrow{} \objS_{ i-1 }
  \xrightarrow{} \objS_i
  \xrightarrow{} \Sigma^d \objS_{ i-d-1 }
\]
for $i \in \BZ/( 2d+3 )\BZ$ whence
\[
%\label{equ:rmk:A_2:100}
  \chi( \objS_i )
  =
  \sum_{ p=0 }^{d+1} (-1)^p[ \objS_{ i-p } ].
\]

  \item  The $d$-extension spaces are
\[
%\label{equ:rmk:A_2:50}
  \catS( \objS_i,\Sigma^d \objS_j )
  \cong
  \left\{
    \begin{array}{cl}
      k & \mbox{for } j \in \{ i+d+1,i+d+2 \}, \\[1mm]
      0 & \mbox{otherwise.}
    \end{array}
  \right.
\]

  \item  The Oppermann--Thomas cluster tilting subcategories have the form
\[
%\label{equ:rmk:A_2:200}
  \catT = \add \{ \objS_i, \objS_{ i+1 }, \ldots, \objS_{ i+d } \}
\]
for $i \in \BZ/( 2d+3 )\BZ$.

\end{enumerate}
See \cite[ex.\ 2.6]{Nkansah_Rank-functions-on-d-plus-2-angulated-categories-A-functorial-approach} and \cite[secs.\ 6 and 8]{Oppermann-Thomas_Higher-dimensional-cluster-combinatorics-and-representation-theory}.
\end{Remark}

\begin{proof}
[Proof of Theorem \ref{thm:non-extending_values}]
We define an Oppermann--Thomas cluster tilting subcategory by $\catT = \add \{ \objS_0, \objS_1, \ldots, \objS_d \}$, see Remark \ref{rmk:A_2}(iii), and let an assignment of integer values to the indecomposable objects of $\catT$ be given by
\begin{equation}
\label{equ:thm:non-extending_values:5}
  f( \objS_i )
  =
  \left\{
    \begin{array}{cl}
      1 & \mbox{if $i=0$,} \\[1mm]
      0 & \mbox{if $1 \leqslant i \leqslant d$.}
    \end{array}
  \right.
\end{equation}
We claim this cannot be extended to a higher tropical frieze $f : \K_0^{ \split }\!\big( \cC( A_2^d ) \big) \xrightarrow{} \BZ$.

Assume such an extension does exist.  Since the Auslander--Reiten $( d+2 )$-angles are given by Remark \ref{rmk:A_2}(i), the higher tropical local relations \eqref{equ:def:higher_tropical_friezes:20} for $f$ are
\begin{equation}
\label{equ:thm:non-extending_values:10}
  ( -1 )^{ d+1 }f( \objS_{ i-d-1 } )+f( \objS_i )
  = 
  \max
  \Bigg\{
    \sum_{ p=1 }^{ d }( -1 )^{ p+1 } f( \objS_{ i-p } ) \,, 0
  \Bigg\}
\end{equation}
for $i \in \BZ/( 2d+3 )\BZ$.  

Assume that $d \geqslant 2$ is even.  Then Equation \eqref{equ:thm:non-extending_values:10} implies
\[
  f( \objS_i )
  = 
  \max
  \Bigg\{
    \sum_{ p=1 }^{ d }( -1 )^{ p+1 } f( \objS_{ i-p } ) \,, 0
  \Bigg\} + f( \objS_{ i-d-1 } )
  \geqslant
  f( \objS_{ i-d-1 } )
\]
for $i \in \BZ/( 2d+3 )\BZ$ whence
\[
  f( \objS_i )
  \geqslant f( \objS_{ i-d-1 } )
  \geqslant f( \objS_{ i-2d-2 } )
  = f( \objS_{ i+1 } )
\]
for $i \in \BZ/( 2d+3 )\BZ$.  Starting from $\objS_0$ and iterating gives
\[
  f( \objS_0 ) \geqslant f( \objS_1 ) \geqslant f( \objS_2 ) \geqslant \cdots \geqslant f( \objS_ 0 ),
\]
forcing $f$ to be constant on the indecomposable objects $\objS_i$ in contradiction to Equation \eqref{equ:thm:non-extending_values:5}.

Assume that $d \geqslant 3$ is odd.  Remark \ref{rmk:A_2}(i) and Lemma \ref{lem:positivity}(i) imply
\[
%\label{equ:thm:non-extending_values:20}
  \sum_{ p=0 }^{ d+1 } ( -1 )^p f( \objS_{ i-p } ) \geqslant 0
\]
for $i \in \BZ/( 2d+3 )\BZ$.  Adding these inequalities for $i = 3$ and $i = 0$ cancels most of the terms on the left hand side.  Using that $d$ is odd shows that this leaves
\[
  f( \objS_3 ) - f( \objS_2 ) + f( \objS_1 )
  + f( \objS_{ -d+1 } ) - f( \objS_{ -d } ) + f( \objS_{ -d-1 } ) \geqslant 0,
\]
and using that $\objS_i$ is indexed by $i \in \BZ/( 2d+3 )\BZ$ this reads
\begin{equation}
\label{equ:thm:non-extending_values:30}
  f( \objS_3 ) - f( \objS_2 ) + f( \objS_1 )
  + f( \objS_{ d+4 } ) - f( \objS_{ d+3 } ) + f( \objS_{ d+2 } ) \geqslant 0.
\end{equation}
Note that no two of the $\objS_i$ in the inequality are the same since $d \geqslant 3$.

However, using the values in \eqref{equ:thm:non-extending_values:5}, Equation \eqref{equ:thm:non-extending_values:10} can be applied successively for $i$ equal to $d+1$, $d+2$, $d+3$, $d+4$ to give
\begin{align*}
  f( \objS_{ d+1 } )
  & = \max 
        \big\{	
          0,0  
        \big\} - f( \objS_0 )
    = -1, \\
  f( \objS_{ d+2 } )
  & = \max 
        \big\{	
          f( \objS_{ d+1 } ),0  
        \big\} - f( \objS_1 )
    = 0, \\
  f( \objS_{ d+3 } )
  & = \max 
        \big\{	
          f( \objS_{ d+2 } ) - f( \objS_{ d+1 } ),0  
        \big\} - f( \objS_2 )
    = 1, \\
  f( \objS_{ d+4 } )
  & = \max 
        \big\{	
          f( \objS_{ d+3 } ) - f( \objS_{ d+2 } ) + f( \objS_{ d+1 } ),0  
        \big\} - f( \objS_3 )
    = 0.
\end{align*}
These values along with \eqref{equ:thm:non-extending_values:5} give the contradiction $-1 \geqslant 0$ in the inequality \eqref{equ:thm:non-extending_values:30}.
\end{proof}

\section{Proof of Theorem \ref{thm:local_and_Ptolemy_relations}}
\label{sec:local_and_Ptolemy_relations}

Theorem \ref{thm:local_and_Ptolemy_relations} consists of parts (i) and (ii) of Theorem \ref{thm:13}, which we now prove.  Theorem \ref{thm:13}(iii) provides a key stepping stone of the proof and will also be used to prove that certain maps $f$ are higher tropical friezes.  

Note that Theorem \ref{thm:13}(iv) is not equivalent to the other parts of the theorem for $\catS = \cC( A_2^d )$ and $d$ odd.  For $d \geqslant 3$ this is the last line of Theorem \ref{thm:A_2}.  For $d = 1$ it follows because there are non-zero (higher) tropical friezes by \cite[prop.\ 3.4]{Guo_On-tropical-friezes-associated-with-Dynkin-diagrams} while $\K_0\!\big( \cC( A_2 ) \big) = 0$ by \cite[prop.\ 3.5]{Barot-Kussin-Lenzing_The-Grothendieck-group-of-a-cluster-category}.

\begin{Theorem}
\label{thm:13}
Let $f : \K_0^{ \split }( \catS ) \xrightarrow{} \BZ$ be a homomorphism.  Then the following conditions are equivalent:
\begin{enumerate}
\setlength\itemsep{4pt}

  \item  $f$ is a higher tropical frieze.

  \item  $f$ satisfies all higher tropical Ptolemy relations.
  
  \item  $f\big( \chi( s ) \big) \geqslant 0$ for each $s \in \ind \catS$ and the additive subcategory $\catX_f$ is $d$-rigid.

\end{enumerate}
If $d$ is even, then (i)--(iii) are also equivalent to:
\begin{enumerate}
\setlength\itemsep{4pt}
\setcounter{enumi}{3}

  \item  $f$ factors through the canonical surjection $Q : \K_0^{ \split }( \catS ) \xrightarrow{} \K_0( \catS )$.

\end{enumerate}
\end{Theorem}

\begin{proof}
(ii)$\Rightarrow$(i):  This was established in Remark \ref{rmk:higher_tropical_Ptolemy_relations}.

The rest of the proof will be divided according to the parity of $d$.  Assume that $d$ is odd.

(i)$\Rightarrow$(iii):  Assume condition (i) is satisfied.  Lemma \ref{lem:positivity}(i) gives $f\big( \chi( s ) \big) \geqslant 0$ for each $s \in \ind \catS$.

Let $u, u' \in \ind \catX_f$ be given.  We must show $\catS( u',\Sigma^d u ) = 0$.  Consider the $( d+2 )$-angle
\[
  u
  \xrightarrow{} 0 
  \xrightarrow{} \cdots
  \xrightarrow{} 0
  \xrightarrow{} \Sigma^d u
  \xrightarrow{ \id_{ \Sigma^d u } } \Sigma^d u.
\]
Applying Lemma \ref{lem:11} and using that $d$ is odd gives
\[
  [\Sigma^d u] + [u]
  = \sum_{ s \in \ind \catS } \chi( s )\dim_k \Image \catS( s,\id_{ \Sigma^d u } ),
\]
and evaluating $f$ on this gives
\[
  f( \Sigma^d u ) + f( u )
  = \sum_{ s \in \ind \catS } f\big( \chi( s ) \big) \dim_k \Image \catS( s,\id_{ \Sigma^d u } ).
\]
The left hand side is zero by Lemma \ref{lem:positivity}(ii) because $u \in \catX_f$ means $f\big( \chi( u ) \big) > 0$.  The right hand side is a sum of non-negative numbers, which must hence all be zero.  In particular, $f\big( \chi( u' ) \big) \dim_k \Image \catS( u',\id_{ \Sigma^d u } ) = 0$, and since $u' \in \catX_f$ means $f\big( \chi( u' ) \big) > 0$, it follows that $\dim_k \Image \catS( u',\id_{ \Sigma^d u } ) = 0$ whence $\catS( u',\Sigma^d u ) = 0$ as desired.

(iii)$\Rightarrow$(ii):  Assume condition (iii) is satisfied.  To show condition (ii), we let $s_0$ and $s_{ d+1 }$ be an exchange pair in $\ind \catS$ with exchange $( d+2 )$-angles \eqref{equ:def:homological_Ptolemy_relations:10} and \eqref{equ:def:homological_Ptolemy_relations:20}.  We will show that $f$ satisfies Equation \eqref{equ:def:homological_Ptolemy_relations:30}.

Applying Lemma \ref{lem:11} to the $( d+2 )$-angle \eqref{equ:def:homological_Ptolemy_relations:10} and using that $d$ is odd gives
\[
  [s_0] + \sum_{ p=1 }^d (-1)^p[x_p] + [s_{ d+1 }] 
  = \sum_{ s \in \ind \catS } \chi( s )\dim_k \Image \catS( s,\gamma_0 ),
\]
and evaluating $f$ on this gives
\begin{equation}
\label{equ:thm:13:100}
  f( s_0 ) + \sum_{ p=1 }^d (-1)^p f( x_p ) + f( s_{ d+1 } )
  = \sum_{ s \in \ind \catS } f\big( \chi( s ) \big)\dim_k \Image \catS( s,\gamma_0 ).
\end{equation}
Condition (iii) implies that the right hand side is non-negative.  

Similarly we get that
\begin{equation}
\label{equ:thm:13:110}
  f( s_0 ) + \sum_{ p=1 }^d (-1)^p f( y_p ) + f( s_{ d+1 } )
  = \sum_{ s \in \ind \catS } f\big( \chi( s ) \big)\dim_k \Image \catS( s,\gamma_{ d+1 } ),
\end{equation}
and the right hand side is non-negative. 

Moreover, Lemma \ref{lem:6} says that either $\catS( \catX_f,\gamma_0 )$ or $\catS( \catX_f,\gamma_{ d+1 } )$ is zero.  In the former case, on the right hand side of Equation \eqref{equ:thm:13:100}, summands with $s \in \catX_f$ are zero, and the definition of $\catX_f$ and condition (iii) imply that summands with $s \not\in \catX_f$ are zero; hence the right hand side of Equation \eqref{equ:thm:13:100} is zero.  In the latter case, similarly we get that the right hand side of Equation \eqref{equ:thm:13:110} is zero.

Summing up, the right hand sides of Equations \eqref{equ:thm:13:100} and \eqref{equ:thm:13:110}, which we will now abbreviate to $R_x$ and $R_y$, satisfy
\begin{equation}
\label{equ:thm:13:120}
  \mbox{$R_x$ and $R_y$ are non-negative and one of them is zero.}
\end{equation}
However, subtracting the alternating sums from both sides in Equations \eqref{equ:thm:13:100} and \eqref{equ:thm:13:110} gives
\begin{align*}
  f( s_{ d+1 } ) + f( s_0 )
  & = \sum_{ p=1 }^d (-1)^{ p+1 } f( x_p ) + R_x, \\
  f( s_{ d+1 } ) + f( s_0 )
  & = \sum_{ p=1 }^d (-1)^{ p+1 } f( y_p ) + R_y,
\end{align*}
so using again that $d$ is odd, it is clear that Equation \eqref{equ:thm:13:120} implies Equation \eqref{equ:def:homological_Ptolemy_relations:30}.

Assume that $d$ is even.

(i)$\Rightarrow$(iii):  Assume condition (i) is satisfied.  Lemma \ref{lem:positivity}(i) gives $f\big( \chi( s ) \big) \geqslant 0$ for each $s \in \ind \catS$.  Lemma \ref{lem:d_even} gives $f\big( \chi( s ) \big) = 0$ for each $s \in \ind \catS$, so Definition \ref{def:chi_and_Xf}(ii) gives $\catX_f = 0$ whence $\catX_f$ is $d$-rigid.

(iii)$\Rightarrow$(iv):  Assume condition (iii) is satisfied.  Lemma \ref{lem:d_even} gives $f\big( \chi( s ) \big) = 0$ for each $s \in \ind \catS$, so Lemma \ref{lem:12} implies that $f$ is zero on $I_0$.  But Equations \eqref{equ:I} and \eqref{equ:I_X} imply $I_0 = I$, so $f$ is zero on $I$, hence factors through $Q : \K_0^{ \split }( \catS ) \xrightarrow{} \K_0( \catS )$ because $\Ker Q = I$ by Equation \eqref{equ:Ker_Q}.

(iv)$\Rightarrow$(ii):  This holds by Example \ref{exa:homomorphism}.
\end{proof}

\begin{Remark}
\label{rmk:d_even}
Assume that $d$ is even and that $f : \K_0^{ \split }( \catS ) \xrightarrow{} \BZ$ is a higher tropical frieze.  Then we can draw a strong conclusion, which should be compared to Theorems \ref{thm:Jorgensen_Theorem_D} and \ref{thm:Jorgensen_Theorem_D_improved}: if $\catT \subseteq \catS$ is any Oppermann--Thomas cluster tilting subcategory, then there exists a homomorphism $\varphi : G_{ \catT } \xrightarrow{} \BZ$ such that $f = \varphi \circ \index_{ \catT }$.  

Indeed, Theorem \ref{thm:13} says that $f$ factors through $Q : \K_0^{ \split }( \catS ) \xrightarrow{} \K_0( \catS )$, so $f$ is zero on $\Ker Q$, that is, on $I$ by Equation \eqref{equ:Ker_Q}.  But it is clear from Equations \eqref{equ:I} and \eqref{equ:I_X} that $I_{ \catT } \subseteq I$.  So $f$ is zero on $I_{ \catT }$, that is, on $\Ker \index_{ \catT }$ by Equation \eqref{equ:Ker_index_X}, so $f$ factors through the canonical surjection $\index_{ \catT } : \K_0^{ \split }( \catS ) \xrightarrow{} G_{ \catT }$.  Hence $\varphi$ exists as claimed.
\end{Remark}

\section{Proof of Theorem \ref{thm:Jorgensen_Theorem_D_improved}}
\label{sec:Jorgensen_Theorem_D_improved}

\begin{proof}
[Proof of Theorem \ref{thm:Jorgensen_Theorem_D_improved}]
The last sentence of Theorem \ref{thm:Jorgensen_Theorem_D_improved}, starting ``Moreover'', follows from the more precise Theorem \ref{thm:15} below.  The rest of Theorem \ref{thm:Jorgensen_Theorem_D_improved} can be proved as follows:

The assumptions of Theorem \ref{thm:Jorgensen_Theorem_D_improved} place us in the situation of Lemma \ref{lem:X}, and part (i) of the lemma implies $\catX_f \subseteq \catX$, so $\catX_f$ is $d$-rigid since $\catX$ is $d$-rigid.  Combining this with Lemma \ref{lem:X}(ii) and Theorem \ref{thm:13} shows that $f$ is a higher tropical frieze.
\end{proof}

\begin{Theorem}
\label{thm:15}
There is a bijection
\[
  \left\{
    ( \catX,\varphi )
    \,\middle|
    \begin{array}{l}
      \mbox{$\catX \subseteq \catS$ is an additive, $d$-rigid subcategory and} \\[1mm]
      \mbox{$\varphi : G_{ \catX } \xrightarrow{} \BZ$ is a homomorphism such that} \\[1mm]
      \mbox{$\varphi \circ \index_{ \catX }\! \big( \chi( x ) \big) > 0$ for $x \in \ind \catX$}
    \end{array}
  \right\}
  \xrightarrow{ \Psi }    
  \left\{
    \begin{array}{ll}
      \mbox{higher tropical friezes} \\[1mm]
      \mbox{$f : \K_0^{ \split }( \catS ) \xrightarrow{} \BZ$}
    \end{array}
  \right\}  
\]
defined by
\[
  \Psi( \catX,\varphi ) = \varphi \circ \index_{ \catX }.
\]
\end{Theorem}

\begin{proof}
To prepare, let $( \catX,\varphi )$ be in the domain of $\Psi$ and set
\[
  f = \varphi \circ \index_{ \catX }.
\]
The definition of the domain places us in the situation of Lemma \ref{lem:X} and combines with part (i) of the lemma to show
\begin{equation}
\label{equ:thm:15:50}
  \catX = \catX_f.
\end{equation}

$\Psi$ takes values which are higher tropical friezes:  since $\catX$ is $d$-rigid, so is $\catX_f$ by Equation \eqref{equ:thm:15:50}.  Combining with Lemma \ref{lem:X}(ii) and Theorem \ref{thm:13} shows that $f$ is a higher tropical frieze.  

$\Psi$ is injective:  Equation \eqref{equ:thm:15:50} shows that $\catX$ is determined by $f$, and $\varphi$ is determined by $f = \varphi \circ \index_{ \catX }$ because $\index_{ \catX }$ is surjective.

$\Psi$ is surjective:  Let $f$ be a higher tropical frieze.  If $s \in \ind \catS$ then $f\big( \chi( s ) \big) \geqslant 0$ by Lemma \ref{lem:positivity}(i).  If $y \in \ind \catS \setminus \ind \catX_f$ then $f\big( \chi( y ) \big) \leqslant 0$ by definition of $\catX_f$.  This implies that if $y \in \ind \catS \setminus \ind \catX_f$ then $f\big( \chi( y ) \big) = 0$.  By Lemma \ref{lem:12}, this shows that $f$ vanishes on $I_{ \catX_f }$, that is, on $\Ker \index_{ \catX_f }$ by Equation \eqref{equ:Ker_index_X}, so $f$ factors through the canonical surjection $\index_{ \catX_f } : \K_0^{ \split }( \catS ) \xrightarrow{} G_{ \catX_f }$.  So $\varphi$ exists such that
\begin{equation}
\label{equ:thm:15:90}
  f = \varphi \circ \index_{ \catX_f }.
\end{equation}
But $\catX_f \subseteq \catS$ is an additive, $d$-rigid subcategory by Theorem \ref{thm:13}, and if $x \in \ind \catX_f$ then $\varphi \circ \index_{ \catX_f }\big( \chi( x ) \big) = f\big( \chi( x ) \big) > 0$ by definition of $\catX_f$.  Hence $( \catX_f,\varphi )$ is in the domain of $\Psi$, and Equation \eqref{equ:thm:15:90} shows $f = \Psi( \catX_f,\varphi )$.
\end{proof}

\section{Proof of Theorem \ref{thm:Jorgensen_Theorem_D}}
\label{sec:Jorgensen_Theorem_D}

\begin{proof}
[Proof of Theorem \ref{thm:Jorgensen_Theorem_D}]
The last part of Theorem \ref{thm:Jorgensen_Theorem_D}, starting ``However'', follows from Theorem \ref{thm:A_2} below.  The rest of Theorem \ref{thm:Jorgensen_Theorem_D} is a special case of Theorem \ref{thm:Jorgensen_Theorem_D_improved}.
\end{proof}

\begin{Theorem}
\label{thm:A_2}
Assume that $d \geqslant 3$ is odd.  There is a higher tropical frieze $f$ on the $( d+2 )$-angulated higher cluster category $\cC( A_2^d )$ such that
\[
  f \neq \varphi \circ \index_{ \catT }
\]  
for each Oppermann--Thomas cluster tilting subcategory $\catT$ and each homomorphism $\varphi : G_{ \catT } \xrightarrow{} \BZ$.  

Moreover, $f$ does not factor through $Q : \K_0^{ \split }\!\big( \cC( A_2^d ) \big) \xrightarrow{} \K_0\!\big( \cC( A_2^d ) \big)$.
\end{Theorem}

\begin{proof}
Recall the description of $\cC( A_2^d )$ in Remark \ref{rmk:A_2}.  Consider the homomorphism $f : \K_0^{ \split }\!\big( \cC( A_2^d ) \big) \xrightarrow{} \BZ$ given on generators by
\begin{equation}
\label{equ:thm:A_2:10}
  \big( f( \objS_0 ), \ldots, f( \objS_{2d+2} ) \big)
  =
  ( 0,0,\underbrace{1,\ldots,1}_{d-2},0,0,1,0,\underbrace{-1,\ldots,-1}_{d-3},0,1 ),
\end{equation}
where the block of $-1$'s is empty if $d = 3$.

We will show that $f$ is a higher tropical frieze, that $f$ does not have the form $\varphi \circ \index_{ \catT }$ for any Oppermann--Thomas cluster tilting subcategory $\catT \subseteq \cC( A_2^d )$, and that $f$ does not factor through $Q$.

To prepare, we first show
\begin{equation}
\label{equ:thm:A_2:50}
  f\big( \chi( \objS_i ) \big)
  =
  \left\{
    \begin{array}{cl}
      1 & \mbox{for } i \in \{ 1, d+1, 2d+1 \}, \\[1mm]
      0 & \mbox{otherwise}
    \end{array}
  \right.  
\end{equation}
for $i \in \BZ/(2d+3)\BZ$.  Define $e_i$ to be the right hand side of Equation \eqref{equ:thm:A_2:50}.  We must show $f\big( \chi( \objS_i ) \big) = e_i$ for $i \in \BZ/( 2d+3 )\BZ$.  By Lemma \ref{lem:c_equals_e} it is enough to show $f\big( \chi( \objS_i ) \big) + f\big( \chi( \objS_{ i-1 } ) \big) = e_i + e_{ i-1 }$ for $i \in \BZ/( 2d+3 )\BZ$, and that can be done as follows:
\begin{align}
\nonumber
  f\big( \chi( \objS_i ) \big)
  + f\big( \chi( \objS_{ i-1 } ) \big)    
  & \stackrel{ \rm (a) }{ = }
    f\bigg( \sum_{ p=0 }^{d+1} (-1)^p[ \objS_{ i-p } ] \bigg) 
    + f\bigg( \sum_{ p=0 }^{d+1} (-1)^p[ \objS_{ i-1-p } ] \bigg) \\[1mm]
\nonumber
  & \stackrel{ \rm (b) }{ = }
    (-1)^0f( \objS_i )
    + (-1)^{ d+1 }f( \objS_{ i-d-2 } ) \\[1mm]
\nonumber
  & \stackrel{ \rm (c) }{ = }
    f( \objS_i ) + f( \objS_{ i-d-2 } ) \\[1mm]
\nonumber
  & \stackrel{ \rm (d) }{ = }
    \left\{
      \begin{array}{cl}
        1 & \mbox{for } i \in \{ 1,2,d+1,d+2,2d+1,2d+2 \}, \\[1mm]
        0 & \mbox{otherwise}
      \end{array}
    \right. \\[1mm]
\nonumber
  & \stackrel{ \rm (e) }{ = }
    e_i + e_{ i-1 }.
\end{align}
In this computation:
\begin{itemize}
\setlength\itemsep{4pt}

  \item[(a)]  is by Remark \ref{rmk:A_2}(i).

  \item[(b)]  is by cancellation of terms.
  
  \item[(c)]  is by $d$ being odd.
  
  \item[(d)]  is by direct verification based on Equation \eqref{equ:thm:A_2:10}.
  
  \item[(e)]  is immediate since $e_i$ is the right hand side of Equation \eqref{equ:thm:A_2:50}.

\end{itemize}

$f$ is a higher tropical frieze:  Equation \eqref{equ:thm:A_2:50} implies $f\big( \chi( \objS_i ) \big) \geqslant 0$ for each $\objS_i \in \ind \cC( A_2^d )$.  It also implies
\[
  \catX_f
  =
  \add \big\{ \objS_i \,\big|\, f\big( \chi( \objS_i ) \big) > 0 \big\}
  =
  \add \{ \objS_1, \objS_{ d+1 }, \objS_{ 2d+1 } \},
\]
and combining with Remark \ref{rmk:A_2}(ii) shows that $\catX_f$ is $d$-rigid.  Hence Theorem \ref{thm:13} shows that $f$ is a higher tropical frieze.

$f$ does not have the form $\varphi \circ \index_{ \catT }$ for any Oppermann--Thomas cluster tilting subcategory $\catT \subseteq \cC( A_2^d )$:  suppose $\catX \subseteq \catS$ is an additive subcategory such that $f = \varphi \circ \index_{ \catX }$ for some homomorphism $\varphi : G_{ \catX } \xrightarrow{} \BZ$.  Equation \eqref{equ:thm:A_2:50} implies $\index_{ \catX }\!\big( \chi( \objS_i ) \big) \neq 0$ for $i \in \{ 1,d+1,2d+1 \}$, so Equation \eqref{equ:Ker_index_X} gives $\chi( \objS_i ) \not\in I_{ \catX }$ for $i \in \{ 1,d+1,2d+1 \}$.  By Lemma \ref{lem:12} this implies $\objS_i \in \catX$ for $i \in \{ 1,d+1,2d+1 \}$.  But then Remark \ref{rmk:A_2}(iii) implies that $\catX$ cannot be an Oppermann--Thomas cluster tilting subcategory.

$f$ does not factor through $Q$: if it did, then we would have $f\big( \chi( \objS_i ) \big) = 0$ for each $i$ by Equation \eqref{equ:exa:homomorphism:5} contradicting Equation \eqref{equ:thm:A_2:50}.
\end{proof}

\section{Proof of Theorem \ref{thm:all_tropical_friezes_from_index_T_for_d_equal_to_1}}
\label{sec:d_equal_to_1}

\begin{proof}
[Proof of Theorem \ref{thm:all_tropical_friezes_from_index_T_for_d_equal_to_1}]  In the situation of Theorem \ref{thm:all_tropical_friezes_from_index_T_for_d_equal_to_1}, the  (classic, triangulated) cluster category $\catS$ of Dynkin type is a special case of a higher cluster category by \cite[sec.\ 1.2]{Oppermann-Thomas_Higher-dimensional-cluster-combinatorics-and-representation-theory}.  By Example \ref{exa:Lambda}, our Setup \ref{set:blanket} is satisfied.  By Theorem \ref{thm:Jorgensen_Theorem_D_improved} we can pick an additive, $1$-rigid subcategory $\catX \subseteq \catS$ and a homomorphism $\varphi : G_{ \catX } \xrightarrow{} \BZ$ such that
\[
  f = \varphi \circ \index_{ \catX }.
\]
By \cite[prop.\ 3.2]{Buan-Marsh-Reineke-Reiten-Todorov_Tilting-theory-and-cluster-combinatorics} we can pick a cluster tilting subcategory $\catT$ such that $\catX \subseteq \catT$.  By Definition \ref{def:index_X} it is clear that $I_{ \catT } \subseteq I_{ \catX }$ and that we get the following commutative diagram of solid arrows where $q$ is the canonical surjection.
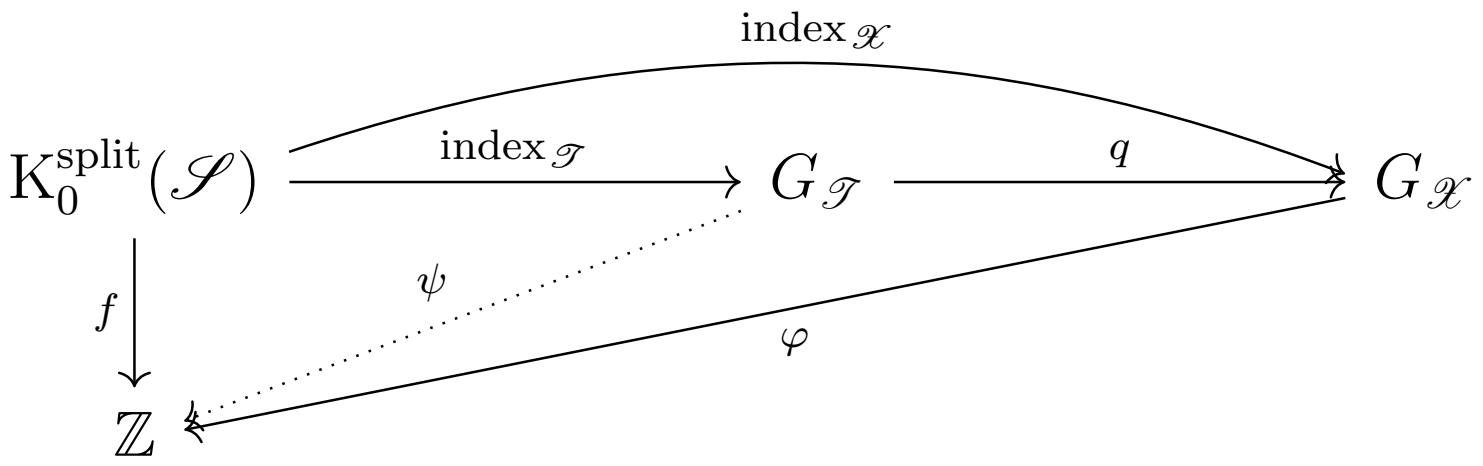
\[
  \begin{tikzcd}[column sep=3cm,row sep=1cm]
	\K_0^{ \split }( \catS ) & G_{ \catT } & G_{ \catX } \\
	\BZ
	\arrow["\index_{ \catT }", from=1-1, to=1-2]
	\arrow["\index_{ \catX }", shift right, curve={height=-25pt}, from=1-1, to=1-3]
	\arrow["f"', from=1-1, to=2-1]
	\arrow["q", from=1-2, to=1-3]
	\arrow["\varphi", from=1-3, to=2-1]
	\arrow["\psi"', dotted, from=1-2, to=2-1]
  \end{tikzcd}
\]
The dotted arrow $\psi = \varphi \circ q$ gives $f = \psi \circ \index_{ \catT }$.
\end{proof}

\medskip
\noindent
{\bf Statement on AI.}
The ideas for Theorems \ref{thm:Jorgensen_Theorem_D},  \ref{thm:Jorgensen_Theorem_D_improved}, and \ref{thm:non-extending_values} are due to the authors.  Theorem \ref{thm:13} was suggested by Claude Fable 5.1; it contains Theorem \ref{thm:local_and_Ptolemy_relations}.  The proofs emerged from prompting sessions with ChatGPT 6.0 and 6.2 Astra and were subsequently rewritten by the authors.  

The models already mentioned along with Claude Fable 5.2, Claude Opus 5.5, and ChatGPT 6.3 Astra were used for periodic proofreading and optimisation of the proofs and assisted in proofreading the final manuscript.  

The paper was written by the authors, but ChatGPT 6.0, 6.2, and 6.3 Astra were used to generate Tex code to typeset the figures, some formulae, and some items of the bibliography.

\medskip
\noindent
{\bf Acknowledgement.}
The second author thanks the first author and the Leibniz Universit\"{a}t Hannover for two decades of support and friendly hospitality.

This work was supported by a NOVA Grant from Aarhus University Research Foundation (grant AUFF-E-2024-9-43).

\end{document}